\UseRawInputEncoding
\documentclass[12pt]{article}
\usepackage{amsmath,amssymb,amsthm}
\usepackage{indentfirst,graphicx,tikz}
\usepackage[colorlinks=true,linkcolor=blue,urlcolor=blue,citecolor=blue]{hyperref}
\hypersetup{pdftitle={Rayleigh's conjecture for clamped plates in dimensions six and higher},
 pdfauthor={Guowei Dai, Yingxin Sun and Yong Zhang}}

\numberwithin{equation}{section}
\newtheorem{theorem}{Theorem}[section]
\newtheorem{lemma}[theorem]{Lemma}
\newcommand{\R}{\mathbb R}
\newcommand{\dd}{\mathop{}\!\mathrm{d}}
\newcommand{\Om}{\Omega}
\newcommand{\Lam}{\Lambda_n}
\newcommand{\cl}{\mathrm{cl}}
\newcommand{\per}{\operatorname{Per}}
\newcommand{\norm}[1]{\left\lVert#1\right\rVert}
\definecolor{ink}{RGB}{18,59,78}
\definecolor{sea}{RGB}{7,102,110}
\definecolor{clay}{RGB}{152,65,32}
\tikzset{scheme/.style={line cap=round,line join=round,>=stealth,
 font=\small},maincurve/.style={draw=ink,line width=1pt},
 accent/.style={draw=sea,line width=1pt},auxcurve/.style={draw=clay,line width=.85pt}}

\begin{document}
\title{Rayleigh's conjecture for clamped plates\\in dimensions six and higher%
\thanks{Research supported by NNSF of China (No. 12371110 and No. 12301133).}}

\author{
Guowei Dai\thanks{\protect\raggedright School of Mathematical Sciences,
Dalian University of Technology, Dalian 116024, P.R. China.
\newline E-mail: \mbox{daiguowei@dlut.edu.cn}.}
\and
Yingxin Sun\thanks{\protect\raggedright School of Mathematical Sciences,
Dalian University of Technology, Dalian 116024, P.R. China.
\newline E-mail: \mbox{sunyingxin2023@mail.dlut.edu.cn}.}
\and
Yong Zhang\thanks{\protect\raggedright School of Mathematical Sciences,
Jiangsu University, Zhenjiang 212013, P.R. China.
\newline E-mail: \mbox{zhangyong@ujs.edu.cn}.}
}
\date{}

\maketitle
\renewcommand{\abstractname}{Abstract}

\begin{abstract}
We prove that the ball minimizes the first clamped-plate eigenvalue
among open sets of prescribed finite volume in dimensions six and
higher. Thus, the Rayleigh conjecture for clamped plates has been resolved in all dimensions.
The main construction is a convex function of one
variable adapted to a transformation of a trial function and its
gradient. A quadratic bound for the error of tangent approximation
allows us to compare the resulting energy with the plate energy
through a pointwise Hessian identity. The nonnegativity of the transformed energy is established by applying the isoperimetric inequality to superlevel sets. The case of equality on arbitrary
open sets of finite volume is also characterized in the paper.
\end{abstract}

\begingroup\small
\par\endgroup

\section{Introduction}

Which shape gives the lowest fundamental frequency to a plate of
prescribed area when its edge is clamped? In 1877, Rayleigh conjectured
that the answer is the disk \cite{Rayleigh}. 
In higher dimensions, the corresponding question is whether, for a fixed volume, the ball minimizes the first eigenvalue of a clamped plate. For every dimension greater than five, this paper gives an affirmative answer.
Nearly 150 years after
Rayleigh posed the planar problem, the conjecture has been completely resolved in all dimensions.

In the classical theory of thin plates, clamped boundary conditions mean that both the transverse displacement and the slope are fixed at the boundary. Consider a homogeneous isotropic plate of constant thickness, with flexural rigidity $D_{\rm f}$, mass per unit area $\sigma$, and a certain angular frequency $\varpi$ of free vibration. On a smooth planar domain $\Om$, the corresponding amplitude $u$ satisfies
\[
 D_{\rm f}\Delta^2u=\sigma\varpi^2u\quad\text{in }\Om,
 \qquad u=\partial_{\mathbf n} u=0\quad\text{on }\partial\Om.
\]
Here, $\Delta$ is the Laplacian, $\Delta^2$ is the biharmonic operator, and $\partial_{\mathbf n}$ is the directional derivative in the direction of the unit outward normal vector $\mathbf n$ \cite[(1.9)]{GGS}, \cite[(1.1)--(1.5)]{Leissa}.
Thus, the spectral quantity that truly needs to be minimized is $\sigma\varpi^2/D_{\rm f}$. Since the plate material and thickness are fixed, the area constraint also fixes the mass.
Under the scaling transformation $x\mapsto Rx$, the function $u\left(x/R\right)$ satisfies
$\Delta^2\left[u\left(x/R\right)\right]=R^{-4}\left(\Delta^2u\right)\left(x/R\right)$.
That is, the frequency is multiplied by $R^{-2}$, and the area by $R^2$. Thus, the conjecture provides an exact lower bound for the product of the area and the fundamental frequency, independently of the outline of the plate.
The same boundary conditions also arise in static problems. Ashbaugh, Bucur, Laugesen, and Leylekian have shown that, under a uniform transverse load, the ball maximizes the mean deflection for fixed volume in
every dimension \cite{ABLL}.
For free vibration, however, the quantity to be minimized is the ratio of two quadratic integrals.

In $\R^n$ ($n\ge2$), let $\Om$ be an open set with $0<\left\lvert \Om\right\rvert <+\infty$, where $\left\lvert\Om\right\rvert$ denotes its Lebesgue measure. Below, we consider only real-valued functions.
For $j=1,2$, $H^j\left(\Om\right)$ denotes the set of $L^2$ functions whose weak derivatives up to order $j$ all belong to $L^2$.
The closure of the space of smooth compactly supported functions $C_c^\infty\left(\Om\right)$ in the corresponding norm is denoted by
$H^j_0\left(\Om\right)$. Every function in $H^j_0\left(\Om\right)$ is extended by zero outside $\Om$,
and can therefore also be regarded as a function in $H^j\left(\R^n\right)$. The first eigenvalue of the clamped plate is
\[
 \lambda_{\cl}\left(\Om\right)=\inf_{0\ne u\in H^2_0\left(\Om\right)}
     \frac{\int_\Om\left(\Delta u\right)^2\dd x}{\int_\Om u^2\dd x}.
\]
The variational definition makes sense even when no pointwise
boundary conditions can be imposed. $B_R$ denotes the open ball centered at the origin with radius $R$, and we set $\omega_n=\left\lvert B_1\right\rvert$ and $\Lam=\lambda_{\cl}\left(B_1\right)$.
Write $B_\Om$ for any ball of volume $\left\lvert \Om\right\rvert $.

Our main result is as follows.

\begin{theorem}\label{thm:main}
Let $n\ge6$ and let $\Om\subset\R^n$ be an open set with positive finite volume. Then
\[
 \lambda_{\cl}\left(\Om\right)\ge\lambda_{\cl}\left(B_\Om\right)
      =\Lam\left(\frac{\omega_n}{\left\lvert \Om\right\rvert }\right)^{4/n}.
\]
Equality holds if and only if there exists an open ball $B$ such that $\Om\subseteq B$, $\left\lvert\Om\right\rvert=\left\lvert B\right\rvert$, and $H^2_0\left(\Om\right)=H^2_0\left(B\right)$ under
zero extension. In particular, for open sets with locally Lipschitz boundaries, equality holds only for balls.
\end{theorem}

A locally Lipschitz boundary means that, near each boundary point, after a rigid motion, $\Om$ can be written as the region above the graph of a Lipschitz function. For general open sets, the condition on the Sobolev space in the equality statement cannot be omitted. For example, when $n\ge4$, removing a point from a ball does not change $H^2_0$ \cite[Propositions~2.1 and~2.3]{FR}, so the punctured ball can also attain the minimum.

For membranes, the Faber–Krahn theorem gives the sharp lower
bound at fixed volume by rearranging the absolute value of a first
mode \cite[Chapter~3]{Henrot}. For clamped plates, one additional layer of difficulty arises. Even on a square the first mode changes sign, as follows
from Coffman's analysis of oscillation near a right angle
\cite{Coffman}. See also \cite[Section~8, p.~398]{AL}.
Across a regular zero level of a smooth trial function the normal
derivative of its absolute value has a jump, so the second derivative in the distributional sense acquires an additional singular surface term \cite[Lemma~4.2]{DSZ}. Consequently, it is entirely possible that $u \in H^2_0(\Om)$ while $|u|$ does not belong to this space.

Szeg\H{o} treated the fixed sign case \cite{Szego,Szegocorr}.
Talenti's comparison \cite{Talenti} reduces to a problem of two balls, in which the two radial displacements vanish on their respective boundaries, while the integrals of their normal derivatives are coupled. The quotient and the coupling conditions can be found in \cite[(26)--(28)]{AB}, and the description of this reduction is given in Ashbaugh, Benguria, and Laugesen \cite{ABL}.
The result in the planar case was proved by Nadirashvili \cite{Nad}. Ashbaugh and Benguria obtained the same inequality in two and three dimensions \cite[Theorem~1, (2)]{AB}. Bucur and Laugesen took a different approach, directly comparing the Poisson equations satisfied by zero-mean data, and thereby provided a planar proof \cite{BL}.

The difficulty of higher dimensions can be seen from the numerical value of the minimum of the two balls. Let $\lambda_D\left(\Om\right)$ denote the first Dirichlet eigenvalue of the Laplacian, that is,
\[
 \lambda_D\left(\Om\right)=\inf_{0\ne u\in H^1_0\left(\Om\right)}
 \frac{\int_\Om\left\lvert\nabla u\right\rvert^2\dd x}{\int_\Om u^2\dd x},
\]
where $\nabla$ denotes the gradient. Ashbaugh and Laugesen \cite[Theorem~4, (5.1)--(5.2)]{AL} proved that, when $n\ge4$ and the total volume is $\omega_n$, the relaxed minimum is attained on two equal volume balls, with value
\[
 2^{4/n}\lambda_D\left(B_1\right)^2<\Lam.
\]
The radius of each ball is $2^{-1/n}$. Dilation by $R$ multiplies the
Dirichlet quotient by $R^{-2}$, as the gradient introduces a factor
$R^{-1}$ and both integrals acquire the same volume factor $R^n$.
Thus either first Dirichlet mode satisfies
$-\Delta u=2^{2/n}\lambda_D\left(B_1\right)u$. By squaring each of the two functions and then integrating, we obtain the relaxed quotient above. These two modes are identical, and their fluxes match, except that the normal derivatives are not zero. 
Thus the relaxation admits a pair of functions whose quotient lies
strictly below the desired constant.

One can also ask the question from another perspective: what does it mean for the region to be optimal with respect to its first eigenvalue function? Leylekian proved the existence of an
open minimizer for $2\le n\le8$ \cite{LeyExist}. In another work \cite[Theorem~1, condition~(U)]{LeyCritical}, he further proved that when $4\le n\le9$, provided that the first eigenvalue function has no interior critical points other than its global extremum, any bounded $C^4$ minimizer must be a ball. For bounded $C^4$ minimizers with connected boundary, he also provided a sufficient condition involving the mean value of the first eigenvalue function
\cite[Theorem~1, (RG) and (M)]{Leylekian}. All these criteria concern regular minimizers.
The variational inequality in Theorem~\ref{thm:main} also holds for test functions that change sign on any open set.

Another approach is to compare two eigenvalues in the same region. In dimensions four and five, Dai, Sun and Zhang
\cite[Theorem~1.1]{DSZ} proved
\[
 \lambda_{\cl}\left(\Om\right)\ge
 \frac{\Lam}{\lambda_D\left(B_1\right)^2}
             \lambda_D\left(\Om\right)^2.
\]
Combining this with the Faber–Krahn inequality, one can obtain a comparison with the ball. The proof in \cite{DSZ} uses homogeneous transformations of functions and their gradients, as well as a divergence identity involving the full Hessian. Both techniques will be used in this paper. In dimension six, the key question becomes which energy the transformations ultimately lead to should be chosen.

To see this obstacle clearly, one may first adopt the normalization in \cite[p.~5, (1.2)]{DSZ}: the first clamped eigenvalue of the reference ball is taken to be $1$, the first Dirichlet eigenvalue is taken to be $\alpha$, and the transformation maps its first clamped mode to the first Dirichlet mode. If $F$ denotes the transformed function, the required
estimate is
\[
 \int_\Om\left(\left\lvert\nabla F\right\rvert^2-\alpha F^2\right)\dd x
 \le \int_\Om\left(\left(\Delta u\right)^2-u^2\right)\dd x.
\]
On the region where $u=1$, $F$ is constantly equal to $c_\infty$, that is, the ratio of the normalized Dirichlet mode to the clamped mode central value in \cite{DSZ}. Here, the integrand on the right-hand side minus the integrand on the left-hand side yields $\alpha c_\infty^2-1$. This quantity is positive in dimensions four and five, but negative in dimension six. In the latter case, choosing a smooth function that equals $1$ on $B_R$ and is cut off within a shell of unit width produces a negative contribution of order $R^6$, whereas the contribution from the shell itself is at most of order $R^5$ \cite[Section~5, pp.~30--33]{DSZ}. Therefore, the integral estimate does not hold for this transformation, but this does not invalidate the comparison of eigenvalues in dimension six.

In the argument above, the Dirichlet energy determines both the integrand and the image of the ball modes. In fact, at $F>0$,
\[
 \left\lvert\nabla F\right\rvert^2-\alpha F^2
 =F^2\left[\left(\frac{\left\lvert\nabla F\right\rvert}{F}\right)^2-\alpha\right].
\]
It follows that the function governing the gradient ratio is the fixed quadratic function $t\mapsto t^2-\alpha$. A key step in this paper is to construct, directly from the clamped modes, a convex function $\Psi$ of this ratio that attains equality on the ball, while the error of each tangential approximation remains bounded, and this bound can be absorbed by the Hessian identity. These two requirements determine the choices made in the transformation. The proof of Theorem~\ref{thm:main}, including the characterization of the equality case, holds equally in dimensions two through five.

For real-valued $u\in C_c^\infty\left(\Om\right)$, let $P=\left\lvert\nabla u\right\rvert$. Where $P\left(x\right)>0$, the transformation is
\[
 F\left(x\right)=P\left(x\right)
 f\left(\frac{\left\lvert u\left(x\right)\right\rvert}{P\left(x\right)}\right).
\]
The first mode of the ball determines a positive function $f$ satisfying $f(0)=1$, and also determines an increasing convex function $\Psi$, both defined on $\left[0,+\infty\right)$.

When $\left\lvert\Om\right\rvert=\omega_n$, what needs to be proved is the following comparison
\begin{equation}\label{eq:target}
 0\le \int_\Om F^2\Psi\left(\left\lvert \nabla F\right\rvert /F\right)\dd x
 \le \int_\Om\left(\Delta u\right)^2\dd x-\Lam\int_\Om u^2\dd x.
\end{equation}
As $s\to+\infty$, the limit of $f\left(s\right)/s$ is a positive constant $c_f$, while as $t\to+\infty$, the limit of $\Psi\left(t\right)/t^2$ is $1$. At $P=0$, let
$F=c_f\left\lvert u\right\rvert$. At $F=0$, the integrand in the middle can be continuously extended to $\left\lvert\nabla F\right\rvert^2$.

The effect of this selection can already be seen in the region where $u=1$. Let $U_{B_1}$ be the positive radial first clamped mode on $B_1$,
where the prime denotes differentiation with respect to the radius $r$. In this region, the difference between the right-hand side of \eqref{eq:target} and the middle integrand is
\[
 -\Lam-c_f^2\Psi\left(0\right)
 =n\left(\frac{U_{B_1}''\left(0\right)}{U_{B_1}\left(0\right)}\right)^2>0.
\]
This is precisely the square of the norm of $D^2U_{B_1}\left(0\right)/U_{B_1}\left(0\right)$.
Here $D^2$ denotes the Hessian, that is, the matrix formed by the second-order derivatives, and the square of the norm is taken as the sum of the squares of its entries.
The reason why the symbol is positive is thus explained in each dimension. In addition to the constant region, corresponding estimates must also be provided for the entire Hessian.

To explain how equality on the ball guides the construction,
let $\varphi$ be the image of $U_{B_1}$. We seek a positive radial profile $\varphi$ such that $\varphi'<0$ on $\left(0,1\right)$, so that the independent variable of $\Psi$ is $y=-\varphi'/\varphi$. Denote the slope of the tangent at $y$ by $2H=\Psi'(y)$ and the intercept by $-\mathcal K$, so that $\Psi(y)=2Hy-\mathcal K$. To make the radial integral vanish, we try to write the integrand as a derivative. The term involving the slope is already in the desired form, since $2Hy\varphi^2=-H\left(\varphi^2\right)'$. Using the product rule, one has
\begin{align*}
 r^{n-1}\varphi^2\left(2Hy-\mathcal K\right)
 &=-\left(r^{n-1}H\varphi^2\right)'\\
 &\quad+r^{n-1}\varphi^2
   \left(H'+\frac{n-1}{r}H-\mathcal K\right).
\end{align*}
Thus we take $\mathcal K=H'+\left(n-1\right)H/r$. As for the functions constructed below,
the boundary term $r^{n-1}H\varphi^2$ tends to zero at both ends of the interval.

Carrying out this calculation on the reference ball in \cite{DSZ} makes the role of the quadratic function clear. In this section, let $\varphi$ denote the transformed mode on the ball, and set $y=-\varphi'/\varphi$. The tangent to the function $t^2-\alpha$ at $y$ satisfies $H=y$ and $\mathcal K=y^2+\alpha$. Since
$y'=-\varphi''/\varphi+y^2$, the condition on the intercept becomes
\[
 y'+\frac{n-1}{r}y=y^2+\alpha
 \quad\Longleftrightarrow\quad
 -\varphi''-\frac{n-1}{r}\varphi'=\alpha\varphi.
\]
Together with regularity at the center and zero boundary values, this is precisely the radial Dirichlet eigenvalue problem.

On the unit ball, $H$ need not equal $y$ in order to match the Hessian of the clamped mode.
The lower bound in \eqref{eq:target} requires that each line lie below $\Psi$. Taking the pointwise supremum of these lines is the minimal choice, and the error that must be controlled in the upper bound is consequently minimized. We will show below that this is finite and that each line is tangent to it at the specified values of the independent variable. To see the advantage of a line, observe that on $\left\{F>0\right\}$
\[
 F^2\Psi\left(\frac{\left\lvert\nabla F\right\rvert}{F}\right)
 \ge 2HF\left\lvert\nabla F\right\rvert-\mathcal K F^2.
\]
Each level set of $F$ can be paired with a different line. Following the approach of Bucur and Daners \cite[Section~5]{BD}, we use the radius of the ball having the same volume as the corresponding superlevel set. Since the first term is linear in $\left\lvert\nabla F\right\rvert$ and
$H$ is constant on each level, by the coarea formula, its integral can be expressed in terms of the perimeter. Estimating the second term by
means of $\mathcal K=H'+\left(n-1\right)H/r$ leaves the difference
between each perimeter and that of the corresponding ball.
The isoperimetric inequality gives the desired sign.

\begin{figure}[!htb]
\centering
\begin{tikzpicture}[scheme,x=1cm,y=1cm]
 \fill[sea!8] (0,0) rectangle (4.4,2.85);
 \fill[ink!7] (5.6,0) rectangle (10,2.85);
 \draw[maincurve] (4.4,0)--(4.4,2.85) (5.6,0)--(5.6,2.85);
 \draw[ink,densely dashed] (5,0)--(5,2.85);
 \node[above] at (4.36,2.85) {$-\epsilon$};
 \node[above] at (5,2.85) {$0$};
 \node[above] at (5.65,2.85) {$\epsilon$};
 \node at (1.36,2.31) {$u<-\epsilon$};
 \node at (8.64,2.31) {$u>\epsilon$};
 \draw[accent,->] (4.4,1.65)--(2.35,1.65)
     node[midway,above] {$\nabla \left\lvert u\right\rvert $};
 \draw[accent,->] (5.6,1.65)--(7.65,1.65)
     node[midway,above] {$\nabla \left\lvert u\right\rvert $};
 \draw[auxcurve,->] (4.4,.7)--(4.91,.7);
 \draw[auxcurve,->] (5.6,.7)--(5.09,.7);
 \node[clay,left] at (4.27,.7) {outward normal};
 \node[clay,right] at (5.73,.7) {outward normal};
 \draw[ink!55] (0,.01)--(10,.01);
 \node[below] at (5,-.09) {increasing $u$};
 \draw[ink,->] (6.15,-.35)--(7.15,-.35);
\end{tikzpicture}
\caption{A normal section through a regular zero of $u$. The values of $u$ indicated above the three vertical lines are the values of $u$ when the small parameter $\epsilon>0$. At each boundary in the figure, $\nabla\left\lvert u\right\rvert$ points toward the connected component corresponding to $\left\{\left\lvert u\right\rvert>\epsilon\right\}$.}
\label{fig:flux}
\end{figure}
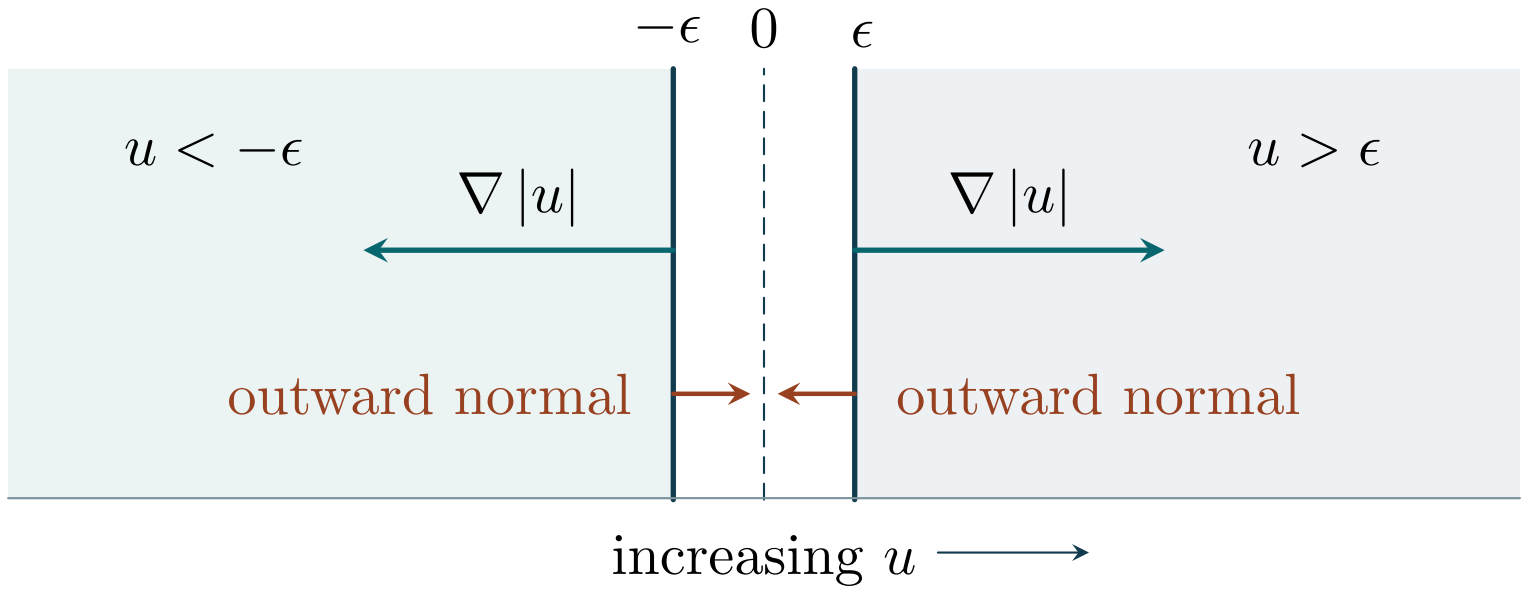

For the upper bound consider a point where $u\ne0$ and $P>0$.
Let $\mathbf e=\nabla\left\lvert u\right\rvert/P$. The argument $s$ of $f$ is precisely the ratio $\left\lvert u\right\rvert/P$ at this point. Denoting $f_s$ as the derivative of $f$ with respect to this scalar argument, the chain rule gives
\[
 g=f-sf_s,\qquad
 \nabla F=f_sP\mathbf e+g D^2\left\lvert u\right\rvert\,\mathbf e.
\]
There is only one radius $s$ for which the ratio of the ball mode to the magnitude of its gradient equals $s$. At this radius, the Hessian of $\left\lvert u\right\rvert$ is compared with the Hessian of a scalar multiple of a ball mode, the latter having the same function value and gradient. After adding a divergence term, the Hessian identity yields a remainder term equal to the squared norm of the difference between the two Hessians. By the chain rule, this remainder is also linked to the error of the tangential approximation. The estimate required for the upper bound is
\[
 0\le\Psi\left(t\right)-\Psi\left(y\right)-2H\left(t-y\right)
 \le\frac{\left(t-y\right)^2}{g^2},\qquad t\ge0.
\]
For the positive regular level of $\left\lvert u\right\rvert$, the vector field in the divergence term has non-positive outward flux on both $\left\{u>\epsilon\right\}$ and $\left\{u<-\epsilon\right\}$, as shown in Figure~\ref{fig:flux}.

The coefficient $1/g^2$ is determined by the Hessian identity and varies with the point of contact. To obtain the desired bound, we fix $r$ and compare the tangent at $y(r)$ with the tangent at $y(\sigma)$ for any $0<\sigma<1$. At $t=y(r)$, the vertical distance from the first tangent to the second is at least $g^2\left[H\left(\sigma\right)-H\left(r\right)\right]^2$, where $g$ is taken at the ratio corresponding to $r$. This gap is shown in the left panel of Figure~\ref{fig:taylor} in Section~\ref{sec:radial}.
In this way, the separation at a point controls the difference of
the two slopes. After completing the square and taking the supremum over $\sigma$, we obtain the upper bound at each $t$.
When $\sigma\ge r$, an increasing weight suffices. When $\sigma<r$, the same weight fails to satisfy the required differential inequality near $r=1$. By making a local adjustment to the weight using the radial equation, we correct the sign.

The rest of this paper is organized as follows. Section~\ref{sec:profiles} defines the transformation using the ball modes and proves the Hessian identity. Section~\ref{sec:radial} constructs the two weights and proves the tangent estimates. Section~\ref{sec:comparison} proves Theorem~\ref{thm:main}, including a characterization of the equality case.

\section{The transformation on the ball}\label{sec:profiles}

We carry out the proof for $n\ge2$. For $x\in B_1$, let $r=\left\lvert x\right\rvert$. The radial function $U$ satisfies $\partial_i U=U'x_i/r$ for $r>0$, where $\partial_i$ denotes the partial derivative with respect to the $i$th coordinate. Summing the second derivatives gives
\[
 \Delta U=U''\sum_{i=1}^n\frac{x_i^2}{r^2}
        +U'\sum_{i=1}^n\left(\frac1r-\frac{x_i^2}{r^3}\right)
        =U''+\frac{n-1}{r}U'.
\]
The notation $O\left(r^j\right)$ denotes quantities whose absolute value is bounded by a constant multiple of $\left\lvert r\right\rvert^j$ in the limiting process indicated.

\subsection{The first mode of the ball}

Let $\nu=n/2-1$ and $k=\Lam^{1/4}$. $J_\nu$ and $I_\nu$ denote the Bessel function and the modified Bessel function of the first kind, respectively. We first explain how the order $\nu$ arises and how
differentiation changes it. For any order $\alpha\ge0$, the series
\begin{NoHyper}\cite[10.2.2 and 10.25.2]{DLMF}\end{NoHyper} give
\[
 \begin{aligned}
 r^{-\alpha}J_\alpha\left(kr\right)
 &=\left(\frac k2\right)^\alpha
 \sum_{j=0}^{+\infty}
 \frac{\left(-k^2r^2/4\right)^j}{j!\,\Gamma\left(\alpha+j+1\right)},\\
 r^{-\alpha}I_\alpha\left(kr\right)
 &=\left(\frac k2\right)^\alpha
 \sum_{j=0}^{+\infty}
 \frac{\left(k^2r^2/4\right)^j}{j!\,\Gamma\left(\alpha+j+1\right)}.
 \end{aligned}
\]
Here $\Gamma$ is the Euler gamma function. The two functions on the left can both be analytically continued to even analytic functions of $r$, and they take the same positive value $\left(k/2\right)^\alpha/\Gamma\left(\alpha+1\right)$ at $r=0$.
All subsequent formulas at the center use these extensions.

Take the second identity from each of the two recurrence relations \begin{NoHyper}\cite[10.6.2 and 10.29.2]{DLMF}\end{NoHyper}. For $z>0$, we have
\[
 J_\alpha'\left(z\right)=\frac{\alpha}{z}J_\alpha\left(z\right)-J_{\alpha+1}\left(z\right),
 \qquad
 I_\alpha'\left(z\right)=\frac{\alpha}{z}I_\alpha\left(z\right)+I_{\alpha+1}\left(z\right).
\]
For example, taking the derivative of $r^{-\alpha}J_\alpha\left(kr\right)$ gives
$r^{-\alpha}\left[kJ_\alpha'\left(kr\right)-\alpha J_\alpha\left(kr\right)/r\right]$.
The two terms containing $\alpha J_\alpha\left(kr\right)/r$ cancel each other, so
\begin{subequations}
\begin{align}
 \frac{\dd}{\dd r}\left[r^{-\alpha}J_\alpha\left(kr\right)\right]
 &=-kr^{-\alpha}J_{\alpha+1}\left(kr\right),\label{eq:besseldiff}\\
 \frac{\dd}{\dd r}\left[r^{-\alpha}I_\alpha\left(kr\right)\right]
 &=kr^{-\alpha}I_{\alpha+1}\left(kr\right).
 \label{eq:Idiff}
\end{align}
\end{subequations}

In the following calculations, let $Y$ denote $J_\alpha$ or $I_\alpha$, and set $u\left(r\right)=r^{-\alpha}Y\left(kr\right)$. Applying the product rule twice yields, with $z=kr$,
\[
 u''+\frac{2\alpha+1}{r}u'
 =r^{-\alpha-2}\left[z^2Y''\left(z\right)+zY'\left(z\right)-\alpha^2Y\left(z\right)\right].
\]
By the two Bessel equations \begin{NoHyper}\cite[10.2.1 and 10.25.1]{DLMF}\end{NoHyper},
the expression in parentheses equals $-z^2Y\left(z\right)$ when $Y=J_\alpha$, and equals $z^2Y\left(z\right)$ when $Y=I_\alpha$.
Therefore
\begin{equation}\label{eq:besselradial}
 u''+\frac{2\alpha+1}{r}u'
 =\begin{cases}
 -k^2u &\text{if } Y=J_\alpha,\\
  k^2u &\text{if } Y=I_\alpha.
 \end{cases}
\end{equation}
For $\alpha=\nu$ the left side is the radial Laplacian in $\R^n$.
For $\alpha=\nu+1$ it is the radial Laplacian in $\R^{n+2}$.

The Boggio's formula on the ball provides a strictly positive Green function for the clamped biharmonic operator \cite[p.~126]{Boggio}, \cite[Lemma~2.27, (2.65)]{GGS}. The first eigenvalue is simple, and the first eigenfunction can be chosen to be strictly positive \cite[Theorem~3.7, (3.7)]{GGS}. This positive eigenfunction is equal to a positive constant multiple of itself under any rotation. Requiring the $L^2$ norm to remain unchanged forces this constant to be $1$. Hence the eigenfunction is radial.

By the radial representation of Ashbaugh and Benguria
\cite[pp.~8--9, (37)--(40) and the paragraph following (40)]{AB},
the first mode has the form
\[
 U\left(r\right)=r^{-\nu}\left[c_J J_\nu\left(kr\right)+c_I I_\nu\left(kr\right)\right],
\]
where $c_J$ and $c_I$ are constants, and $k=\Lam^{1/4}$ is the smallest positive zero of $J_\nu I_\nu'-J_\nu'I_\nu$.
The equivalent zero condition given by Lorch \cite{Lorch} is used here, namely the form without a denominator in \cite[p.~821, before Lemma~2]{ABP}. Thus $k$ is the smallest positive solution of the following equation
\begin{equation}\label{eq:platezero}
 J_\nu\left(k\right)I_{\nu+1}\left(k\right)+I_\nu\left(k\right)J_{\nu+1}\left(k\right)=0.
\end{equation}
Let $j_{\alpha,i}$ denote the $i$th positive zero of $J_\alpha$.
Lorch's interlacing inequality \cite{Lorch}, stated in
\cite[p.~821, Lemma~3 and the following paragraph]{ABP}, gives
\begin{equation}\label{eq:kinterval}
 j_{\nu,1}<k<j_{\nu+1,1}.
\end{equation}
Since $\nu\ge0$, the interlacing formula
\begin{NoHyper}\cite[10.21.2]{DLMF}\end{NoHyper} gives
\[
 j_{\nu,1}<j_{\nu+1,1}<j_{\nu,2}<j_{\nu+1,2}.
\]
From the series expansion, it follows that $J_\nu$ and $J_{\nu+1}$ are positive near zero, while $I_\nu$ and $I_{\nu+1}$ are positive for all $z>0$.
In particular, $J_\nu'\left(j_{\nu,1}\right)=-J_{\nu+1}\left(j_{\nu,1}\right)<0$,
so $J_\nu$ is negative between its first two positive zeros. It then follows from \eqref{eq:kinterval} that $J_\nu\left(k\right)<0$.

For $\nu>0$, the series implies that $J_\nu'>0$ near zero, so $J_\nu'$ has a zero before $j_{\nu,1}$. By \eqref{eq:besseldiff}, the first positive zero of $\left(z^{-\nu}J_\nu\left(z\right)\right)'$ is $j_{\nu+1,1}$. When $\nu=0$, the two derivatives coincide and equal $-J_1$ \begin{NoHyper}\cite[10.6.3]{DLMF}\end{NoHyper}.

\begin{figure}[!htb]
\centering
\begin{tikzpicture}[scheme,x=1.43cm,y=1cm]
 \fill[sea!5] (5.13562,-1.18) rectangle (6.38016,5.46);
 \foreach \z in {5.13562,6.38016,8.41724}{
  \draw[ink!42,thin,densely dashed] (\z,-1.25)--(\z,5.46);
 }
 \draw[ink!67,densely dashed] (5.90568,-1.25)--(5.90568,5.46);
 \foreach \y in {5.94,3.46,0}{
  \draw[ink!85,->] (-.055,\y)--(8.79,\y) node[right] {$z$};
  \node[ink,left] at (-.03,\y) {\footnotesize $0$};
 }
 \draw[ink!85,->] (0,5.89)--(0,7.96);
 \draw[ink!85,->] (0,2.18)--(0,5.53);
 \draw[ink!85,->] (0,-1.18)--(0,1.98);
 \foreach \y/\v in {7.24/0.1,4.735/0.4,2.8225/-0.2,.97/0.05,-.97/-0.05}{
  \draw[ink!75] (-.04,\y)--(.04,\y);
  \node[left,ink] at (-.03,\y) {\footnotesize $\v$};
 }
 \begin{scope}[shift={(0,5.94)},y=13cm]
  \draw[maincurve] plot coordinates {
    (0,0) (0.085,0.00083) (0.17,0.00306) (0.255,0.00633) (0.34,0.01038)
    (0.425,0.01498) (0.51,0.01995) (0.595,0.02514) (0.68,0.03043) (0.765,0.03573)
    (0.85,0.04098) (0.935,0.04611) (1.02,0.0511) (1.105,0.0559) (1.19,0.06049)
    (1.275,0.06487) (1.36,0.06903) (1.445,0.07296) (1.53,0.07666) (1.615,0.08014)
    (1.7,0.08339) (1.785,0.08644) (1.87,0.08928) (1.955,0.09192) (2.04,0.09437)
    (2.125,0.09664) (2.21,0.09875) (2.295,0.10069) (2.38,0.10249) (2.465,0.10414)
    (2.55,0.10566) (2.635,0.10705) (2.72,0.10832) (2.805,0.10949) (2.89,0.11055)
    (2.975,0.11152) (3.06,0.11239) (3.145,0.11319) (3.23,0.1139) (3.315,0.11454)
    (3.4,0.11512) (3.485,0.11563) (3.57,0.11609) (3.655,0.11649) (3.74,0.11684)
    (3.825,0.11714) (3.91,0.1174) (3.995,0.11761) (4.08,0.1178) (4.165,0.11794)
    (4.25,0.11805) (4.335,0.11814) (4.42,0.11819) (4.505,0.11822) (4.59,0.11822)
    (4.675,0.1182) (4.76,0.11816) (4.845,0.1181) (4.93,0.11803) (5.015,0.11793)
    (5.1,0.11783) (5.13562,0.11778) (5.185,0.1177) (5.27,0.11757) (5.355,0.11742)
    (5.44,0.11726) (5.525,0.11709) (5.61,0.11691) (5.695,0.11672) (5.78,0.11652)
    (5.865,0.11631) (5.90568,0.11621) (5.95,0.1161) (6.035,0.11588) (6.12,0.11566)
    (6.205,0.11543) (6.29,0.11519) (6.38016,0.11494) (6.46,0.11471) (6.545,0.11446)
    (6.63,0.11421) (6.715,0.11396) (6.8,0.1137) (6.885,0.11344) (6.97,0.11318)
    (7.055,0.11291) (7.14,0.11265) (7.225,0.11238) (7.31,0.11211) (7.395,0.11184)
    (7.48,0.11157) (7.565,0.1113) (7.65,0.11102) (7.735,0.11075) (7.82,0.11048)
    (7.905,0.1102) (7.99,0.10993) (8.075,0.10965) (8.16,0.10938) (8.245,0.10911)
    (8.33,0.10883) (8.41724,0.10855)};
  \draw[auxcurve,dash pattern=on 4pt off 1.8pt] plot coordinates {
    (0,0) (0.085,0.00001) (0.17,0.00009) (0.255,0.00027) (0.34,0.00059)
    (0.425,0.00106) (0.51,0.00169) (0.595,0.00247) (0.68,0.00342) (0.765,0.0045)
    (0.85,0.00572) (0.935,0.00706) (1.02,0.0085) (1.105,0.01004) (1.19,0.01166)
    (1.275,0.01334) (1.36,0.01508) (1.445,0.01686) (1.53,0.01866) (1.615,0.02049)
    (1.7,0.02233) (1.785,0.02417) (1.87,0.02601) (1.955,0.02783) (2.04,0.02964)
    (2.125,0.03142) (2.21,0.03318) (2.295,0.03491) (2.38,0.03661) (2.465,0.03827)
    (2.55,0.03989) (2.635,0.04147) (2.72,0.04301) (2.805,0.04451) (2.89,0.04596)
    (2.975,0.04738) (3.06,0.04875) (3.145,0.05007) (3.23,0.05136) (3.315,0.0526)
    (3.4,0.05379) (3.485,0.05495) (3.57,0.05607) (3.655,0.05715) (3.74,0.05818)
    (3.825,0.05918) (3.91,0.06015) (3.995,0.06107) (4.08,0.06196) (4.165,0.06282)
    (4.25,0.06364) (4.335,0.06443) (4.42,0.06519) (4.505,0.06592) (4.59,0.06662)
    (4.675,0.06729) (4.76,0.06793) (4.845,0.06855) (4.93,0.06914) (5.015,0.06971)
    (5.1,0.07025) (5.13562,0.07047) (5.185,0.07077) (5.27,0.07127) (5.355,0.07175)
    (5.44,0.0722) (5.525,0.07264) (5.61,0.07305) (5.695,0.07345) (5.78,0.07383)
    (5.865,0.07419) (5.90568,0.07436) (5.95,0.07454) (6.035,0.07487) (6.12,0.07518)
    (6.205,0.07549) (6.29,0.07577) (6.38016,0.07606) (6.46,0.0763) (6.545,0.07655)
    (6.63,0.07678) (6.715,0.07701) (6.8,0.07722) (6.885,0.07742) (6.97,0.07761)
    (7.055,0.07778) (7.14,0.07795) (7.225,0.07811) (7.31,0.07827) (7.395,0.07841)
    (7.48,0.07854) (7.565,0.07867) (7.65,0.07879) (7.735,0.0789) (7.82,0.079)
    (7.905,0.07909) (7.99,0.07918) (8.075,0.07927) (8.16,0.07934) (8.245,0.07941)
    (8.33,0.07948) (8.41724,0.07954)};
 \end{scope}
 \node[ink,above] at (3.34,7.47) {$e^{-z}I_2\left(z\right)$};
 \node[clay,below] at (4.07,6.66) {$e^{-z}I_3\left(z\right)$};
 \begin{scope}[shift={(0,3.46)},y=3.1875cm]
  \draw[maincurve] plot coordinates {
    (0,0) (0.085,0.0009) (0.17,0.0036) (0.255,0.00808) (0.34,0.01431)
    (0.425,0.02224) (0.51,0.03181) (0.595,0.04296) (0.68,0.0556) (0.765,0.06965)
    (0.85,0.085) (0.935,0.10153) (1.02,0.11913) (1.105,0.13768) (1.19,0.15703)
    (1.275,0.17704) (1.36,0.19756) (1.445,0.21845) (1.53,0.23955) (1.615,0.2607)
    (1.7,0.28174) (1.785,0.30252) (1.87,0.32287) (1.955,0.34265) (2.04,0.3617)
    (2.125,0.37987) (2.21,0.39702) (2.295,0.41301) (2.38,0.42772) (2.465,0.44102)
    (2.55,0.4528) (2.635,0.46295) (2.72,0.47139) (2.805,0.47802) (2.89,0.48279)
    (2.975,0.48563) (3.06,0.48649) (3.145,0.48535) (3.23,0.48217) (3.315,0.47696)
    (3.4,0.46972) (3.485,0.46047) (3.57,0.44924) (3.655,0.43607) (3.74,0.42102)
    (3.825,0.40416) (3.91,0.38558) (3.995,0.36537) (4.08,0.34362) (4.165,0.32046)
    (4.25,0.296) (4.335,0.27038) (4.42,0.24373) (4.505,0.21621) (4.59,0.18796)
    (4.675,0.15914) (4.76,0.1299) (4.845,0.10042) (4.93,0.07086) (5.015,0.04138)
    (5.1,0.01214) (5.13562,0) (5.185,-0.01669) (5.27,-0.04494) (5.355,-0.07247)
    (5.44,-0.09912) (5.525,-0.12474) (5.61,-0.14919) (5.695,-0.17234) (5.78,-0.19406)
    (5.865,-0.21424) (5.90568,-0.22333) (5.95,-0.23278) (6.035,-0.24957) (6.12,-0.26453)
    (6.205,-0.2776) (6.29,-0.2887) (6.38016,-0.29827) (6.46,-0.30483) (6.545,-0.30981)
    (6.63,-0.3127) (6.715,-0.31352) (6.8,-0.31228) (6.885,-0.309) (6.97,-0.30374)
    (7.055,-0.29654) (7.14,-0.28747) (7.225,-0.2766) (7.31,-0.26403) (7.395,-0.24985)
    (7.48,-0.23417) (7.565,-0.2171) (7.65,-0.19878) (7.735,-0.17933) (7.82,-0.15889)
    (7.905,-0.1376) (7.99,-0.11562) (8.075,-0.09309) (8.16,-0.07017) (8.245,-0.04701)
    (8.33,-0.02377) (8.41724,0)};
  \draw[auxcurve,dash pattern=on 4pt off 1.8pt] plot coordinates {
    (0,0) (0.085,0.00001) (0.17,0.0001) (0.255,0.00034) (0.34,0.00081)
    (0.425,0.00158) (0.51,0.00272) (0.595,0.00429) (0.68,0.00636) (0.765,0.00899)
    (0.85,0.01223) (0.935,0.01612) (1.02,0.02071) (1.105,0.02603) (1.19,0.03211)
    (1.275,0.03897) (1.36,0.04662) (1.445,0.05507) (1.53,0.06432) (1.615,0.07435)
    (1.7,0.08515) (1.785,0.09669) (1.87,0.10894) (1.955,0.12185) (2.04,0.13538)
    (2.125,0.14948) (2.21,0.16407) (2.295,0.17908) (2.38,0.19446) (2.465,0.2101)
    (2.55,0.22593) (2.635,0.24186) (2.72,0.25779) (2.805,0.27363) (2.89,0.28927)
    (2.975,0.30462) (3.06,0.31957) (3.145,0.33403) (3.23,0.34788) (3.315,0.36103)
    (3.4,0.37339) (3.485,0.38485) (3.57,0.39532) (3.655,0.40472) (3.74,0.41295)
    (3.825,0.41995) (3.91,0.42564) (3.995,0.42996) (4.08,0.43285) (4.165,0.43426)
    (4.25,0.43414) (4.335,0.43247) (4.42,0.42922) (4.505,0.42437) (4.59,0.41793)
    (4.675,0.40989) (4.76,0.40028) (4.845,0.3891) (4.93,0.3764) (5.015,0.36222)
    (5.1,0.34662) (5.13562,0.33967) (5.185,0.32965) (5.27,0.31138) (5.355,0.2919)
    (5.44,0.27129) (5.525,0.24965) (5.61,0.22708) (5.695,0.20368) (5.78,0.17958)
    (5.865,0.15489) (5.90568,0.1429) (5.95,0.12973) (6.035,0.10424) (6.12,0.07854)
    (6.205,0.05277) (6.29,0.02706) (6.38016,0) (6.46,-0.02365) (6.545,-0.04837)
    (6.63,-0.0725) (6.715,-0.09591) (6.8,-0.11847) (6.885,-0.14007) (6.97,-0.16059)
    (7.055,-0.17992) (7.14,-0.19796) (7.225,-0.21462) (7.31,-0.22981) (7.395,-0.24345)
    (7.48,-0.25547) (7.565,-0.26582) (7.65,-0.27445) (7.735,-0.28131) (7.82,-0.28638)
    (7.905,-0.28964) (7.99,-0.29108) (8.075,-0.29072) (8.16,-0.28855) (8.245,-0.28462)
    (8.33,-0.27895) (8.41724,-0.27138)};
 \end{scope}
 \node[ink,above] at (2.75,5.03) {$J_2\left(z\right)$};
 \node[clay,above] at (4.39,4.88) {$J_3\left(z\right)$};
 \foreach \z in {5.13562,8.41724}{\fill[ink] (\z,3.46) circle (1.65pt);}
 \fill[clay] (6.38016,3.46) circle (1.65pt);
 \begin{scope}[y=19.4cm]
  \draw[accent,fill=sea!10] plot coordinates {
    (0,0) (0.085,0) (0.17,0) (0.255,0) (0.34,0.00002)
    (0.425,0.00005) (0.51,0.00011) (0.595,0.00021) (0.68,0.00038) (0.765,0.00063)
    (0.85,0.00099) (0.935,0.00146) (1.02,0.00207) (1.105,0.00284) (1.19,0.00377)
    (1.275,0.00489) (1.36,0.0062) (1.445,0.0077) (1.53,0.0094) (1.615,0.0113)
    (1.7,0.01339) (1.785,0.01567) (1.87,0.01812) (1.955,0.02074) (2.04,0.0235)
    (2.125,0.02638) (2.21,0.02938) (2.295,0.03245) (2.38,0.03559) (2.465,0.03876)
    (2.55,0.04193) (2.635,0.04509) (2.72,0.0482) (2.805,0.05123) (2.89,0.05417)
    (2.975,0.05698) (3.06,0.05963) (3.145,0.06211) (3.23,0.06439) (3.315,0.06644)
    (3.4,0.06825) (3.485,0.0698) (3.57,0.07108) (3.655,0.07206) (3.74,0.07274)
    (3.825,0.07311) (3.91,0.07316) (3.995,0.07288) (4.08,0.07228) (4.165,0.07135)
    (4.25,0.07009) (4.335,0.06851) (4.42,0.06662) (4.505,0.06442) (4.59,0.06193)
    (4.675,0.05916) (4.76,0.05612) (4.845,0.05284) (4.93,0.04933) (5.015,0.0456)
    (5.1,0.04169) (5.13562,0.04) (5.185,0.03762) (5.27,0.0334) (5.355,0.02907)
    (5.44,0.02465) (5.525,0.02017) (5.61,0.01565) (5.695,0.01111) (5.78,0.0066)
    (5.865,0.00212) (5.90568,0)};
  \def\negativearc{plot coordinates {
    (5.90568,0) (5.95,-0.00229) (6.035,-0.00661) (6.12,-0.01081) (6.205,-0.01486)
    (6.29,-0.01876) (6.38016,-0.02269) (6.46,-0.02597) (6.545,-0.02925) (6.63,-0.03229)
    (6.715,-0.03507) (6.8,-0.03758) (6.885,-0.03981) (6.97,-0.04175) (7.055,-0.04338)
    (7.14,-0.04471) (7.225,-0.04573) (7.31,-0.04643) (7.395,-0.04682) (7.48,-0.04689)
    (7.565,-0.04666) (7.65,-0.04613) (7.735,-0.0453) (7.82,-0.04419) (7.905,-0.0428)
    (7.99,-0.04115) (8.075,-0.03926) (8.16,-0.03713) (8.245,-0.03479) (8.33,-0.03225)
    (8.41724,-0.02946)}}
  \path[fill=clay!12] \negativearc -- (8.41724,0) -- cycle;
  \draw[auxcurve] \negativearc;
 \end{scope}
 \draw[ink!85] (0,0)--(8.55,0);
 \fill[ink] (5.90568,0) circle (1.95pt);
 \node[ink,above] at (3.15,1.49) {$e^{-z}\left(J_2 I_3+I_2 J_3\right)\left(z\right)$};
 \node[sea] at (3.75,.65) {$+$};
 \node[clay] at (7.46,-.44) {$-$};
 \node[below] at (5.13562,-1.25) {$j_{2,1}$};
 \node[below,ink] at (5.90568,-1.25) {$k$};
 \node[below] at (6.38016,-1.25) {$j_{3,1}$};
 \node[below] at (8.41724,-1.25) {$j_{2,2}$};
\end{tikzpicture}
\caption{Zeroes and signs on a common horizontal scale for $n=6$ and $\nu=2$. In the top and bottom panels, the factor $e^{-z}>0$ retains its sign and zeroes. In the shaded band $j_{2,1}<z<j_{3,1}$, the cross product in \eqref{eq:platezero} changes sign at $k$.}
\label{fig:zeros}
\end{figure}
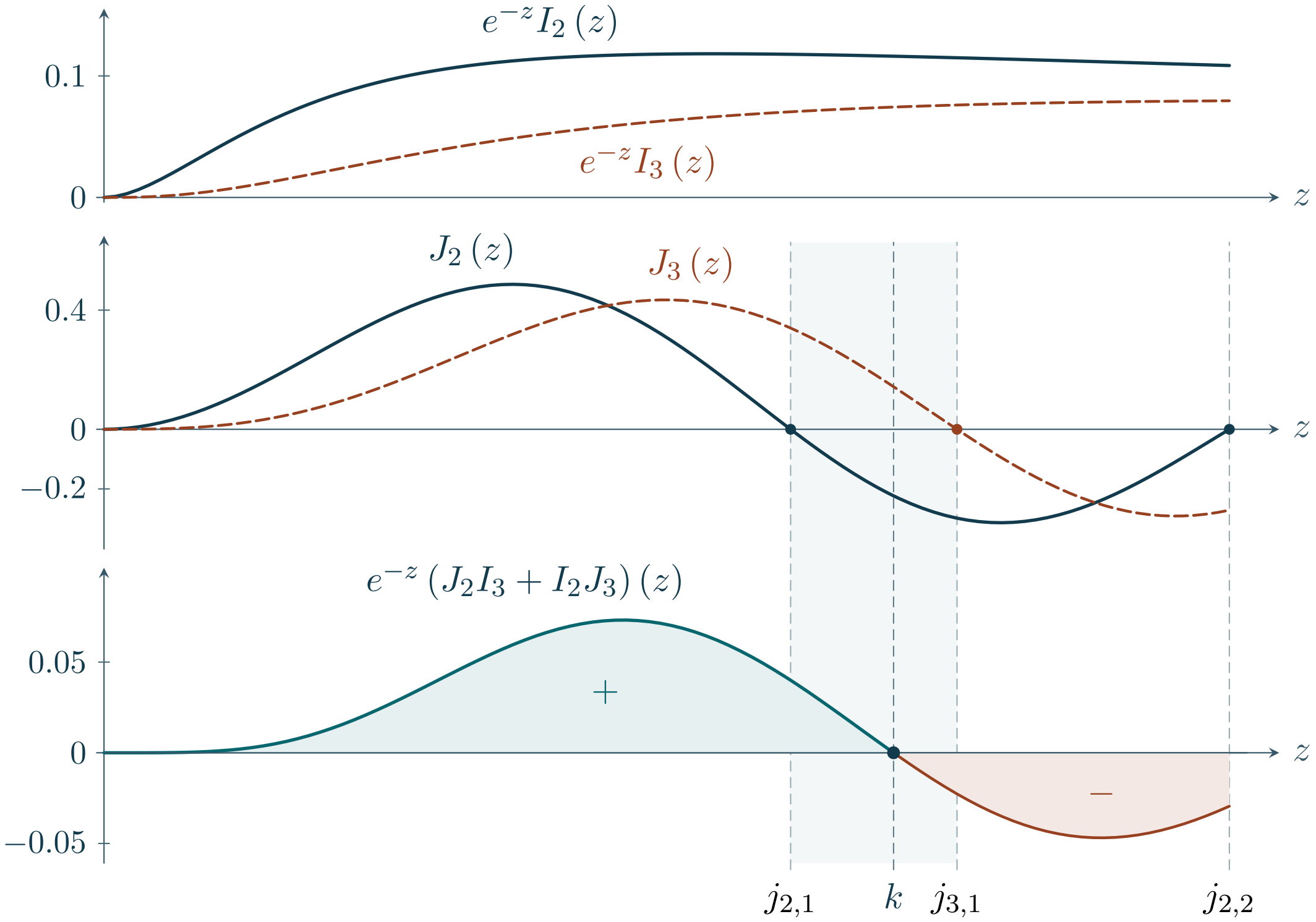

At $z=j_{\nu,1}$, the cross product in \eqref{eq:platezero} becomes $I_\nu J_{\nu+1}>0$, while at $z=j_{\nu+1,1}$ it becomes $J_\nu I_{\nu+1}<0$. By \cite[p.~821, Lemma~3]{ABP}, its second positive zero lies outside $j_{\nu,2}$. Therefore, the cross product is positive on $\left(0,k\right)$ and negative on $\left(k,j_{\nu,2}\right)$. Figure~\ref{fig:zeros} shows a schematic for $n=6$.

We denote by $U_{B_1}$ the first mode on the unit ball normalized
by $U_{B_1}''\left(1\right)=1$. This normalization is possible because, using $U'\left(1\right)=0$ and \eqref{eq:besselradial}, it can be written as
\[
 U''\left(1\right)=\Delta U\left(1\right)
 =k^2\left[c_I I_\nu\left(k\right)-c_J J_\nu\left(k\right)\right]
 =2k^2c_I I_\nu\left(k\right),
\]
where $c_J J_\nu\left(k\right)=-c_I I_\nu\left(k\right)$ by $U\left(1\right)=0$.
If $c_I=0$, then $J_\nu\left(k\right)<0$ implies $c_J=0$, and hence $U\equiv0$. Therefore, the modes may be rescaled so that
$c_I I_\nu\left(k\right)=-c_J J_\nu\left(k\right)=1/\left(2k^2\right)$.
Substitution gives
\begin{subequations}
\begin{align}
 U_{B_1}\left(r\right)
 &=\frac{r^{-\nu}}{2k^2}
 \left(\frac{I_\nu\left(kr\right)}{I_\nu\left(k\right)}
       -\frac{J_\nu\left(kr\right)}{J_\nu\left(k\right)}\right),\label{eq:Uformula}\\
 \Delta U_{B_1}\left(r\right)
 &=\frac{r^{-\nu}}{2}
 \left(\frac{I_\nu\left(kr\right)}{I_\nu\left(k\right)}
       +\frac{J_\nu\left(kr\right)}{J_\nu\left(k\right)}\right).\label{eq:Deltaformula}
\end{align}
\end{subequations}
Since $U_{B_1}''\left(1\right)=1$ and $U_{B_1}\left(1\right)=U_{B_1}'\left(1\right)=0$,
Taylor's formula gives that
\[
 U_{B_1}\left(1-\delta\right)=\tfrac12\delta^2+O\left(\delta^3\right)>0
\]
for sufficiently small $\delta>0$.
Since the eigenvalue is simple, the normalized mode is a multiple of the first positive mode, and the boundary expansion determines the sign of this multiple. Hence $U_{B_1}>0$ in $B_1$.

Differentiating \eqref{eq:Uformula} and \eqref{eq:Deltaformula} and dividing by $r$, we obtain two terms of order $\nu+1$. The subscripts $J$ and $I$ indicate which Bessel function appears in each term. Let
\begin{subequations}
\begin{align}
 W_J\left(r\right)&=-\frac{r^{-\nu-1}J_{\nu+1}\left(kr\right)}
                      {2kJ_\nu\left(k\right)},\label{eq:WJdef}\\
 W_I\left(r\right)&=\frac{r^{-\nu-1}I_{\nu+1}\left(kr\right)}
                      {2kI_\nu\left(k\right)}.\label{eq:WIdef}
\end{align}
\end{subequations}
Both functions are positive on $\left[0,1\right]$. Indeed, $J_{\nu+1}\left(kr\right)>0$ for $0<r\le1$ by \eqref{eq:kinterval}, while $J_\nu\left(k\right)<0$.
Every term in the series for $I_{\nu+1}\left(kr\right)$ is positive for $r>0$, and $I_\nu\left(k\right)>0$.
At the center the leading terms give
\[
 -2kJ_\nu\left(k\right)W_J\left(0\right)
 =2kI_\nu\left(k\right)W_I\left(0\right)
 =\frac{\left(k/2\right)^{\nu+1}}{\Gamma\left(\nu+2\right)}>0.
\]
Dividing \eqref{eq:platezero} by $2kJ_\nu\left(k\right)I_\nu\left(k\right)\ne0$
gives
\[
 -\frac{J_{\nu+1}\left(k\right)}{2kJ_\nu\left(k\right)}
 =\frac{I_{\nu+1}\left(k\right)}{2kI_\nu\left(k\right)},
 \qquad\text{that is,}\qquad W_J\left(1\right)=W_I\left(1\right).
\]

Let $W=W_J-W_I$, $Z=W_J+W_I$, and denote the radial negative derivative of $U_{B_1}$ by $P_{B_1}$. Applying \eqref{eq:besseldiff}
and \eqref{eq:Idiff} to \eqref{eq:Uformula} and \eqref{eq:Deltaformula}
and using \eqref{eq:WJdef} and \eqref{eq:WIdef} gives
\begin{subequations}
\begin{align}
 P_{B_1}&=-U_{B_1}'=rW,\label{eq:Pball}\\
 \left(\Delta U_{B_1}\right)'&=k^2rZ.\label{eq:ballgrad}
\end{align}
\end{subequations}
To determine the sign of $P_{B_1}$, taking $\alpha=\nu+1$ and using \eqref{eq:besselradial}, we have
\[
 \left(r^{n+1}W_J'\right)'=-k^2r^{n+1}W_J,
 \qquad \left(r^{n+1}W_I'\right)'=k^2r^{n+1}W_I.
\]
The power series give $W_J'\left(0\right)=W_I'\left(0\right)=0$.

\begin{figure}[!htb]
\centering
\begin{tikzpicture}[scheme]
 \begin{scope}[x=5.55cm,y=2.13cm]
  \draw[ink,->] (0,-.14)--(1.083,-.14) node[right] {$r$};
  \draw[ink,->] (0,-.14)--(0,1.845);
  \foreach \v in {0,0.5,1,1.5}{
    \draw[ink] (-.014,\v)--(.014,\v) node[pos=0,left] {$\v$};}
  \foreach \z in {0,0.5,1}{
    \draw[ink] (\z,-.17)--(\z,-.11) node[pos=0,below] {$\z$};}
  \draw[ink!45,dashed] (1,-.11)--(1,.054174);
  \draw[maincurve] plot coordinates {
   (0,1.626779) (0.0125,1.626225) (0.025,1.624564) (0.0375,1.621798) (0.05,1.617933)
   (0.0625,1.612974) (0.075,1.60693) (0.0875,1.59981) (0.1,1.591626) (0.1125,1.582391)
   (0.125,1.57212) (0.1375,1.560831) (0.15,1.54854) (0.1625,1.535269) (0.175,1.521037)
   (0.1875,1.505869) (0.2,1.489788) (0.2125,1.47282) (0.225,1.454992) (0.2375,1.436331)
   (0.25,1.416868) (0.2625,1.396633) (0.275,1.375657) (0.2875,1.353973) (0.3,1.331615)
   (0.3125,1.308616) (0.325,1.285012) (0.3375,1.260838) (0.35,1.236131) (0.3625,1.210929)
   (0.375,1.185267) (0.3875,1.159185) (0.4,1.13272) (0.4125,1.105911) (0.425,1.078795)
   (0.4375,1.051412) (0.45,1.0238) (0.4625,0.995998) (0.475,0.968043) (0.4875,0.939974)
   (0.5,0.911829) (0.5125,0.883644) (0.525,0.855458) (0.5375,0.827305) (0.55,0.799222)
   (0.5625,0.771244) (0.575,0.743405) (0.5875,0.715739) (0.6,0.688278) (0.6125,0.661055)
   (0.625,0.6341) (0.6375,0.607442) (0.65,0.581112) (0.6625,0.555136) (0.675,0.52954)
   (0.6875,0.504351) (0.7,0.479592) (0.7125,0.455287) (0.725,0.431457) (0.7375,0.408121)
   (0.75,0.385301) (0.7625,0.363012) (0.775,0.341271) (0.7875,0.320093) (0.8,0.299492)
   (0.8125,0.279481) (0.825,0.260069) (0.8375,0.241266) (0.85,0.223081) (0.8625,0.20552)
   (0.875,0.188588) (0.8875,0.172291) (0.9,0.156629) (0.9125,0.141606) (0.925,0.127221)
   (0.9375,0.113473) (0.95,0.10036) (0.9625,0.087879) (0.975,0.076025) (0.9875,0.064792)
   (1,0.054174)};
  \draw[auxcurve] plot coordinates {
   (0,0.008515) (0.0125,0.008518) (0.025,0.008527) (0.0375,0.008542) (0.05,0.008562)
   (0.0625,0.008588) (0.075,0.00862) (0.0875,0.008659) (0.1,0.008703) (0.1125,0.008753)
   (0.125,0.00881) (0.1375,0.008872) (0.15,0.008941) (0.1625,0.009017) (0.175,0.009099)
   (0.1875,0.009188) (0.2,0.009284) (0.2125,0.009387) (0.225,0.009498) (0.2375,0.009615)
   (0.25,0.009741) (0.2625,0.009874) (0.275,0.010015) (0.2875,0.010165) (0.3,0.010323)
   (0.3125,0.01049) (0.325,0.010666) (0.3375,0.010852) (0.35,0.011047) (0.3625,0.011253)
   (0.375,0.011469) (0.3875,0.011695) (0.4,0.011934) (0.4125,0.012183) (0.425,0.012445)
   (0.4375,0.01272) (0.45,0.013007) (0.4625,0.013309) (0.475,0.013624) (0.4875,0.013954)
   (0.5,0.0143) (0.5125,0.014662) (0.525,0.01504) (0.5375,0.015436) (0.55,0.01585)
   (0.5625,0.016284) (0.575,0.016737) (0.5875,0.01721) (0.6,0.017706) (0.6125,0.018224)
   (0.625,0.018765) (0.6375,0.019332) (0.65,0.019924) (0.6625,0.020543) (0.675,0.021191)
   (0.6875,0.021868) (0.7,0.022576) (0.7125,0.023317) (0.725,0.024092) (0.7375,0.024903)
   (0.75,0.02575) (0.7625,0.026637) (0.775,0.027566) (0.7875,0.028537) (0.8,0.029553)
   (0.8125,0.030617) (0.825,0.03173) (0.8375,0.032895) (0.85,0.034116) (0.8625,0.035393)
   (0.875,0.036731) (0.8875,0.038132) (0.9,0.0396) (0.9125,0.041137) (0.925,0.042748)
   (0.9375,0.044435) (0.95,0.046204) (0.9625,0.048058) (0.975,0.050001) (0.9875,0.052038)
   (1,0.054174)};
  \draw[sea,<->,thick] (.425,.02)--(.425,1.07);
  \node[sea,right] at (.433,.545) {$W$};
  \node[ink] at (.37,1.45) {$W_J$};
  \node[clay] at (.221,.183) {$W_I$};
  \node[ink] at (.77,1.12) {$W_J\left(1\right)=W_I\left(1\right)$};
  \draw[ink,thin,->] (.8,.987)--(.995,.09);
  \fill[ink] (1,.054174) circle (1.5pt);
 \end{scope}
 \begin{scope}[shift={(7.58cm,0cm)}]
  \begin{scope}[x=5.55cm,y=.673cm,shift={(0,4.455)}]
   \draw[ink,->] (0,-4.9)--(1.083,-4.9) node[right] {$z$};
   \draw[ink,->] (0,-4.9)--(0,1.38);
   \foreach \v in {0,-2,-4}{
     \draw[ink] (-.014,\v)--(.014,\v) node[pos=0,left] {$\v$};}
   \foreach \z in {0,0.6,1}{
     \draw[ink] (\z,-5)--(\z,-4.8) node[pos=0,below] {$\z$};}
   \draw[ink!45,dashed] (.6,-4.8)--(.6,-1.156998) (1,-4.8)--(1,-2.63);
   \draw[auxcurve] (0,1.053025)--(1,-2.630347);
   \draw[maincurve,->] plot coordinates {
   (0,0.481353) (0.01,0.459273) (0.02,0.437086) (0.03,0.414789) (0.04,0.392382)
   (0.05,0.369862) (0.06,0.347227) (0.07,0.324475) (0.08,0.301603) (0.09,0.27861)
   (0.1,0.255492) (0.11,0.232247) (0.12,0.208874) (0.13,0.185368) (0.14,0.161727)
   (0.15,0.137949) (0.16,0.114031) (0.17,0.089968) (0.18,0.065759) (0.19,0.0414)
   (0.2,0.016887) (0.21,-0.007783) (0.22,-0.032613) (0.23,-0.057609) (0.24,-0.082773)
   (0.25,-0.10811) (0.26,-0.133625) (0.27,-0.159321) (0.28,-0.185204) (0.29,-0.211278)
   (0.3,-0.237549) (0.31,-0.264022) (0.32,-0.290703) (0.33,-0.317597) (0.34,-0.34471)
   (0.35,-0.37205) (0.36,-0.399623) (0.37,-0.427436) (0.38,-0.455496) (0.39,-0.483811)
   (0.4,-0.512389) (0.41,-0.54124) (0.42,-0.570371) (0.43,-0.599794) (0.44,-0.629517)
   (0.45,-0.659551) (0.46,-0.689908) (0.47,-0.720599) (0.48,-0.751638) (0.49,-0.783037)
   (0.5,-0.81481) (0.51,-0.846973) (0.52,-0.879542) (0.53,-0.912533) (0.54,-0.945965)
   (0.55,-0.979858) (0.56,-1.014231) (0.57,-1.049107) (0.58,-1.084509) (0.59,-1.120464)
   (0.6,-1.156998) (0.61,-1.194142) (0.62,-1.231926) (0.63,-1.270385) (0.64,-1.309558)
   (0.65,-1.349483) (0.66,-1.390206) (0.67,-1.431774) (0.68,-1.47424) (0.69,-1.517662)
   (0.7,-1.562102) (0.71,-1.607631) (0.72,-1.654326) (0.73,-1.702273) (0.74,-1.751568)
   (0.75,-1.802316) (0.76,-1.85464) (0.77,-1.908673) (0.78,-1.964569) (0.79,-2.022505)
   (0.8,-2.08268) (0.81,-2.145327) (0.82,-2.210717) (0.83,-2.279164) (0.84,-2.351044)
   (0.85,-2.426803) (0.86,-2.506981) (0.87,-2.592237) (0.88,-2.683391) (0.89,-2.781474)
   (0.9,-2.887817) (0.907,-2.968086) (0.914,-3.054016) (0.92,-3.132902) (0.926,-3.217413)
   (0.932,-3.308505) (0.938,-3.407396) (0.944,-3.515681) (0.95,-3.635495) (0.954,-3.723192)
   (0.958,-3.818471) (0.962,-3.922854) (0.966,-4.038372) (0.97,-4.16782) (0.973,-4.276389)
   (0.976,-4.397376) (0.979,-4.534107) (0.98,-4.583963)};
   \fill[ink] (.6,-1.156998) circle (1.55pt);
   \node[clay] at (.787,.44) {tangent};
   \draw[clay,thin,->] (.789,.12)--(.87,-2.065);
   \node[ink] at (.287,-2.94) {$\log W\left(\sqrt z\right)$};
   \draw[ink,thin,->] (.338,-2.49)--(.41,-.65);
  \end{scope}
 \end{scope}
\end{tikzpicture}
\caption{The ball mode in dimension six. On the left the vertical
distance between the curves is $W=W_J-W_I$. On the right the
tangent to $z\mapsto\log W\left(\sqrt z\right)$ at $z=r^2=0.6$ lies above
the graph. The logarithm tends to $-\infty$ as $z\uparrow1$.}
\label{fig:profiles}
\end{figure}
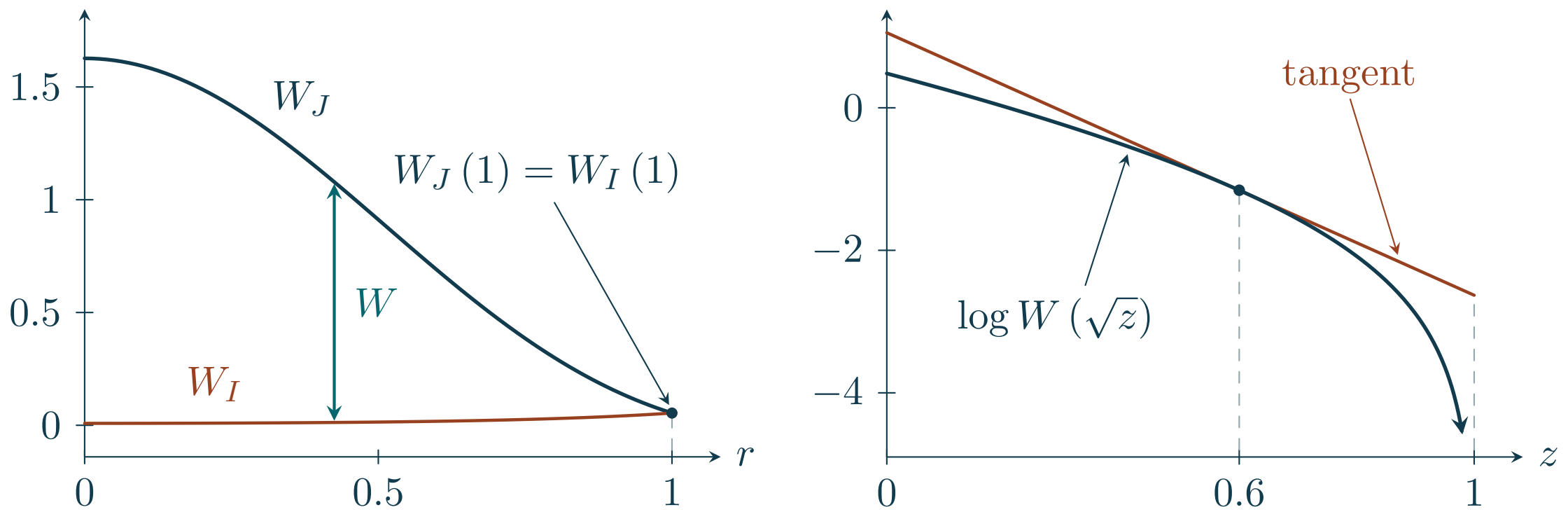

When $0<r\le1$, integrating gives
\begin{subequations}
\begin{align}
 -r^{n+1}W_J'\left(r\right)&=k^2\int_0^r t^{n+1}W_J\left(t\right)\dd t>0,\label{eq:WJsign}\\
 r^{n+1}W_I'\left(r\right)&=k^2\int_0^r t^{n+1}W_I\left(t\right)\dd t>0.\label{eq:WIsign}
\end{align}
\end{subequations}
Since $W_J$ is strictly decreasing and $W_I$ strictly increases to their common boundary value, when $0\le r<1$
\[
 W_J\left(r\right)>W_J\left(1\right)=W_I\left(1\right)>W_I\left(r\right)>0.
\]
The left panel of Figure~\ref{fig:profiles} shows the gap $W=W_J-W_I$. It decreases strictly to zero, and $0<W<Z$ on $\left[0,1\right)$.
By \eqref{eq:Pball}, $U_{B_1}'<0$ for $0<r<1$,
and $P_{B_1}$ is the gradient magnitude of $U_{B_1}$.

Subtracting and adding the two radial equations, respectively, gives
\begin{subequations}
\begin{align}
 W''+\frac{n+1}{r}W'&=-k^2Z,\label{eq:w}\\
 Z''+\frac{n+1}{r}Z'&=-k^2W.\label{eq:zode}
\end{align}
\end{subequations}
The boundary data determine the leading term in the expansion at $r=1$. Since $P_{B_1}'=W+rW'$ by \eqref{eq:Pball} and $W\left(1\right)=0$,
\begin{equation}\label{eq:Wboundary}
 W'\left(1\right)=P_{B_1}'\left(1\right)=-U_{B_1}''\left(1\right)=-1.
\end{equation}
Let $\gamma$ denote the outward radial derivative of $\Delta U_{B_1}$ at the boundary. Since $W_J\left(1\right)=W_I\left(1\right)$, we have
$Z\left(1\right)=2W_I\left(1\right)$. Thus \eqref{eq:ballgrad} and
\eqref{eq:WIdef} give
\begin{equation}\label{eq:gamma}
 \gamma:=\left(\Delta U_{B_1}\right)'\left(1\right)
 =k^2 Z\left(1\right)=2k^2W_I\left(1\right)
 =k\frac{I_{\nu+1}\left(k\right)}{I_\nu\left(k\right)}>0.
\end{equation}

\begin{lemma}\label{lem:source}
For $0<r<1$,
\[
 -\frac{rW_J'}{W_J}\ge\frac{k^2r^2}{n+2}
 \ge\frac{rW_I'}{W_I}>0.
\]
Moreover $z\mapsto\log W\left(\sqrt z\right)$ is strictly decreasing
and strictly concave for $0\le z<1$.
\end{lemma}
\begin{proof}
For $0<t<r$, we have $W_J\left(t\right)>W_J\left(r\right)$ and
$W_I\left(t\right)<W_I\left(r\right)$. Dividing the identities in
\eqref{eq:WJsign} and \eqref{eq:WIsign} by the corresponding positive factors gives
\begin{align*}
 -\frac{rW_J'\left(r\right)}{W_J\left(r\right)}
 &=\frac{k^2}{r^n}\int_0^r t^{n+1}\frac{W_J\left(t\right)}{W_J\left(r\right)}\dd t
 \ge\frac{k^2r^2}{n+2},\\
 \frac{rW_I'\left(r\right)}{W_I\left(r\right)}
 &=\frac{k^2}{r^n}\int_0^r t^{n+1}\frac{W_I\left(t\right)}{W_I\left(r\right)}\dd t
 \le\frac{k^2r^2}{n+2}.
\end{align*}
Adding the logarithmic derivatives yields
\begin{equation}\label{eq:proddecay}
 \left(W_JW_I\right)'=W_JW_I\left(\frac{W_J'}{W_J}+\frac{W_I'}{W_I}\right)\le0.
\end{equation}

Now consider the second assertion. Using the product formula for $J_{\nu+1}$
\begin{NoHyper}\cite[10.21.15]{DLMF}\end{NoHyper}. Let $z=r^2$, then
\[
 \frac{W_J\left(\sqrt z\right)}{W_J\left(0\right)}
 =\prod_{i=1}^{+\infty}\left(1-\frac{k^2z}{j_{\nu+1,i}^2}\right).
\]
All factors are positive for $0\le z\le1$ by \eqref{eq:kinterval}.
For each integer $i\ge1$,
\begin{align*}
 \frac{\dd}{\dd z}\log\left(1-\frac{k^2z}{j_{\nu+1,i}^2}\right)
 &=-\frac{k^2}{j_{\nu+1,i}^2-k^2z}<0,\\
 \frac{\dd^2}{\dd z^2}\log\left(1-\frac{k^2z}{j_{\nu+1,i}^2}\right)
 &=-\frac{k^4}{\left(j_{\nu+1,i}^2-k^2z\right)^2}<0.
\end{align*}
Separate the first logarithm from the sum. The sum of the remaining terms is concave, because the concavity inequality for each finite sum can be taken to the pointwise limit. Since the product is positive, this limit is finite. Adding back the strictly concave first term proves that $\log W_J\left(\sqrt z\right)$ is strictly concave.

In the rest of this proof all the functions take values at $\sqrt z$, and their derivatives are all taken with respect to $z$. Since $-\log W_J$ is increasing and convex, its exponential is also increasing and convex. Specifically,
\[
 \frac{\dd^2}{\dd z^2}\frac1{W_J}
 =\frac1{W_J}\left[
    \left(\frac{\dd}{\dd z}\log W_J\right)^2
       -\frac{\dd^2}{\dd z^2}\log W_J\right]\ge0.
\]
The coefficients of the power series of $W_I$ in $z$ are all positive.
Therefore, the first and second derivatives of $W_I$ and $1/W_J$ are both nonnegative. The product rule gives
\[
 \frac{\dd^2}{\dd z^2}\frac{W_I}{W_J}
 =\frac1{W_J}\frac{\dd^2 W_I}{\dd z^2}
 +2\frac{\dd W_I}{\dd z}\frac{\dd}{\dd z}\frac1{W_J}
 +W_I\frac{\dd^2}{\dd z^2}\frac1{W_J}\ge0.
\]
Thus $1-W_I/W_J$ is concave and positive when $z<1$.
Concavity is preserved under composition with an increasing concave logarithmic function. It follows that
\[
 \log W=\log W_J+\log\left(1-W_I/W_J\right)
\]
is strictly concave.
Its strict decreasing property follows from $W'<0$ in the radial variable.
\end{proof}

\subsection{The quotient of the mode and its gradient}

Multiplying a function by a nonzero constant does not change the ratio of its absolute value to the magnitude of its gradient.
We use this ratio to determine where on the ball to compare a
given function with the first mode. Put
\begin{equation}\label{eq:sdef}
 s\left(r\right)=\frac{U_{B_1}\left(r\right)}{P_{B_1}\left(r\right)}
 \qquad\left(0<r<1\right).
\end{equation}
The radial second derivative divided by $P_{B_1}$ is
\begin{equation}\label{eq:A}
 A=\frac{U_{B_1}''}{P_{B_1}}=-\frac{P_{B_1}'}{P_{B_1}}.
\end{equation}
For a unit vector $\tau$ orthogonal to $x$, where $r=\left\lvert x\right\rvert$,
we have $\left\lvert x+t\tau\right\rvert=\sqrt{r^2+t^2}$. Hence, the second derivative in the tangential direction is
\begin{equation}\label{eq:tangentsecond}
 \left.\frac{\dd^2}{\dd t^2}U_{B_1}\left(\sqrt{r^2+t^2}\right)
 \right|_{t=0}=\frac{U_{B_1}'\left(r\right)}r
 =-\frac{P_{B_1}\left(r\right)}r.
\end{equation}
The mixed radial and tangential derivatives vanish because
$\nabla U_{B_1}=U_{B_1}'x/r$, and $x/r$ remains constant along radial rays. Thus the trace of the Hessian
(with $m=n-1$ tangential directions) is
\begin{equation}\label{eq:traceball}
 \Delta U_{B_1}=-P_{B_1}'-\frac mrP_{B_1}
              =\left(A-\frac mr\right)P_{B_1}.
\end{equation}
Taking the directional derivative along the radius, and using \eqref{eq:Pball} and \eqref{eq:ballgrad}, we write it as
\begin{equation}\label{eq:V}
 V=\frac{\left(\Delta U_{B_1}\right)'}{P_{B_1}}
   =k^2\frac ZW>0.
\end{equation}

Differentiating \eqref{eq:sdef} and using \eqref{eq:A} yields
\begin{equation}\label{eq:b}
 b:=-s'=1+s\frac{P_{B_1}'}{P_{B_1}}=1-sA.
\end{equation}
Similarly, differentiating \eqref{eq:traceball} and dividing by $P_{B_1}$ gives $V=A'+m/r^2-A\left(A-m/r\right)$. Therefore
\begin{equation}\label{eq:Aode}
 A'=A^2-\frac mr A-\frac m{r^2}+V.
\end{equation}
The radial equation
$\left(\Delta U_{B_1}\right)''+\frac mr\left(\Delta U_{B_1}\right)'=\Lam U_{B_1}$
and \eqref{eq:V} give
\begin{equation}\label{eq:Vode}
 V'=\frac{\left(\Delta U_{B_1}\right)''}{P_{B_1}}+AV
    =\left(A-\frac mr\right)V+\Lam s.
\end{equation}

\begin{lemma}\label{lem:coordinate}
The map $r\mapsto s\left(r\right)$ is a smooth decreasing bijection
from $\left(0,1\right)$ onto $\left(0,+\infty\right)$, and
\begin{equation}\label{eq:strictcoord}
 0<s\left(A+\frac1r\right)<1.
\end{equation}
\end{lemma}
\begin{proof}
By \eqref{eq:Pball} and \eqref{eq:A},
\begin{equation}\label{eq:Alog}
 A+\frac1r=-\frac{W'}W>0.
\end{equation}
By Lemma~\ref{lem:source} the graph of $z\mapsto\log W\left(\sqrt z\right)$
lies below its tangent at $z=r^2$ (right panel of Figure~\ref{fig:profiles}).
The slope here is $W'\left(r\right)/\left(2rW\left(r\right)\right)$.
Evaluating the tangent at $z=t^2$ for $r\le t<1$, we obtain
\[
 \log\frac{W\left(t\right)}{W\left(r\right)}
 \le-\frac{A+1/r}{2r}\left(t^2-r^2\right),
\]
Where $A$ is evaluated at $r$. Since $U_{B_1}\left(1\right)=0$ and
$-U_{B_1}'\left(t\right)=P_{B_1}\left(t\right)=tW\left(t\right)$, we have
\begin{align*}
 s\left(r\right)
 &=\frac{\int_r^1 P_{B_1}\left(t\right)\dd t}{P_{B_1}\left(r\right)}
 =\frac1r\int_r^1 t\,\frac{W\left(t\right)}{W\left(r\right)}\dd t\\
 &\le\frac1r\int_r^1 t
 \exp\left[-\frac{A+1/r}{2r}\left(t^2-r^2\right)\right]\dd t\\
 &=\frac{1-\exp\left[-\left(A+1/r\right)\left(1-r^2\right)/\left(2r\right)\right]}{A+1/r}
 <\frac1{A+1/r}.
\end{align*}
This proves \eqref{eq:strictcoord}.
In particular, from \eqref{eq:b} we obtain
\begin{equation}\label{eq:bpositive}
 -s'=b=1-s\left(A+\frac1r\right)+\frac sr>\frac sr>0.
\end{equation}
At the center, \eqref{eq:Pball} and \eqref{eq:sdef} give
\begin{equation}\label{eq:scenter}
 rs=\frac{U_{B_1}}{W}
 =\frac{U_{B_1}\left(0\right)}{W\left(0\right)}+O\left(r^2\right),
\end{equation}
since $U_{B_1}$ and $W$ are both even functions, with positive values at zero.
At the boundary, let $\delta=1-r$. The clamped boundary condition and
\eqref{eq:Wboundary} give $P_{B_1}=\delta+O\left(\delta^2\right)$.
Integrating $P_{B_1}=-U_{B_1}'$ from $r$ to $1$ yields
$U_{B_1}=\delta^2/2+O\left(\delta^3\right)$. Therefore
\begin{equation}\label{eq:sends}
 s=\frac{\delta^2/2+O\left(\delta^3\right)}
          {\delta+O\left(\delta^2\right)}
   =\frac{\delta}{2}+O\left(\delta^2\right).
\end{equation}
Both series converge near $r=1$. After canceling a factor of $\delta$, we obtain an analytic quotient, whose denominator equals $1$ at $\delta=0$. Thus $s\left(1\right)=0$ and $s'\left(1\right)=-1/2$, since $d\delta/dr=-1$. By \eqref{eq:scenter}, $s\to+\infty$ as $r\downarrow0$. Together with \eqref{eq:bpositive}, this proves the stated bijection.
\end{proof}

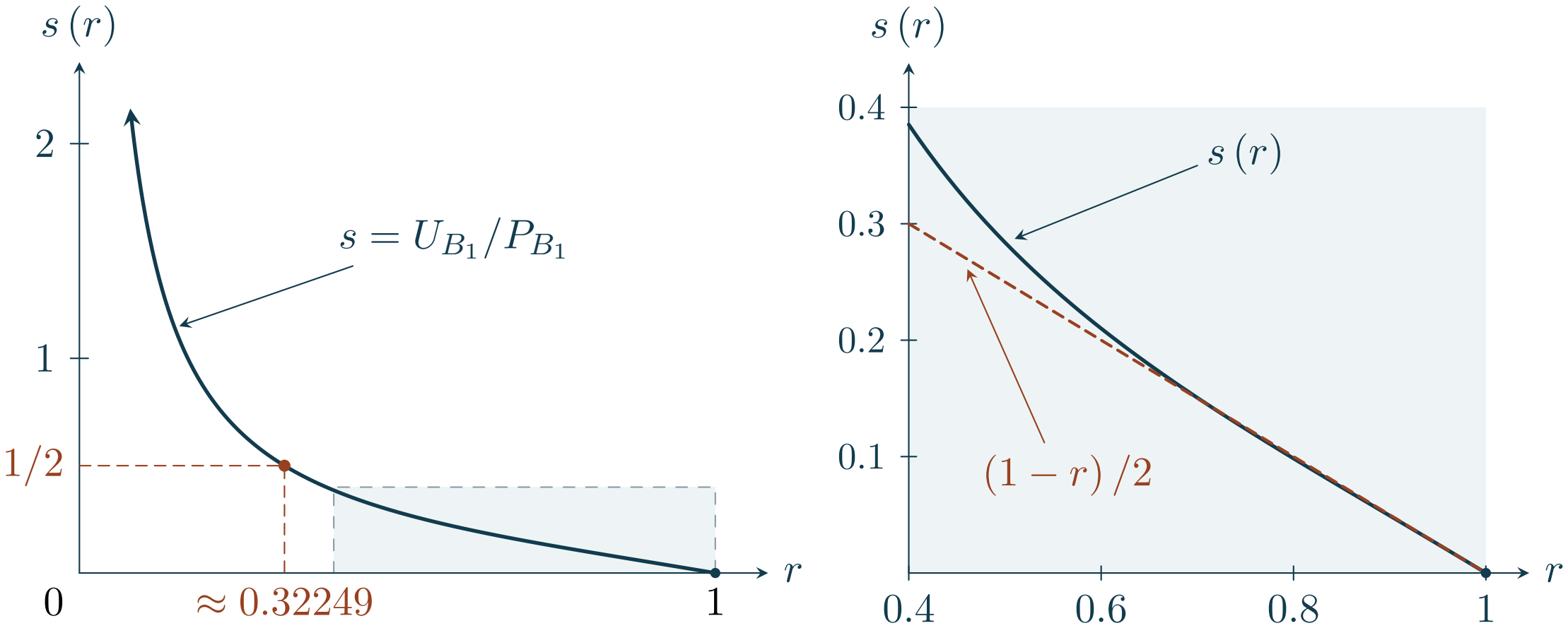
\begin{figure}[!htb]
\centering
\begin{tikzpicture}[scheme]
 \begin{scope}[x=5.95cm,y=2.01cm]
  \fill[sea!7] (.4,0) rectangle (1,.4);
  \draw[ink!50,dashed] (.4,0)--(.4,.4)--(1,.4)--(1,0);
  \draw[ink,->] (0,0)--(1.083,0) node[right] {$r$};
  \draw[ink,->] (0,0)--(0,2.38) node[above] {$s\left(r\right)$};
  \node[below left] at (0,0) {$0$};
  \foreach \v in {1,2}{\draw[ink] (-.014,\v)--(.014,\v) node[pos=0,left] {$\v$};}
  \draw[clay,densely dashed] (0,.5)--(0.322489,.5)--(0.322489,0);
  \node[clay,left] at (0,.5) {$1/2$};
  \node[clay,below] at (0.322489,0) {$\approx 0.32249$};
  \node[below] at (1,0) {$1$};
  \draw[maincurve,->] plot coordinates {
   (1,0) (0.99,0.00499) (0.98,0.009961) (0.97,0.014914) (0.96,0.019851)
   (0.95,0.024773) (0.94,0.029682) (0.93,0.034581) (0.92,0.03947) (0.91,0.044354)
   (0.9,0.049233) (0.89,0.054111) (0.88,0.058989) (0.87,0.063872) (0.86,0.06876)
   (0.85,0.073658) (0.84,0.078568) (0.83,0.083493) (0.82,0.088437) (0.81,0.093403)
   (0.8,0.098394) (0.79,0.103414) (0.78,0.108466) (0.77,0.113555) (0.76,0.118683)
   (0.75,0.123856) (0.74,0.129076) (0.73,0.13435) (0.72,0.139681) (0.71,0.145073)
   (0.7,0.150532) (0.69,0.156063) (0.68,0.161672) (0.67,0.167363) (0.66,0.173143)
   (0.65,0.179017) (0.64,0.184993) (0.63,0.191077) (0.62,0.197276) (0.61,0.203598)
   (0.6,0.210051) (0.59,0.216643) (0.58,0.223383) (0.57,0.230281) (0.56,0.237348)
   (0.55,0.244593) (0.54,0.252028) (0.53,0.259667) (0.52,0.267521) (0.51,0.275607)
   (0.5,0.283938) (0.49,0.292532) (0.48,0.301406) (0.47,0.31058) (0.46,0.320074)
   (0.45,0.329913) (0.44,0.340119) (0.43,0.350722) (0.42,0.361749) (0.41,0.373234)
   (0.4,0.385212) (0.39,0.397722) (0.38,0.410808) (0.37,0.424518) (0.36,0.438905)
   (0.35,0.454027) (0.345,0.461885) (0.34,0.469952) (0.335,0.478239) (0.33,0.486754)
   (0.325,0.495509) (0.322489,0.5) (0.32,0.504515) (0.315,0.513785) (0.31,0.52333)
   (0.305,0.533166) (0.3,0.543305) (0.295,0.553765) (0.29,0.564562) (0.285,0.575714)
   (0.28,0.587239) (0.275,0.599159) (0.27,0.611495) (0.265,0.624271) (0.26,0.637513)
   (0.255,0.651247) (0.25,0.665505) (0.245,0.680318) (0.24,0.69572) (0.235,0.71175)
   (0.23,0.728449) (0.225,0.745861) (0.22,0.764035) (0.215,0.783025) (0.21,0.802888)
   (0.205,0.823689) (0.2,0.845499) (0.195,0.868394) (0.19,0.892462) (0.185,0.917796)
   (0.18,0.944503) (0.175,0.972701) (0.17,1.002521) (0.165,1.03411) (0.16,1.067636)
   (0.155,1.103284) (0.15,1.141269) (0.145,1.181831) (0.14,1.225246) (0.135,1.271833)
   (0.13,1.321956) (0.125,1.376041) (0.12,1.434583) (0.115,1.498163) (0.11,1.567468)
   (0.105,1.643317) (0.1,1.726691) (0.099,1.744369) (0.096,1.799598) (0.093,1.858367)
   (0.09,1.921031) (0.088,1.965167) (0.086,2.011344) (0.084,2.059709) (0.082,2.110422)
   (0.08,2.163659)};
  \fill[clay] (0.322489,.5) circle (1.6pt);
  \fill[ink] (1,0) circle (1.35pt);
  \node[ink] at (.59,1.56) {$s=U_{B_1}/P_{B_1}$};
  \draw[ink,thin,->] (.43,1.43)--(.157,1.15);
 \end{scope}
 \begin{scope}[shift={(7.76cm,0)},x=9cm,y=10.9cm]
  \begin{scope}[shift={(-.4,0)}]
   \fill[sea!7] (.4,0) rectangle (1,.4);
   \draw[ink,->] (.4,0)--(1.045,0) node[right] {$r$};
   \draw[ink,->] (.4,0)--(.4,.438) node[above] {$s\left(r\right)$};
   \foreach \v in {0.1,0.2,0.3,0.4}{\draw[ink] (.392,\v)--(.408,\v) node[pos=0,left] {\footnotesize $\v$};}
   \foreach \z in {0.4,0.6,0.8,1}{\draw[ink] (\z,-.006)--(\z,.006) node[pos=0,below] {$\z$};}
   \draw[maincurve] plot coordinates {
   (0.4,0.385212) (0.41,0.373234) (0.42,0.361749) (0.43,0.350722) (0.44,0.340119)
   (0.45,0.329913) (0.46,0.320074) (0.47,0.31058) (0.48,0.301406) (0.49,0.292532)
   (0.5,0.283938) (0.51,0.275607) (0.52,0.267521) (0.53,0.259667) (0.54,0.252028)
   (0.55,0.244593) (0.56,0.237348) (0.57,0.230281) (0.58,0.223383) (0.59,0.216643)
   (0.6,0.210051) (0.61,0.203598) (0.62,0.197276) (0.63,0.191077) (0.64,0.184993)
   (0.65,0.179017) (0.66,0.173143) (0.67,0.167363) (0.68,0.161672) (0.69,0.156063)
   (0.7,0.150532) (0.71,0.145073) (0.72,0.139681) (0.73,0.13435) (0.74,0.129076)
   (0.75,0.123856) (0.76,0.118683) (0.77,0.113555) (0.78,0.108466) (0.79,0.103414)
   (0.8,0.098394) (0.81,0.093403) (0.82,0.088437) (0.83,0.083493) (0.84,0.078568)
   (0.85,0.073658) (0.86,0.06876) (0.87,0.063872) (0.88,0.058989) (0.89,0.054111)
   (0.9,0.049233) (0.91,0.044354) (0.92,0.03947) (0.93,0.034581) (0.94,0.029682)
   (0.95,0.024773) (0.96,0.019851) (0.97,0.014914) (0.98,0.009961) (0.99,0.00499)
   (1,0)};
   \draw[clay,line width=.8pt,dash pattern=on 3pt off 2pt] (.4,.3)--(1,0);
   \fill[ink] (1,0) circle (1.35pt);
   \node[ink] at (.75,.36) {$s\left(r\right)$};
   \draw[ink,thin,->] (.7,.35)--(.51,.287);
   \node[clay] at (.565,.084) {$\left(1-r\right)/2$};
   \draw[clay,thin,->] (.541,.112)--(.461,.261);
  \end{scope}
 \end{scope}
\end{tikzpicture}
\caption{The ratio $s$ when $n=6$. On the left the horizontal
line at height $1/2$ intersects the graph at $r\approx 0.32249$. The right panel enlarges the shaded rectangle. By \eqref{eq:sends}, the dashed line $s=\left(1-r\right)/2$ is tangent to the curve at $r=1$.}
\label{fig:s}
\end{figure}

Thus, every positive value of $\left\lvert u\right\rvert/\left\lvert\nabla u\right\rvert$ determines a unique radius.
For $0<r<1$, substituting \eqref{eq:Uformula}, \eqref{eq:Pball},
\eqref{eq:WJdef} and \eqref{eq:WIdef} into \eqref{eq:sdef} yields
\[
 s\left(r\right)=
 \frac{I_\nu\left(k\right)J_\nu\left(kr\right)-J_\nu\left(k\right)I_\nu\left(kr\right)}
 {k\left[I_\nu\left(k\right)J_{\nu+1}\left(kr\right)+J_\nu\left(k\right)I_{\nu+1}\left(kr\right)\right]}.
\]
Figure~\ref{fig:s} shows the graph of this function for $\nu=2$,
with $k\approx5.90568$ from \eqref{eq:platezero}.

\subsection{The transformation and the Hessian identity}

To obtain the upper bound in \eqref{eq:target}, we first match the function values and gradients to a certain multiple of a ball mode. The difference between two Hessians yields a nonnegative remainder term in terms of the square of its norm. Choose $f$ so that the remaining terms after subtracting this square can be expressed in terms of $F=Pf\left(v/P\right)$ and its first derivatives, where, in a neighborhood of the point under consideration, $v$ is a positive $C^2$ function and $P=\left\lvert\nabla v\right\rvert$.

We first determine the radial flux for which the ball gives
equality. At $P>0$, define  $r=r\left(x\right)$ by $s\left(r\right)=v/P$.
Scale the ball mode so that the magnitude of its gradient at radius $r$ is $P$, and choose a comparison point so that the two gradients agree. Take the first coordinate in their common direction. By
\eqref{eq:tangentsecond}, the tangential components of the scaled Hessian are $-P/r$.
Let $v_{ii}$ denote the diagonal entries of $D^2v$. Then the linear
terms in the tangential part of
$\left\lvert D^2v\right\rvert^2$ minus the squared Hessian difference
are
\[
 -\frac{2P}{r}\sum_{i=2}^n v_{ii}
 =-\frac{2P}{r}\Delta v+\frac{2P}{r}v_{11}.
\]
Adding $\operatorname{div}\left(\left(2P/r\right)\nabla v\right)$
cancels the trace term. In this divergence $r$ varies with
$v/P$. For the ball mode $r=\left\lvert x\right\rvert$.

On the ball, the product rule gives
\[
 \operatorname{div}\left(D^2U_{B_1}\nabla U_{B_1}
              -U_{B_1}\nabla\Delta U_{B_1}\right)
 =\left\lvert D^2 U_{B_1}\right\rvert^2-\Lam U_{B_1}^2.
\]
Indeed, the two terms containing $\nabla\Delta U_{B_1}\cdot\nabla U_{B_1}$ cancel,
and $\Delta^2 U_{B_1}=\Lam U_{B_1}$. Due to
$\nabla U_{B_1}=-P_{B_1}x/r$, \eqref{eq:sdef}, \eqref{eq:A}
and \eqref{eq:V} give the corrected flux explicitly,
\begin{align*}
 &D^2U_{B_1}\nabla U_{B_1}-U_{B_1}\nabla\Delta U_{B_1}
       +\frac{2P_{B_1}}{r}\nabla U_{B_1}\\
 &\qquad=-P_{B_1}^2\left(A+sV+\frac2r\right)\frac xr.
\end{align*}
The coefficient in parentheses is the $L$ mentioned below. Matching this flux to $-H\varphi^2 x/r$ in the radial calculation in the introduction gives $H\varphi^2=LP_{B_1}^2$. Once $\varphi$ is chosen, the slope is fixed. Choose its negative logarithmic derivative $y$ to match the remaining coefficients of the second derivative in the direction of the gradient.

For $0<r<1$, let
\begin{subequations}
\begin{align}
 L&=A+sV+\frac2r,\label{eq:newL}\\
 y&=\frac{\left(A+1/r\right)^2+V}{L}.\label{eq:y}
\end{align}
\end{subequations}
From \eqref{eq:Alog} and \eqref{eq:V},
$L=\left(A+1/r\right)+sV+1/r>0$, and $y>0$.
By Lemma~\ref{lem:coordinate}, the value $s=s\left(r\right)$ in \eqref{eq:sdef}
traverses $\left(0,+\infty\right)$ exactly once. From \eqref{eq:bpositive},
$s'=-b<0$, so the inverse function is smooth on this interval. Define $f$ by the following formula
\begin{equation}\label{eq:f}
 f\left(0\right)=1,\qquad
 f\left(s\left(r\right)\right)
 =\exp\left(\int_r^1\left(y\left(t\right)-A\left(t\right)\right)\dd t\right).
\end{equation}

To check the convergence of this integral, we first subtract $AL$ from $Ly$ using \eqref{eq:newL} and \eqref{eq:y}. The terms in $A^2$ and $2A/r$ cancel, leaving
\begin{equation}\label{eq:newy}
 L\left(y-A\right)
 =\left(1-sA\right)V+\frac1{r^2}=bV+\frac1{r^2}
\end{equation}
by \eqref{eq:b}.
The boundary terms need only be computed up to the order required for the comparison tangent.
Recall \eqref{eq:gamma}, $\gamma=\left(\Delta U_{B_1}\right)'\left(1\right)$.
Differentiating \eqref{eq:traceball} at $r=1$ gives
\[
 \gamma=-P_{B_1}''\left(1\right)-mP_{B_1}'\left(1\right)+mP_{B_1}\left(1\right)
       =-P_{B_1}''\left(1\right)+m,
\]
where $P_{B_1}\left(1\right)=0$ and $P_{B_1}'\left(1\right)=-1$ by
\eqref{eq:Wboundary}.
Therefore, when $\delta=1-r\downarrow0$,
\begin{subequations}
\begin{align}
 P_{B_1}&=\delta+\frac{m-\gamma}{2}\delta^2+O\left(\delta^3\right),
       \label{eq:Pboundary}\\
 -P_{B_1}'&=1+\left(m-\gamma\right)\delta+O\left(\delta^2\right).
       \label{eq:Pprimeboundary}
\end{align}
\end{subequations}
Taking the quotient of \eqref{eq:Pprimeboundary} and
\eqref{eq:Pboundary} in \eqref{eq:A}, we obtain
\begin{equation}\label{eq:Aboundary}
\begin{aligned}
 A&=\frac1\delta\,
 \frac{1+\left(m-\gamma\right)\delta+O\left(\delta^2\right)}
      {1+\frac12\left(m-\gamma\right)\delta+O\left(\delta^2\right)}\\
 &=\frac1\delta\left[1+\left(m-\gamma\right)\delta
    -\frac{m-\gamma}{2}\delta+O\left(\delta^2\right)\right]
 =\frac1\delta+\frac{m-\gamma}{2}+O\left(\delta\right).
\end{aligned}
\end{equation}
Similarly, \eqref{eq:V}, \eqref{eq:gamma} and \eqref{eq:Pboundary}
give
\begin{equation}\label{eq:Vboundary}
 V=\frac{\gamma+O\left(\delta\right)}{\delta+O\left(\delta^2\right)}
   =\frac{\gamma}{\delta}+O\left(1\right).
\end{equation}
By \eqref{eq:sends}, $s=\delta/2+O\left(\delta^2\right)$. Thus
$sA=1/2+O\left(\delta\right)$, $b=1/2+O\left(\delta\right)$ and
$sV=\gamma/2+O\left(\delta\right)$. In \eqref{eq:newL}, this gives
\begin{equation}\label{eq:Lboundary}
 L=\frac1\delta+\frac{m-\gamma}{2}+\frac{\gamma}{2}+2
   +O\left(\delta\right)
  =\frac1\delta+\frac m2+2+O\left(\delta\right).
\end{equation}
In particular, \eqref{eq:newy} gives the cancellation of the
singular terms in the integrand of \eqref{eq:f},
\begin{equation}\label{eq:ydifference}
\begin{aligned}
 y-A
 &=\frac{\left(1/2+O\left(\delta\right)\right)
           \left(\gamma/\delta+O\left(1\right)\right)+1+O\left(\delta\right)}
         {1/\delta+O\left(1\right)}\\
 &=\frac{\gamma/2+O\left(\delta\right)}{1+O\left(\delta\right)}
  =\frac{\gamma}{2}+O\left(\delta\right).
\end{aligned}
\end{equation}
So \eqref{eq:f} is well defined and continuous at $s=0$.

Let $f_s$ denote the derivative with respect to $s$.
In the radial identity, $f$ represents $f\left(s\left(r\right)\right)$,
and the prime denotes differentiation with respect to $r$. The transformed ball modes is
\begin{equation}\label{eq:phi}
 \varphi\left(r\right)=P_{B_1}\left(r\right)f\left(s\left(r\right)\right).
\end{equation}
Differentiating the integral in \eqref{eq:f} at its lower limit gives
\begin{equation}\label{eq:logf}
 \frac{\dd}{\dd r}\log f\left(s\left(r\right)\right)=A-y.
\end{equation}
By \eqref{eq:A}, the logarithmic derivative of $P_{B_1}$ is $-A$.
This explains the choice of the integrand in \eqref{eq:f}, because
\begin{equation}\label{eq:phiprime}
 \frac{\varphi'}{\varphi}=\frac{P_{B_1}'}{P_{B_1}}+A-y=-y.
\end{equation}
On the other hand, the left hand side of \eqref{eq:logf} is
$s'f_s/f=-bf_s/f$. By \eqref{eq:bpositive}, one has $b>0$, so
\begin{equation}\label{eq:fs}
 \frac{f_s}{f}=\frac{y-A}{b}.
\end{equation}

When $v$ is fixed, the derivative of $P f\left(v/P\right)$ with respect to $P$ appears in the Hessian identity. We denote it by
\begin{equation}\label{eq:gdef}
 g\left(s\right)=f\left(s\right)-sf_s\left(s\right).
\end{equation}
Using \eqref{eq:b} and \eqref{eq:fs}, we obtain
\begin{equation}\label{eq:gchain}
 \frac gf=1-\frac{s\left(y-A\right)}b=\frac{1-sy}{b}.
\end{equation}

To represent this comparison by $\varphi^2=P_{B_1}^2 f^2$,
write $P_{B_1}^2L=H\varphi^2$. The radial divergence of the vector field $H\left(r\right)x/r$ is denoted by $\mathcal K$. Thus
\begin{subequations}
\begin{gather}
 H=\frac L{f^2},\label{eq:HK}\\
 \mathcal K=\frac{\left(r^mH\right)'}{r^m}=H'+\frac{mH}{r}.
 \label{eq:K}
\end{gather}
\end{subequations}
We shall need $\mathcal K$ in terms of the original mode.
By the product rule and \eqref{eq:logf},
\begin{equation}\label{eq:Kproduct}
\begin{aligned}
 f^2\mathcal K
 &= f^2\left(\frac L{f^2}\right)'+\frac{mL}{r}\\
 &= L'-2L\frac{\dd}{\dd r}\log f\left(s\left(r\right)\right)+\frac{mL}{r}\\
 &=L'+2L\left(y-A\right)+\frac{mL}{r}.
\end{aligned}
\end{equation}
From \eqref{eq:newL} and \eqref{eq:b},
$L'=A'-bV+sV'-2/r^2$. Substituting this derivative and
\eqref{eq:newy} into \eqref{eq:Kproduct}, we obtain
\begin{align*}
 f^2\mathcal K
 &=A'-bV+sV'-\frac2{r^2}
        +2\left(bV+\frac1{r^2}\right)+\frac{mL}{r}\\
 &=A'+bV+sV'+\frac{mL}{r}.
\end{align*}
By \eqref{eq:Vode} and $b+sA=1$,
\[
 bV+sV'=\left(1-\frac{ms}{r}\right)V+\Lam s^2.
\]
The term $-msV/r$ cancels with $msV/r$ in $mL/r$.
Substituting into \eqref{eq:Aode} gives
\begin{equation}\label{eq:Kexplicit}
\begin{aligned}
 f^2\mathcal K
 &= A'+V+\Lam s^2+\frac mr\left(A+\frac2r\right)\\
 &= A^2+\frac{m}{r^2}+2V+\Lam s^2.
\end{aligned}
\end{equation}

We return to the positive function $v$. In applications, $v=\left\lvert u\right\rvert$ on the open set where the smooth test function $u$ is nonzero. At any point $x$ satisfying
$P\left(x\right)=\left\lvert\nabla v\left(x\right)\right\rvert>0$, let
$\mathbf e=\nabla v\left(x\right)/P\left(x\right)$.
By Lemma~\ref{lem:coordinate}, there is exactly one $r\in\left(0,1\right)$
such that
\begin{equation}\label{eq:match}
 s\left(r\right)=\frac{v\left(x\right)}{P\left(x\right)}.
\end{equation}
Here $r$ depends on $x$ and need not equal $\left\lvert x\right\rvert$.
In \eqref{eq:match}, $s$ is the same radial function as in \eqref{eq:sdef}.
For a given $x$, the quotient on the right hand side determines its value, thereby determining the radius $r=r\left(x\right)$. At this radius, compute
$A,L,y,H,\mathcal K$, and evaluate $f,f_s,g$ at the common value $s\left(r\left(x\right)\right)=v\left(x\right)/P\left(x\right)$.
The prime still denotes the radial derivative, while $\nabla$ denotes differentiation with respect to $x$.

\begin{figure}[!htb]
\centering
\begin{tikzpicture}[scheme,x=1cm,y=1cm]
 \begin{scope}[shift={(-3.05,0)}]
  \fill[sea!7] (-.77,1.47) .. controls (-.53,.94) and (0,.62) .. (0,0)
      .. controls (0,-.62) and (-.29,-1.07) .. (-.88,-1.47)
      --(2.25,-1.47)--(2.25,1.47)--cycle;
  \draw[ink!60,densely dashed] (0,-1.47)--(0,1.47);
  \draw[maincurve] (-.77,1.47) .. controls (-.53,.94) and (0,.62) .. (0,0)
      .. controls (0,-.62) and (-.29,-1.07) .. (-.88,-1.47);
  \draw[accent,->,very thick] (0,0)--(.81,0)
    node[midway,above=1pt] {$P\mathbf e$};
  \fill[ink] (0,0) circle (1.7pt);
  \node[left] at (-.11,.02) {$x$};
  \node[below] at (0,-1.64) {Level surface of $v$};
 \end{scope}
 \begin{scope}[shift={(3.05,0)}]
  \draw[ink!45] (0,0) circle (1.5);
  \draw[maincurve,fill=sea!7] (0,0) circle (.96);
  \draw[ink!60,densely dashed] (-.96,-1.47)--(-.96,1.47);
  \draw[accent,->,very thick] (-.96,0)--(-.15,0)
    node[midway,above=1pt] {$P\mathbf e$};
  \fill[ink] (-.96,0) circle (1.7pt);
  \fill[ink] (0,0) circle (1.12pt);
  \node[below right,inner sep=1pt] at (0,-.015) {$0$};
  \draw[ink!60,thin] (-1.54,0)--(-1.03,0);
  \node[left,inner sep=1.5pt] at (-1.57,0) {$-r\mathbf e$};
  \node[above right,ink] at (.99,.93) {$\partial B_1$};
  \node[below] at (0,-1.64) {Level surface of the scaled ball mode};
 \end{scope}
\end{tikzpicture}
\caption{The planar cross-section of the level surface in \eqref{eq:match}. The curve on the left passes through $x$. The inner circle on the right has radius $r$ and passes through $-r\mathbf e$. The shaded side corresponds to the larger function value. The two arrows represent the same gradient $P\mathbf e$ and are perpendicular to the dashed tangent line.}
\label{fig:match}
\end{figure}
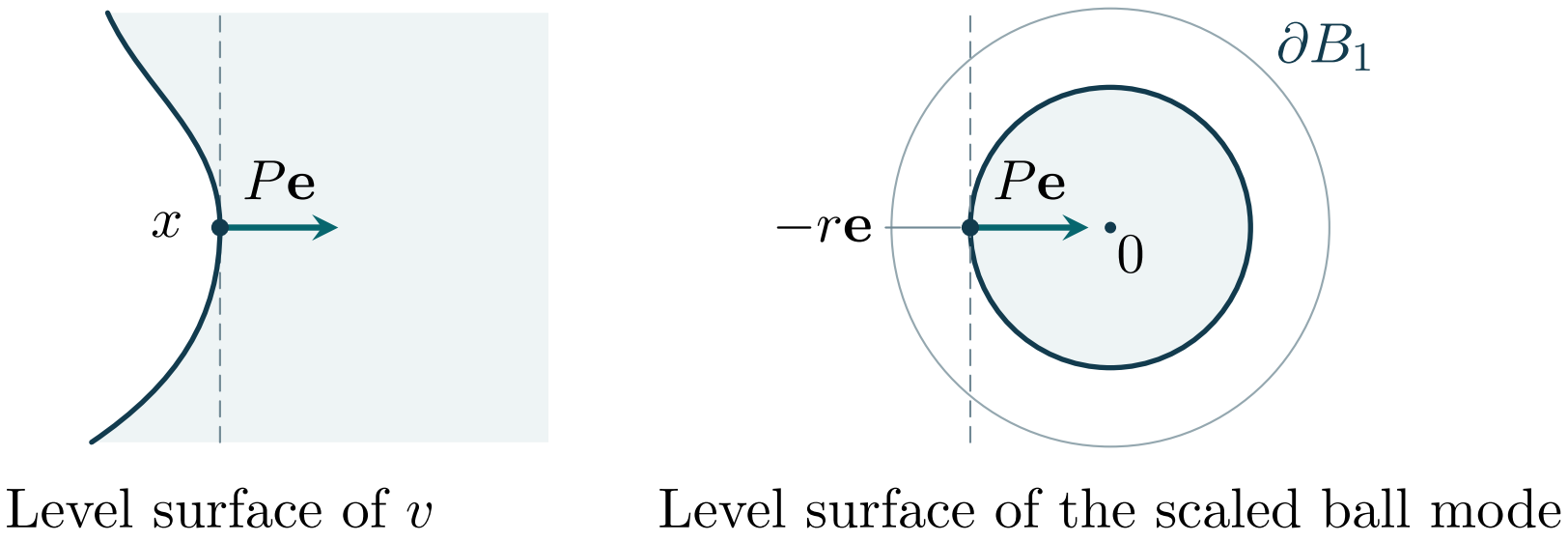

Fix $x$ throughout the comparison. The point $-r\mathbf e$ lies on a radius, and the unit inward normal to the sphere along this radius is $\mathbf e$. The ball mode is multiplied by the constant $P/P_{B_1}(r)$ so that the magnitudes of the gradients match. Choosing \eqref{eq:match} also matches the function values. In fact, $U_{B_1}'=-P_{B_1}$ and \eqref{eq:sdef} give
\begin{align*}
 \frac P{P_{B_1}\left(r\right)}
      \nabla U_{B_1}\left(-r\mathbf e\right)
 &=\frac P{P_{B_1}\left(r\right)}U_{B_1}'\left(r\right)
        \left(-\mathbf e\right)=P\mathbf e=\nabla v\left(x\right),\\
 \frac P{P_{B_1}\left(r\right)}U_{B_1}\left(r\right)
 &=P s\left(r\right)=v\left(x\right).
\end{align*}
After translating the two marked points in Figure~\ref{fig:match} to the same point, the level surfaces have the same
tangent hyperplane. Their curvatures need not be the same.

The Hessian of this multiple at $-r\mathbf e$ acts by $AP$ in the $\mathbf e$ direction and as $-P/r$ in each orthogonal direction, as follows from \eqref{eq:A} and \eqref{eq:tangentsecond}.
Thus the difference of the two Hessians is
\begin{equation}\label{eq:Tdef}
\begin{aligned}
 T&=D^2v\left(x\right)-
       \frac P{P_{B_1}\left(r\right)}D^2U_{B_1}\left(-r\mathbf e\right)\\
  &=D^2v\left(x\right)-
    P\left[\left(A+\frac1r\right)\mathbf e\otimes\mathbf e
       -\frac1r\,\mathrm{Id}\right].
\end{aligned}
\end{equation}
Here, $\mathrm{Id}$ is the identity matrix, $\mathbf e\otimes\mathbf e$ is the orthogonal projection onto the line spanned by $\mathbf e$, and $\left\lvert T\right\rvert^2$ is the sum of the squares of the matrix entries in an orthonormal basis. For example, in the unit direction $\tau$ perpendicular to $\mathbf e$, we have
\[
 \tau\cdot T\tau=\tau\cdot D^2v\left(x\right)\tau+\frac Pr.
\]
This compares the second derivatives along the two dashed lines in Figure~\ref{fig:match}.
When computing $T$, both the scaling factor and the comparison point are fixed. The derivatives of $r\left(x\right)$ do not appear in \eqref{eq:Tdef}.

Apply the same transformation as in \eqref{eq:phi} to $v$,
\begin{equation}\label{eq:Fdef}
 F\left(x\right)=P\left(x\right)
 f\left(\frac{v\left(x\right)}{P\left(x\right)}\right).
\end{equation}
When $v=U_{B_1}$, we have $r=\left\lvert x\right\rvert$,
$\mathbf e=-x/r$, $T=0$, $F=\varphi$. For a general $v$,
the second-order tangential derivative contributes a term containing $\Delta v$ when expanding $\left\lvert T\right\rvert^2$ .
To cancel it, define
\begin{equation}\label{eq:betadef}
 \beta\left(s\left(r\right)\right)=\frac2r
\end{equation}
and introduce a vector field
\begin{equation}\label{eq:Wfield}
 \mathbf W\left(x\right)=P\left(x\right)
 \beta\left(\frac{v\left(x\right)}{P\left(x\right)}\right)\nabla v\left(x\right).
\end{equation}

\begin{lemma}\label{lem:hessian}
At each point where $v>0$ and $P>0$,
\begin{equation}\label{eq:Tgradient}
 \nabla F=yF\mathbf e+gT\mathbf e.
\end{equation}
Moreover,
\begin{equation}\label{eq:alternative-square}
 \left\lvert D^2v\right\rvert^2-\Lam v^2+\operatorname{div}\mathbf W
 =2HF\mathbf e\cdot\nabla F-\mathcal K F^2+\left\lvert T\right\rvert^2.
\end{equation}
\end{lemma}
\begin{proof}
Differentiating $P^2=\nabla v\cdot\nabla v$ gives
$2P\nabla P=2D^2v\,\nabla v$. Dividing by $2P$ and applying \eqref{eq:Tdef} to $\mathbf e$, we obtain
\begin{equation}\label{eq:gradP}
 \nabla P=D^2v\,\mathbf e
  =T\mathbf e+P\left[\left(A+\frac1r\right)\mathbf e-\frac1r\mathbf e\right]
  =T\mathbf e+AP\mathbf e.
\end{equation}
For the spatial derivative of the quotient in \eqref{eq:match},
\begin{equation}\label{eq:quots}
 P\nabla\left(\frac vP\right)=\nabla v-s\nabla P.
\end{equation}
Thus, the product rule and chain rule in \eqref{eq:Fdef} give
\begin{equation}\label{eq:chainF}
\begin{aligned}
 \nabla F&=f\nabla P+Pf_s\nabla\left(\frac vP\right)\\
 &=f_s\nabla v+\left(f-sf_s\right)\nabla P
   =f_s\nabla v+g\nabla P.
\end{aligned}
\end{equation}
Substituting $\nabla v=P\mathbf e$ and \eqref{eq:gradP}, we obtain
\[
 \nabla F=P\left(f_s+Ag\right)\mathbf e+gT\mathbf e.
\]
By \eqref{eq:gdef}, \eqref{eq:b} and \eqref{eq:fs}, respectively,
\[
 f_s+Ag=f_s+A\left(f-sf_s\right)
       =Af+bf_s=Af+\left(y-A\right)f=yf.
\]
This proves \eqref{eq:Tgradient}.

Choose a standard orthonormal basis at $x$ with $\mathbf e$ as its first vector,
and denote by $v_{ij}$ the entries of $D^2v$ in this basis.
By \eqref{eq:Tdef}, only the diagonal entries change when passing from $D^2v$ to $T$.
For $2\le i\le n$, they become $v_{11}-AP$ and $v_{ii}+P/r$.
Thus
\begin{align*}
 \left\lvert D^2v\right\rvert^2-\left\lvert T\right\rvert^2
 &=v_{11}^2-\left(v_{11}-AP\right)^2
   +\sum_{i=2}^n\left[v_{ii}^2-\left(v_{ii}+\frac Pr\right)^2\right]\\
 &=2APv_{11}-\frac{2P}{r}\sum_{i=2}^n v_{ii}
            -\left(A^2+\frac m{r^2}\right)P^2.
\end{align*}
Since $v_{11}=\mathbf e\cdot\nabla P$ by \eqref{eq:gradP} and
$\sum_{i=2}^n v_{ii}=\Delta v-v_{11}$, this is
\begin{equation}\label{eq:sqdiff}
 \left\lvert D^2v\right\rvert^2-\left\lvert T\right\rvert^2
 =-\frac{2P}{r}\Delta v+2\left(A+\frac1r\right)P\mathbf e\cdot\nabla P
       -\left(A^2+\frac m{r^2}\right)P^2.
\end{equation}

Write $\beta_s=\dd\beta/\dd s$. By \eqref{eq:quots},
\[
 \nabla\left(P\beta\right)=\beta\nabla P+P\beta_s\nabla\left(\frac vP\right)
 =\left(\beta-s\beta_s\right)\nabla P+\beta_s\nabla v.
\]
Taking the divergence in \eqref{eq:Wfield} yields
\begin{equation}\label{eq:divfield}
\begin{aligned}
 \operatorname{div}\mathbf W
 &=P\beta\Delta v+\nabla\left(P\beta\right)\cdot\nabla v\\
 &=\beta P\Delta v+\left(\beta-s\beta_s\right)P\mathbf e\cdot\nabla P
       +\beta_sP^2.
\end{aligned}
\end{equation}
When adding \eqref{eq:sqdiff} and \eqref{eq:divfield}, the
coefficients of $\Delta v$ cancel by \eqref{eq:betadef}.
Differentiating \eqref{eq:betadef} with respect to $r$ and using
\eqref{eq:b}, one has $-b\beta_s=-2/r^2$, and hence
\begin{equation}\label{eq:betas}
 \beta_s=\frac{2}{br^2}.
\end{equation}

It is now clear where the choice of $y$ in \eqref{eq:y} comes from.
In the sum of \eqref{eq:sqdiff} and \eqref{eq:divfield},
half of the coefficient of $P\mathbf e\cdot\nabla P$ is
\[
 A+\frac1r+\frac{\beta-s\beta_s}{2}
 =A+\frac2r-\frac{s}{br^2}.
\]
In $2HF\mathbf e\cdot\nabla F$,
half of the coefficient is $Hfg$ by \eqref{eq:chainF}. From \eqref{eq:gdef}, \eqref{eq:HK} and~\eqref{eq:fs},
\[
 Hfg=L-sHff_s=L-\frac{sL\left(y-A\right)}b.
\]
Since $L=A+sV+2/r$ and $s>0$, the equality of the two coefficients is equivalent to
$L\left(y-A\right)=bV+1/r^2$. This is precisely
\eqref{eq:newy}. Therefore
\begin{equation}\label{eq:Hffs}
 Hff_s=\frac{L\left(y-A\right)}{b}=V+\frac{1}{br^2}
\end{equation}
and
\begin{equation}\label{eq:Hfg}
 Hfg=A+\frac2r-\frac{s}{br^2}.
\end{equation}
For the coefficient of $P^2$, we subtract $\Lam v^2=\Lam s^2P^2$.
From \eqref{eq:betas}, \eqref{eq:Hffs} and \eqref{eq:Kexplicit},
\begin{align*}
 \beta_s-A^2-\frac m{r^2}-\Lam s^2
 &=2\left(V+\frac1{br^2}\right)
   -\left(A^2+\frac m{r^2}+2V+\Lam s^2\right)\\
 &=2Hff_s-f^2\mathcal K.
\end{align*}
Combining these coefficients by \eqref{eq:Hfg} and \eqref{eq:Hffs} yields the first equality below. For the second equality, \eqref{eq:chainF} gives
$\mathbf e\cdot\nabla F=f_sP+g\mathbf e\cdot\nabla P$. Therefore
\begin{align*}
 &\left\lvert D^2v\right\rvert^2-\left\lvert T\right\rvert^2
       -\Lam v^2+\operatorname{div}\mathbf W\\
 &\quad=2HfgP\mathbf e\cdot\nabla P+\left(2Hff_s-f^2\mathcal K\right)P^2\\
 &\quad=2H\left(Pf\right)\left(g\mathbf e\cdot\nabla P+f_sP\right)
      -\mathcal K\left(Pf\right)^2.
\end{align*}
Using $F=Pf$, this proves \eqref{eq:alternative-square}.
\end{proof}

In the ball case the right side of \eqref{eq:alternative-square}
is $\left(2Hy-\mathcal K\right)\varphi^2$ by \eqref{eq:Tgradient}.
We hope that, for each $r$, the line $t\mapsto 2Ht-\mathcal K$ is tangent to the same function $\Psi$ at $t=y$.
Taking the derivative of $\Psi\left(y\right)=2Hy-\mathcal K$ with respect to $r$ yields
$\Psi'\left(y\right)y'=2H'y+2Hy'-\mathcal K'$. Thus, the specified
slope $\Psi'\left(y\right)=2H$ requires the following relationship.

\begin{lemma}\label{lem:compat}
For $0<r<1$ the coefficients in \eqref{eq:alternative-square}
satisfy
\begin{equation}\label{eq:newcompat}
 \mathcal K'=2yH'.
\end{equation}
The slopes of the lines are strictly increasing in $r$, since
\begin{equation}\label{eq:Hincreasing}
 H'>0.
\end{equation}
\end{lemma}
\begin{proof}
By \eqref{eq:Kexplicit} and $s'=-b$,
\[
 \frac12\left(f^2\mathcal K\right)'=AA'-\frac m{r^3}+V'-\Lam sb.
\]
Subtracting $A$ times \eqref{eq:Kexplicit} gives
\begin{align*}
 \frac12\left(f^2\mathcal K\right)'-Af^2\mathcal K
 &=A\left(A'-A^2\right)-\frac m{r^3}-\frac{mA}{r^2}\\
 &\quad+V'-2AV-\Lam s\left(b+sA\right).
\end{align*}
Here $b+sA=1$ by \eqref{eq:b}. Inserting \eqref{eq:Aode} and
\eqref{eq:Vode} cancels the terms in $AV$ and $\Lam s$, so that
\begin{align*}
 \frac12\left(f^2\mathcal K\right)'-Af^2\mathcal K
 &=A\left(-\frac{mA}{r}-\frac m{r^2}+V\right)
   -\frac m{r^3}-\frac{mA}{r^2}\\
 &\quad+\left(A-\frac mr\right)V+\Lam s-2AV-\Lam s\\
 &=-\frac mr\left[A^2+\frac{2A}r+\frac1{r^2}+V\right]
        =-\frac mr yL,
\end{align*}
where the last equality is \eqref{eq:y}. On the other hand,
by \eqref{eq:logf} the same expression is
\[
 f^2\left[\frac12\mathcal K'+\left(A-y\right)\mathcal K-A\mathcal K\right]
 =f^2\left(\frac12\mathcal K'-y\mathcal K\right).
\]
Equating the two expressions and using \eqref{eq:HK} and \eqref{eq:K}, we have
\[
 \frac12\mathcal K'=y\mathcal K-\frac{myL}{rf^2}
  =y\left(\mathcal K-\frac{mH}{r}\right)=yH'.
\]

For the sign of $H'$, using $\varphi'/\varphi=-y$ in \eqref{eq:phiprime}, we write
\begin{equation}\label{eq:fluxode}
\begin{aligned}
 \left(r^mH'\varphi^2\right)'
 &=r^m\varphi^2\left(H''+\frac mr H'-2yH'\right)\\
 &=r^m\varphi^2\left(H''+\frac mr H'-\mathcal K'\right)
   =mr^{m-2}H\varphi^2.
\end{aligned}
\end{equation}
The final step is obtained by differentiating \eqref{eq:K}.
At zero, from \eqref{eq:Pball} and \eqref{eq:V},
$P_{B_1}=rW=O\left(r\right)$, $V=O\left(1\right)$. Therefore, $A$, $s$, and $L$ are all $O\left(r^{-1}\right)$ by \eqref{eq:Alog}, \eqref{eq:scenter}, and \eqref{eq:newL}. From \eqref{eq:K} and \eqref{eq:Kexplicit}, we obtain
\[
 r^mH'\varphi^2
 =r^mP_{B_1}^2\left(f^2\mathcal K-\frac mr L\right)
 =r^m O\left(r^2\right)O\left(r^{-2}\right)=O\left(r^m\right).
\]
The boundary term at zero vanishes because $m=n-1\ge1$.
Moreover, $H\varphi^2=LP_{B_1}^2=O\left(r\right)$, so the right hand side of \eqref{eq:fluxode} is $O\left(r^{m-1}\right)$, which is integrable at zero. Integrating gives
\[
 r^m H'\varphi^2=m\int_0^r t^{m-2}H\left(t\right)\varphi\left(t\right)^2\dd t>0
\]
since $H=L/f^2>0$. This proves \eqref{eq:Hincreasing}.
\end{proof}

Lemma~\ref{lem:compat} relates the slopes of the lines to their
intercepts. To use them at each positive argument of $\Psi$, we also need to propose the endpoint values of $y$. There is a second reason for studying the endpoints. The matching condition \eqref{eq:match} simultaneously rules out $P=0$ and $v=0$. By Lemma~\ref{lem:coordinate}, the two limiting cases are
\[
 \begin{alignedat}{3}
 &P\downarrow0,\ v>0\ \text{fixed}
 &&\quad\Longrightarrow\quad v/P\to+\infty
 &&\quad\Longrightarrow\quad r\downarrow0,\\
 &v\downarrow0,\ P>0\ \text{fixed}
 &&\quad\Longrightarrow\quad v/P\downarrow0
 &&\quad\Longrightarrow\quad r\uparrow1.
 \end{alignedat}
\]
Whether in the extension of \eqref{eq:Fdef} or in the integral of the divergence in \eqref{eq:alternative-square}, the first limit is required at the critical point, and the second limit is required at the zero of the test function.

\indent\emph{At the center.}
Substituting the Bessel series into \eqref{eq:Uformula}, \eqref{eq:WJdef}, and \eqref{eq:WIdef} yields the even analytic extensions of $U_{B_1}$, $W$, and $Z$ across the zero. Since $W(0)>0$, the quotient $W'/W$ is an odd analytic function, and $V=k^2Z/W$ is an even analytic function. In particular, $W'/W=O\left(r\right)$ and
$V=V\left(0\right)+O\left(r^2\right)$, where $V\left(0\right)>0$. From \eqref{eq:Alog}, \eqref{eq:scenter}, and \eqref{eq:newL}, we have
\begin{equation}\label{eq:Lcenter}
\begin{aligned}
 rL&=-1-r\frac{W'}W+\frac{U_{B_1}}W V+2\\
 &=1+\frac{U_{B_1}\left(0\right)V\left(0\right)}{W\left(0\right)}
        +O\left(r^2\right).
\end{aligned}
\end{equation}
Thus $rL$ is an even analytic function, taking a positive value at zero.
Using \eqref{eq:y} and \eqref{eq:Alog}, we obtain
\begin{equation}\label{eq:ycenter}
 \frac yr=\frac{\left(W'/W\right)^2+V}{rL}
  =\frac{V\left(0\right)}{1+U_{B_1}\left(0\right)V\left(0\right)/W\left(0\right)}
    +O\left(r^2\right).
\end{equation}
In particular, $y/r$ is an even analytic function, so $y$ is an odd function and vanishes at zero.

From \eqref{eq:logf} and \eqref{eq:Alog}, we see
\[
 \frac{\dd}{\dd r}\log\left(rf\right)=\frac1r+A-y=-\frac{W'}W-y.
\]
The last two terms are both odd analytic functions. Their sum is integrable at zero, so $\log\left(rf\right)$ has a finite limit there. Its power series contains only even powers, because integration maps each $r^{2j+1}$ ($j\ge0$) to $r^{2j+2}/\left(2j+2\right)$. Taking the exponential shows that $rf$ extends to a positive even analytic function. By \eqref{eq:phi} and \eqref{eq:HK}, the same conclusion holds for
\[
 \varphi=r f W,\qquad \frac Hr=\frac{rL}{\left(rf\right)^2}.
\]
Therefore $H$ is an odd analytic function with
$H'\left(0\right)=\lim_{r\downarrow0}H/r>0$, and
\begin{equation}\label{eq:Hinverse}
 H=H'\left(0\right)r+O\left(r^3\right).
\end{equation}
In \eqref{eq:K} this gives
$\mathcal K\left(0\right)=H'\left(0\right)+mH'\left(0\right)=nH'\left(0\right)$.

To compute the coefficients of $v$ when $F$ is extended to $P=0$, let
\begin{equation}\label{eq:cf}
 c_f=\frac{\varphi\left(0\right)}{U_{B_1}\left(0\right)}>0.
\end{equation}
Multiplying \eqref{eq:Kexplicit} by $P_{B_1}^2$ and using \eqref{eq:A}, \eqref{eq:sdef} and \eqref{eq:phi}, we obtain
\[
 \mathcal K\varphi^2
 =\left(P_{B_1}'\right)^2+m\left(\frac{P_{B_1}}{r}\right)^2
   +2VP_{B_1}^2+\Lam U_{B_1}^2.
\]
As $r\downarrow0$, $P_{B_1}/r=W\to W\left(0\right)=P_{B_1}'\left(0\right)$, and $VP_{B_1}^2\to0$. Thus, the first two terms have sum $nP_{B_1}'\left(0\right)^2$ in the limit. Dividing by $U_{B_1}\left(0\right)^2$ and using \eqref{eq:cf}, we have
\begin{equation}\label{eq:centre}
 \mathcal K\left(0\right)c_f^2
 =\Lam+n\left(\frac{P_{B_1}'\left(0\right)}{U_{B_1}\left(0\right)}\right)^2>\Lam.
\end{equation}

\indent\emph{At the boundary.}
With $\delta=1-r$, the cancellation in \eqref{eq:ydifference}
and the expansion \eqref{eq:Aboundary} yield
\begin{equation}\label{eq:yboundary}
 y=A+\left(y-A\right)
 =\frac1\delta+\frac{m-\gamma}{2}+\frac\gamma2+O\left(\delta\right)
 =\frac1\delta+\frac m2+O\left(\delta\right).
\end{equation}
For the integral in \eqref{eq:f}, we have
\[
 \log f\left(s\left(r\right)\right)
 =\int_r^1\left[\frac\gamma2+O\left(1-t\right)\right]\dd t
 =\frac{\gamma\delta}{2}+O\left(\delta^2\right).
\]
Since $e^z=1+z+O\left(z^2\right)$ at zero,
\begin{equation}\label{eq:fboundary}
 f\left(s\left(r\right)\right)=1+\frac{\gamma\delta}{2}+O\left(\delta^2\right).
\end{equation}
Thus $f^{-2}=1-\gamma\delta+O\left(\delta^2\right)$.

Using \eqref{eq:Lboundary} in \eqref{eq:HK}, we obtain
\begin{align*}
 H&=\left(\frac1\delta+\frac m2+2+O\left(\delta\right)\right)
    \left(1-\gamma\delta+O\left(\delta^2\right)\right)\\
  &=\frac1\delta+\frac m2+2-\gamma+O\left(\delta\right).
\end{align*}
Subtracting \eqref{eq:yboundary} yields
\begin{equation}\label{eq:Hgap}
 H-y=2-\gamma+O\left(\delta\right).
\end{equation}
Since $1/y=\delta+O\left(\delta^2\right)$, we also have
\begin{equation}\label{eq:ratio}
 \frac Hy=1+\frac{H-y}y=1+\left(2-\gamma\right)\delta+O\left(\delta^2\right).
\end{equation}
For convenience in subsequent differentiation, these expansions are obtained from convergent power series after removing the indicated poles.
Indeed, by \eqref{eq:Pboundary}, $P_{B_1}$ can be written as $\delta$ times an analytic function that takes the value $1$ at $\delta=0$.
From \eqref{eq:A}, \eqref{eq:V}, and \eqref{eq:newL}, we find that $\delta A$, $\delta V$, and $\delta L$ are analytic there, with $\delta L\to1$. By \eqref{eq:sends} and \eqref{eq:b}, $s$ and $b=-s'$ are analytic at $1$. Thus \eqref{eq:newy} gives
\[
 y-A=\frac{b\left(\delta V\right)+\delta/r^2}{\delta L},
\]
that is, a function analytic at $1$. Thus \eqref{eq:f} gives an analytic function of $\delta$ near zero,and $H/y=\left(\delta L\right)/\left(f^2\delta y\right)$ is analytic there by \eqref{eq:yboundary}.

\indent\emph{Dependence on the value and the gradient magnitude.}
Write the radial expansion in terms of the independent variable $s$ of $f$.
Near $r=1$, \eqref{eq:sends} gives
$\delta=O\left(s\right)$, and hence
$\delta=2s+O\left(\delta^2\right)=2s+O\left(s^2\right)$.
Substituting into \eqref{eq:fboundary}, we obtain
\begin{equation}\label{eq:fzero}
 f\left(s\right)=1+\gamma s+O\left(s^2\right)
 \qquad\text{as }s\downarrow0.
\end{equation}
At the other end, $rs$ tends to a positive finite limit by \eqref{eq:scenter}, and hence $r=\left(rs\right)/s=O\left(s^{-1}\right)$.
By \eqref{eq:sdef}, \eqref{eq:phi} and the evenness at zero,
\[
 \frac{f\left(s\right)}s=\frac{P_{B_1}f}{U_{B_1}}
 =\frac{\varphi}{U_{B_1}}=c_f+O\left(r^2\right)
 =c_f+O\left(s^{-2}\right).
\]
Multiplying by $s$ gives
\begin{equation}\label{eq:finfty}
 f\left(s\right)=c_f s+O\left(s^{-1}\right)
 \qquad\text{as }s\to+\infty.
\end{equation}
In the same limit, $1/r=sW/U_{B_1}$ by \eqref{eq:scenter}.
Thus \eqref{eq:betadef} gives
\begin{equation}\label{eq:betainfty}
 \beta\left(s\right)=2s\frac{W}{U_{B_1}}
   =\frac{2P_{B_1}'\left(0\right)}{U_{B_1}\left(0\right)}s+O\left(s^{-1}\right).
\end{equation}

The series for $s$ near zero, as well as the series for $1/s$ as $s\to+\infty$, can be differentiated term by term. Indeed, $s$ is analytic at $r=1$ and $s'(1)=-1/2$, while $1/s=P_{B_1}/U_{B_1}$ is analytic at $r=0$, with derivative $P_{B_1}'(0)/U_{B_1}(0)>0$. Thus, both changes of variable have locally analytic inverses. Differentiating \eqref{eq:fzero} and \eqref{eq:finfty} and using \eqref{eq:gdef} yields
\begin{align*}
 f_s&=\gamma+O\left(s\right),&
 g&=1+\gamma s-s\gamma+O\left(s^2\right)=1+O\left(s^2\right)
 &&\text{as }s\downarrow0,\\
 f_s&=c_f+O\left(s^{-2}\right),&
 g&=c_fs-sc_f+O\left(s^{-1}\right)=O\left(s^{-1}\right)
 &&\text{as }s\to+\infty.
\end{align*}
These limits bound $f_s$ and $g$ near the two ends. On the remaining compact interval, both are bounded by continuity. At the fixed point, regard the function value $v$ and the magnitude of the gradient $P$ as independent positive numbers. Differentiating with respect to each variable yields
\begin{subequations}
\begin{align}
 \frac{\partial}{\partial v}\left[Pf\left(v/P\right)\right]
   &=Pf_s\left(v/P\right)\frac1P=f_s\left(v/P\right),\label{eq:partialv}\\
 \frac{\partial}{\partial P}\left[Pf\left(v/P\right)\right]
   &=f\left(v/P\right)-P f_s\left(v/P\right)\frac{v}{P^2}=g\left(v/P\right).\label{eq:partialP}
\end{align}
\end{subequations}
Even if either variable tends to zero, these two derivatives remain uniformly bounded,
\begin{equation}\label{eq:partials}
 \sup_{v>0,\,P>0}\left(\left\lvert f_s\left(v/P\right)\right\rvert
               +\left\lvert g\left(v/P\right)\right\rvert\right)<+\infty.
\end{equation}

\section{The convex function and its tangent lines}\label{sec:radial}

The identity \eqref{eq:alternative-square} contains the directional derivative $\mathbf e\cdot\nabla F$.
In comparison with the level sets, an expression depending only on $F$ and $\left\lvert\nabla F\right\rvert$ is required.
Therefore, at points where $F>0$, we seek a function $\Psi$ of the single variable $\left\lvert\nabla F\right\rvert/F$.
On the ball, this variable equals
$y$ by \eqref{eq:phiprime}, and the right hand side of \eqref{eq:alternative-square} becomes
$\left(2Hy-\mathcal K\right)F^2$. To obtain the lower bound in \eqref{eq:target}, one must compute a line at a radius determined by the volume of some superlevel set. This radius need not coincide with the radius fixed in \eqref{eq:match} of the Hessian identity. Hence, a dominating function is required, which equals the line at the variable $y$ on the ball. If the contact condition holds, the minimal such dominating function is the supremum of these lines. 
Choosing this majorant
also makes the error to be absorbed by $\left\lvert T\right\rvert^2$
as small as possible.

\subsection{The quadratic bound and the comparison of tangent lines}

For each real number $t\ge0$, define
\begin{equation}\label{eq:support}
 \Psi\left(t\right)=\sup_{0<\sigma<1}
 \left\{2H\left(\sigma\right)t-\mathcal K\left(\sigma\right)\right\}.
\end{equation}
Here, $t$ is held fixed while the radius $\sigma$ varies.
For the moment, this supremum may be $+\infty$. To determine the location of the point of contact, we differentiate with respect to $\sigma$.
By Lemma~\ref{lem:compat},
\[
 \frac{\dd}{\dd\sigma}
 \left[2H\left(\sigma\right)t-\mathcal K\left(\sigma\right)\right]
 =2H'\left(\sigma\right)\left[t-y\left(\sigma\right)\right].
\]
From \eqref{eq:ycenter} and \eqref{eq:yboundary}, the endpoint limits of $y$ are $0$ and $+\infty$. If $y$ is strictly increasing, then for each $t>0$ there is a unique $r$ such that $t=y(r)$. By \eqref{eq:Hincreasing}, the indicated derivative is positive for $\sigma<r$ and negative for $\sigma>r$. Hence the line at $r$ gives the maximum at this $t$. Next, we determine the degree of accuracy with which the same line must approximate $\Psi$ at other values of the independent variable.

\begin{figure}[!htb]
\centering
\begin{tikzpicture}[scheme,x=1cm,y=1cm]
 \draw[ink!55,thin] (-.6,0)--(6.5,0);
 \draw[ink!45,densely dashed] (4.25,2.36)--(4.25,0);
 \draw[ink!60,thin] (4.03,0)--(4.03,.22)--(4.25,.22);
 \draw[ink,very thick,->] (0,0)--(4.25,2.36)
   node[midway,above left] {$\nabla F$};
 \draw[sea,very thick,->] (0,0)--(6.5,0)
   node[right] {$yF\mathbf e$};
 \draw[clay,very thick,->] (6.5,0)--(4.25,2.36)
   node[midway,above right] {$\nabla F-yF\mathbf e$};
 \fill[ink] (0,0) circle (1.45pt);
 \draw[ink!65] (0,-.1)--(0,-.53) (4.25,-.1)--(4.25,-.53);
 \draw[ink,<->] (0,-.34)--(4.25,-.34) node[midway,below] {$\mathbf e\cdot\nabla F$};
\end{tikzpicture}
\caption{The projection in the direction of the gradient $\mathbf e$ in the case where $\mathbf e\cdot\nabla F>0$.
The identity $\nabla F-yF\mathbf e=gT\mathbf e$ relates the difference between two vectors to a column of the Hessian difference.}
\label{fig:frame}
\end{figure}
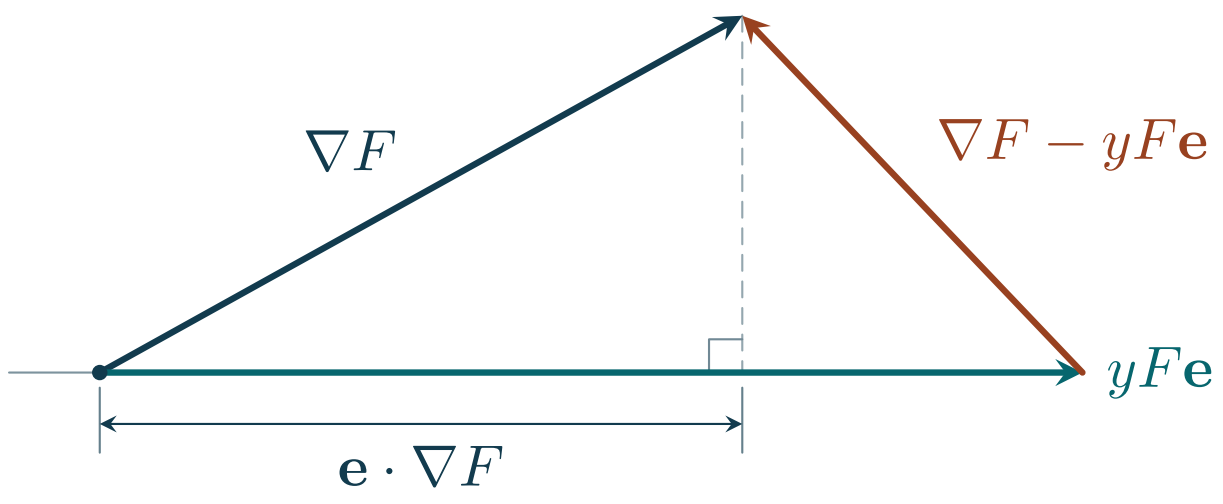

The coefficients in the quadratic bound for $\Psi$ come from the Hessian identity.
In the notation of Lemma~\ref{lem:hessian},
\eqref{eq:Tgradient} gives
\[
 \left\lvert\nabla F-yF\mathbf e\right\rvert^2
 =g^2\left\lvert T\mathbf e\right\rvert^2\le g^2\left\lvert T\right\rvert^2.
\]
Indeed, in the standard orthonormal basis with $\mathbf e$ as its first vector,
$\left\lvert T\mathbf e\right\rvert^2=\sum_i T_{i1}^2\le\sum_{i,j}T_{ij}^2$.
Expand the square and add and subtract $2yF\left\lvert\nabla F\right\rvert$, to obtain
\begin{align*}
 \left\lvert\nabla F-yF\mathbf e\right\rvert^2
 &=\left\lvert\nabla F\right\rvert^2-2yF\mathbf e\cdot\nabla F+y^2F^2\\
 &=\left(\left\lvert\nabla F\right\rvert-yF\right)^2
   +2yF\left(\left\lvert\nabla F\right\rvert-\mathbf e\cdot\nabla F\right).
\end{align*}
Since $\left\lvert\mathbf e\right\rvert=1$, the last difference is nonnegative by the Cauchy--Schwarz inequality
(Figure~\ref{fig:frame}).
When $0<g^2\le y/H$, we have $y/g^2\ge H$.

Dividing the bound on $\left\lvert\nabla F-yF\mathbf e\right\rvert^2$ by $g^2$ and using this expansion, we obtain
\begin{align*}
 \left\lvert T\right\rvert^2
 &\ge\frac{\left(\left\lvert\nabla F\right\rvert-yF\right)^2}{g^2}
    +\frac{2yF}{g^2}\left(\left\lvert\nabla F\right\rvert-\mathbf e\cdot\nabla F\right)\\
 &\ge\frac{\left(\left\lvert\nabla F\right\rvert-yF\right)^2}{g^2}
    +2HF\left(\left\lvert\nabla F\right\rvert-\mathbf e\cdot\nabla F\right).
\end{align*}
Moving the last term containing $\mathbf e\cdot\nabla F$ to the other side, we get
\begin{equation}\label{eq:projection}
 2HF\left\lvert\nabla F\right\rvert+
 \frac{\left(\left\lvert\nabla F\right\rvert-yF\right)^2}{g^2}
 \le 2HF\mathbf e\cdot\nabla F+\left\lvert T\right\rvert^2.
\end{equation}
On the ball, \eqref{eq:Tdef} gives $T=0$, and \eqref{eq:Tgradient} gives $\nabla\varphi=y\varphi\mathbf e$. Hence both sides of \eqref{eq:projection} are $2Hy\varphi^2$.

\begin{figure}[!htb]
\centering
\begin{tikzpicture}[scheme]
 \begin{scope}[x=.715cm,y=.059cm]
  \draw[ink!52,->] (0,-40)--(0,46) node[above] {$\Psi\left(t\right)$};
  \draw[ink!52,->] (-.12,0)--(9.40,0) node[right] {$t$};
  \node[ink,left] at (0,0) {$0$};
  \draw[ink!40,densely dashed] (3,0)--(3,-13.651885);
  \draw[ink!40,densely dashed] (7.5,0)--(7.5,21.585303);
  \node[ink,above] at (3,0) {$y\left(r\right)$};
  \node[ink,below] at (7.5,0) {$y\left(\sigma\right)$};
  \draw[maincurve] plot coordinates {
   (0,-19.757871) (0.125,-19.747466) (0.25,-19.716247) (0.375,-19.664202)
   (0.5,-19.591311) (0.625,-19.497546) (0.75,-19.382871) (0.875,-19.247241)
   (1,-19.090604) (1.125,-18.912898) (1.25,-18.714055) (1.375,-18.493996)
   (1.5,-18.252636) (1.625,-17.989880) (1.75,-17.705624) (1.875,-17.399757)
   (2,-17.072159) (2.125,-16.722700) (2.25,-16.351243) (2.375,-15.957644)
   (2.5,-15.541749) (2.625,-15.103397) (2.75,-14.642420) (2.875,-14.158643)
   (3,-13.651885) (3.125,-13.121956) (3.25,-12.568663) (3.375,-11.991809)
   (3.5,-11.391189) (3.625,-10.766598) (3.75,-10.117825) (3.875,-9.444658)
   (4,-8.746883) (4.125,-8.024285) (4.25,-7.276650) (4.375,-6.503761)
   (4.5,-5.705406) (4.625,-4.881373) (4.75,-4.031451) (4.875,-3.155434)
   (5,-2.253119) (5.125,-1.324307) (5.25,-0.368802) (5.375,0.613587)
   (5.5,1.623044) (5.625,2.659751) (5.75,3.723880) (5.875,4.815603)
   (6,5.935082) (6.125,7.082473) (6.25,8.257930) (6.375,9.461598)
   (6.5,10.693616) (6.625,11.954119) (6.75,13.243235) (6.875,14.561086)
   (7,15.907790) (7.125,17.283460) (7.25,18.688202) (7.375,20.122117)
   (7.5,21.585303) (7.625,23.077852) (7.75,24.599852) (7.875,26.151387)
   (8,27.732536) (8.125,29.343374) (8.25,30.983974) (8.375,32.654404)
   (8.5,34.354728) (8.625,36.085008) (8.75,37.845302) (8.875,39.635666)
   (9,41.456152)};
  \draw[clay,line width=1pt] (0,-26.091373)--(9,11.227093);
  \draw[sea,dashed,line width=1pt] (2.36,-39.183992)--(9,39.319533);
  \draw[ink,line width=.85pt] (3,-13.651885)--(3,-31.617388);
  \fill[clay] (3,-13.651885) circle (1.8pt);
  \fill[sea] (7.5,21.585303) circle (1.8pt);
  \fill[sea] (3,-31.617388) circle (1.25pt);
  \node[ink] at (1.12,-33.1) {gap};
  \draw[ink,thin,->] (1.60,-32)--(2.92,-23.7);
  \node[ink] at (4.12,29.9) {$\Psi\left(t\right)$};
  \draw[ink,thin,->] (4.96,28.8)--(6.97,16.1);
 \end{scope}
 \begin{scope}[shift={(8.04cm,-2.08cm)},x=.70cm,y=.047cm]
  \draw[ink!52,->] (0,-3)--(0,106) node[above] {error};
  \draw[ink!52,->] (-.10,0)--(9.40,0) node[right] {$t$};
  \node[ink,below left] at (0,0) {$0$};
  \draw[clay,line width=1pt] plot coordinates {
   (0,24.209052) (0.125,22.233661) (0.25,20.342329) (0.375,18.535056)
   (0.5,16.811842) (0.625,15.172687) (0.75,13.617592) (0.875,12.146556)
   (1,10.759579) (1.125,9.456661) (1.25,8.237803) (1.375,7.103003)
   (1.5,6.052263) (1.625,5.085582) (1.75,4.202960) (1.875,3.404398)
   (2,2.689895) (2.125,2.059451) (2.25,1.513066) (2.375,1.050740)
   (2.5,0.672474) (2.625,0.378266) (2.75,0.168118) (2.875,0.042030)
   (3,0.000000) (3.125,0.042030) (3.25,0.168118) (3.375,0.378266)
   (3.5,0.672474) (3.625,1.050740) (3.75,1.513066) (3.875,2.059451)
   (4,2.689895) (4.125,3.404398) (4.25,4.202960) (4.375,5.085582)
   (4.5,6.052263) (4.625,7.103003) (4.75,8.237803) (4.875,9.456661)
   (5,10.759579) (5.125,12.146556) (5.25,13.617592) (5.375,15.172687)
   (5.5,16.811842) (5.625,18.535056) (5.75,20.342329) (5.875,22.233661)
   (6,24.209052) (6.125,26.268503) (6.25,28.412013) (6.375,30.639582)
   (6.5,32.951210) (6.625,35.346898) (6.75,37.826644) (6.875,40.390450)
   (7,43.038315) (7.125,45.770240) (7.25,48.586223) (7.375,51.486266)
   (7.5,54.470368) (7.625,57.538529) (7.75,60.690749) (7.875,63.927029)
   (8,67.247368) (8.125,70.651766) (8.25,74.140223) (8.375,77.712739)
   (8.5,81.369315) (8.625,85.109950) (8.75,88.934644) (8.875,92.843397)
   (9,96.836209)};
  \draw[maincurve] plot coordinates {
   (0,6.333502) (0.125,5.825595) (0.25,5.338502) (0.375,4.872235)
   (0.5,4.426814) (0.625,4.002267) (0.75,3.598630) (0.875,3.215948)
   (1,2.854273) (1.125,2.513667) (1.25,2.194198) (1.375,1.895945)
   (1.5,1.618993) (1.625,1.363437) (1.75,1.129381) (1.875,0.916936)
   (2,0.726222) (2.125,0.557369) (2.25,0.410514) (2.375,0.285801)
   (2.5,0.183384) (2.625,0.103424) (2.75,0.046089) (2.875,0.011554)
   (3,0.000000) (3.125,0.011617) (3.25,0.046598) (3.375,0.105140)
   (3.5,0.187447) (3.625,0.293726) (3.75,0.424187) (3.875,0.579042)
   (4,0.758505) (4.125,0.962791) (4.25,1.192114) (4.375,1.446691)
   (4.5,1.726734) (4.625,2.032455) (4.75,2.364065) (4.875,2.721770)
   (5,3.105773) (5.125,3.516273) (5.25,3.953466) (5.375,4.417543)
   (5.5,4.908688) (5.625,5.427083) (5.75,5.972900) (5.875,6.546311)
   (6,7.147478) (6.125,7.776557) (6.25,8.433702) (6.375,9.119058)
   (6.5,9.832764) (6.625,10.574955) (6.75,11.345759) (6.875,12.145297)
   (7,12.973689) (7.125,13.831047) (7.25,14.717477) (7.375,15.633080)
   (7.5,16.577954) (7.625,17.552191) (7.75,18.555879) (7.875,19.589102)
   (8,20.651939) (8.125,21.744465) (8.25,22.866753) (8.375,24.018871)
   (8.5,25.200883) (8.625,26.412851) (8.75,27.654833) (8.875,28.926885)
   (9,30.229059)};
  \node[clay] at (3.78,81) {$\left(t-y\left(r\right)\right)^2/g^2$};
  \draw[clay,thin,->] (5.45,78)--(7.92,66.3);
  \node[ink] at (3.62,41.1) {tangent error};
  \draw[ink,thin,->] (5.12,38.5)--(7.92,22.9);
  \fill[ink] (3,0) circle (1.75pt);
  \node[ink,below] at (3,0) {$y\left(r\right)$};
 \end{scope}
\end{tikzpicture}
\caption{The two tangents and the resulting estimate for $n=6$, $y(r)=3$, and $y(\sigma)=7.5$. The left figure compares the solid tangent at $y(r)$ with the dashed tangent at $y(\sigma)$ at $t=y(r)$. The marked gap is the left-hand side of \eqref{eq:twopoints}. In the right figure, the error in \eqref{eq:newtangents} lies below the parabola in \eqref{eq:newtangents} and is zero at $y(r)$.}
\label{fig:taylor}
\end{figure}
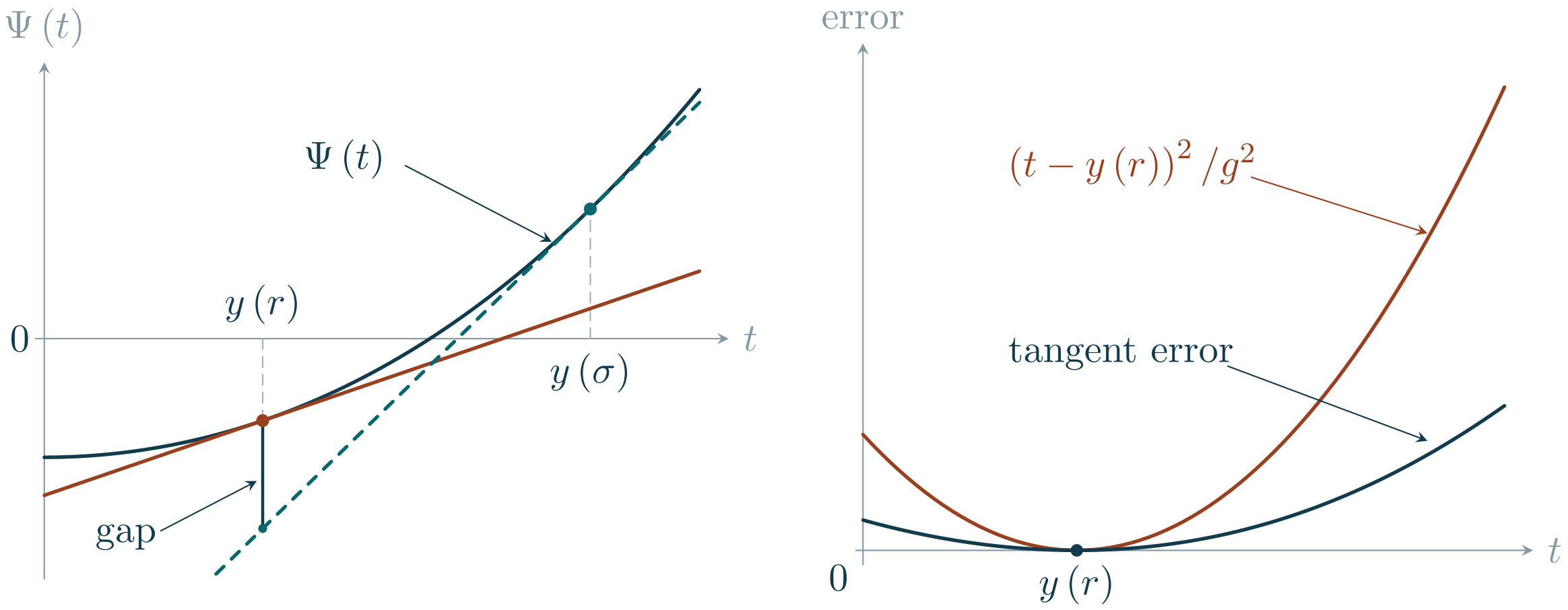

Subtracting $\mathcal K F^2$ from the left hand side of \eqref{eq:projection} and dividing by $F^2$, one has $2Ht-\mathcal K+\left(t-y\right)^2/g^2$ at $t=\left\lvert\nabla F\right\rvert/F$. To compare this polynomial with \eqref{eq:support}, keep $r$ fixed. Below, we omit the dependence on $r$ of $H$, $y$, and $\mathcal K$, and denote $g\left(s\left(r\right)\right)$ by $g$. For $0<\sigma<1$, let
$D=H\left(r\right)-H\left(\sigma\right)$. Subtracting the line at $r$ from the line at $\sigma$ gives
\begin{equation}\label{eq:linediff}
\begin{aligned}
 2H\left(\sigma\right)t-\mathcal K\left(\sigma\right)-\left(2Ht-\mathcal K\right)
 &=-2Dt-\left[\mathcal K\left(\sigma\right)-\mathcal K\right]\\
 &=-2D\left(t-y\right)
   -\left[\mathcal K\left(\sigma\right)-\mathcal K+2yD\right].
\end{aligned}
\end{equation}
If $g\ne0$ and the last parenthesis is at least $g^2D^2$, completing the square gives the following lower bound for this difference,
\begin{equation}\label{eq:squareline}
 -2D\left(t-y\right)-g^2D^2
 =\frac{\left(t-y\right)^2}{g^2}
       -\left(gD+\frac{t-y}{g}\right)^2
 \le\frac{\left(t-y\right)^2}{g^2}.
\end{equation}
It therefore suffices to prove
\begin{equation}\label{eq:twopoints}
 \mathcal K\left(\sigma\right)-\mathcal K\left(r\right)
 -2y\left(r\right)\left[H\left(\sigma\right)-H\left(r\right)\right]
 \ge g^2\left[H\left(\sigma\right)-H\left(r\right)\right]^2.
\end{equation}
To explain \eqref{eq:twopoints}, compute the two lines at the same independent variable $t=y\left(r\right)$. In the order $r,\sigma$, their vertical separation is
\begin{align*}
 &\left[2H\left(r\right)y\left(r\right)-\mathcal K\left(r\right)\right]
 -\left[2H\left(\sigma\right)y\left(r\right)-\mathcal K\left(\sigma\right)\right]\\
 &\qquad=\mathcal K\left(\sigma\right)-\mathcal K\left(r\right)
       -2y\left(r\right)\left[H\left(\sigma\right)-H\left(r\right)\right].
\end{align*}
Thus the left hand side of \eqref{eq:twopoints} is the gap between the two lines at the first point of contact
(Figure~\ref{fig:taylor}). The required lower bound is $g^2/4$ times the square of the difference in their slopes. The factor $g^2$ is evaluated at the fixed radius $r$.
Interchanging the radii replaces $g\left(s\left(r\right)\right)^2$
by $g\left(s\left(\sigma\right)\right)^2$. Thus we obtain two different orders of the estimates for $r$ and $\sigma$.

\begin{lemma}\label{lem:tangents}
Suppose that $\theta_0$ and $\theta$ are differentiable functions
on $\left(0,1\right)$ satisfying
\begin{subequations}
\begin{gather}
 0<g^2<\theta_0<\theta<y/H,\label{eq:weights}\\
 \theta_0'>0,\label{eq:theta0inc}\\
 y'-\theta H'>0,\label{eq:derivativebounds}\\
 y'-\theta H'-\tfrac12\theta'H>0.\label{eq:halfbound}
\end{gather}
\end{subequations}
Then $y'>0$, \eqref{eq:twopoints} holds for all $r,\sigma\in\left(0,1\right)$
and the supremum in \eqref{eq:support} is finite. Moreover, for every
$0<r<1$ we have
\begin{equation}\label{eq:newtangents}
 2Ht-\mathcal K\le\Psi\left(t\right)
 \le 2Ht-\mathcal K+\frac{\left(t-y\right)^2}{g^2}
 \qquad\left(t\ge0\right).
\end{equation}
\end{lemma}

\begin{proof}
From \eqref{eq:Hincreasing}, \eqref{eq:weights}, and \eqref{eq:derivativebounds}, one has
$y'>\theta H'>0$. First assume $\sigma\ge r$.
By \eqref{eq:newcompat} the left side of \eqref{eq:twopoints} is
\begin{align*}
 &\int_r^\sigma\left[\mathcal K'\left(\rho\right)
                   -2y\left(r\right)H'\left(\rho\right)\right]\dd\rho\\
 &\qquad=2\int_r^\sigma
 \left[y\left(\rho\right)-y\left(r\right)\right]H'\left(\rho\right)\dd\rho.
\end{align*}
When $r\le\tau\le\rho\le\sigma$, we have
$\theta\left(\tau\right)>\theta_0\left(\tau\right)\ge\theta_0\left(r\right)$
by \eqref{eq:weights} and \eqref{eq:theta0inc}.
Therefore \eqref{eq:derivativebounds} and $H'>0$ imply
\begin{align*}
 y\left(\rho\right)-y\left(r\right)
 &=\int_r^\rho y'\left(\tau\right)\dd\tau
 \ge\theta_0\left(r\right)\int_r^\rho H'\left(\tau\right)\dd\tau\\
 &=\theta_0\left(r\right)\left[H\left(\rho\right)-H\left(r\right)\right].
\end{align*}
Thus the preceding integral has the following lower bound
\begin{align*}
 &\theta_0\left(r\right)\int_r^\sigma\frac{\dd}{\dd\rho}
          \left[H\left(\rho\right)-H\left(r\right)\right]^2\dd\rho\\
 &\qquad=\theta_0\left(r\right)\left[H\left(\sigma\right)-H\left(r\right)\right]^2
 \ge g^2D^2,
\end{align*}
where we used \eqref{eq:weights} at $r$.

Now suppose $\sigma<r$. The inequality $\theta_0\left(\tau\right)\ge\theta_0\left(r\right)$ used above is reversed for $\sigma\le\tau<r$. 
Instead, fix $\sigma$ and let $\rho$ vary from $\sigma$ to $r$.
In this differentiation process, write $D\left(\rho\right)=H\left(\rho\right)-H\left(\sigma\right)$.
From \eqref{eq:newcompat} and \eqref{eq:twopoints}, the left-hand side is
\[
2\int_\sigma^r\left[y\left(r\right)-y\left(\rho\right)\right]H'\left(\rho\right)\dd\rho.
\]
Since $D'=H'$, $\mathcal K'=2yH'$ by \eqref{eq:newcompat},
the product rule gives that all unmarked quantities are evaluated at $\rho$,
\begin{align*}
 &\frac{\dd}{\dd\rho}\left[\mathcal K\left(\sigma\right)-\mathcal K\left(\rho\right)
      +2y\left(\rho\right)D\left(\rho\right)-\theta\left(\rho\right)D\left(\rho\right)^2\right]\\
 &\quad=-2yH'+2y'D+2yH'-\theta'D^2-2\theta D H'\\
 &\quad=2D\left(y'-\theta H'-\tfrac12\theta'D\right).
\end{align*}
From \eqref{eq:Hincreasing}, we have $0\le D=H-H\left(\sigma\right)<H$.
The factor in parentheses is positive, because
\begin{align*}
 y'-\theta H'-\tfrac12\theta'D
 &=\left(1-\frac DH\right)\left(y'-\theta H'\right)\\
 &\quad+\frac DH\left(y'-\theta H'-\tfrac12\theta'H\right)>0
\end{align*}
which follows from \eqref{eq:derivativebounds} and \eqref{eq:halfbound}.
The bracketed term being differentiated vanishes at $\rho=\sigma$. When $\sigma<\rho<r$ ($D\left(\rho\right)>0$),
its derivative is strictly positive.
By the mean value theorem, let $D=H\left(r\right)-H\left(\sigma\right)$, one has
\[
 \mathcal K\left(\sigma\right)-\mathcal K\left(r\right)+2y\left(r\right)D
 >\theta\left(r\right)D^2\ge g^2D^2.
\]
This proves \eqref{eq:twopoints} in both cases.

Finally, fix $r\in\left(0,1\right)$ and $t\ge0$.
The brackets in \eqref{eq:linediff} carry a negative sign. Therefore
\eqref{eq:twopoints} and \eqref{eq:squareline}
yield, for each $\sigma\in\left(0,1\right)$,
\begin{align*}
 &2H\left(\sigma\right)t-\mathcal K\left(\sigma\right)
       -\left(2Ht-\mathcal K\right)\\
 &\qquad=-2D\left(t-y\right)
       -\left[\mathcal K\left(\sigma\right)-\mathcal K+2yD\right]\\
 &\qquad\le -2D\left(t-y\right)-g^2D^2\\
 &\qquad=\frac{\left(t-y\right)^2}{g^2}
          -\left(gD+\frac{t-y}{g}\right)^2
 \le\frac{\left(t-y\right)^2}{g^2}.
\end{align*}
Only the square subtracted in the last line depends on $\sigma$.
From \eqref{eq:yboundary}, \eqref{eq:fboundary}, and
\eqref{eq:Hgap}, this bound is finite. Taking the supremum and using
\eqref{eq:support} yields
\[
\Psi\left(t\right)\le 2Ht-\mathcal K+\frac{\left(t-y\right)^2}{g^2}.
\]
The line $\sigma=r$ gives a lower bound
$2Ht-\mathcal K\le\Psi\left(t\right)$. Take the supremum over its upper bound on $0<\sigma<1$. Thus
\begin{align*}
 2H\left(r\right)t-\mathcal K\left(r\right)
 &\le\sup_{0<\sigma<1}
       \left\{2H\left(\sigma\right)t-\mathcal K\left(\sigma\right)\right\}\\
 &=\Psi\left(t\right)\\
 &\le 2H\left(r\right)t-\mathcal K\left(r\right)
 +\frac{\left(t-y\left(r\right)\right)^2}{g\left(s\left(r\right)\right)^2}.
\end{align*}
This is \eqref{eq:newtangents}.
\end{proof}

The right panel of Figure~\ref{fig:taylor} illustrates the conclusion of Lemma~\ref{lem:tangents}. Subtracting a fixed line from $\Psi$ leaves a nonnegative error, which is bounded by a parabola that vanishes at $y\left(r\right)$.

\subsection{Estimates from the radial equations}

The first condition in Lemma~\ref{lem:tangents} requires the two weights to lie strictly between $g^2$ and $y/H$.
From \eqref{eq:gchain} and \eqref{eq:HK}, these two endpoints are
\[
 g^2=f^2\left(\frac{1-sy}{b}\right)^2,\qquad
 \frac yH=f^2\frac yL.
\]
After dividing out $f^2$, the two expressions can be compared using the ball modes and the radial equations for $W$ and $Z$.
Throughout the calculation, $0<r<1$, $s=U_{B_1}\left(r\right)/P_{B_1}\left(r\right)$ as in \eqref{eq:sdef}. The dot denotes $r\,\dd/\dd r$. For the logarithmic derivatives of $W$ and $Z$ and the square of their ratio, let
\begin{subequations}
\begin{align}
 w&=-\frac{\dot W}{W},\label{eq:wdef}\\
 z&=-\frac{\dot Z}{Z},\label{eq:xdef}\\
 q&=\left(\frac{W}{Z}\right)^2.\label{eq:qdef}
\end{align}
\end{subequations}
By \eqref{eq:WJsign} and \eqref{eq:WIsign},
$W'=W_J'-W_I'<0$. In addition, $W=W_J-W_I>0$ and $Z-W=2W_I>0$.
Thus $w>0$ and $0<q<1$. Substituting $P_{B_1}=rW$ in \eqref{eq:Pball} into \eqref{eq:A} yields
\begin{equation}\label{eq:wA}
 rA=-r\frac{P_{B_1}'}{P_{B_1}}=-1-r\frac{W'}{W}=w-1.
\end{equation}
In particular, $r\left(A+1/r\right)=w$. To express $rL$ and
$r^2Ly$ in terms of $w$, write
\begin{subequations}
\begin{align}
 a&=rsV,\label{eq:adef}\\
 B&=\frac{r^2V}{w},\label{eq:Bdef}\\
 p&=B-a.\label{eq:pdef}
\end{align}
\end{subequations}
With this notation, \eqref{eq:newL} and \eqref{eq:y} become
\begin{align}
 \ell&:=rL=rA+rsV+2=w+a+1,\label{eq:rL}\\
 r^2Ly&=\left(rA+1\right)^2+r^2V=w\left(w+B\right).
 \label{eq:rLy}
\end{align}
Both $a$ and $B$ are positive by \eqref{eq:V}. Dividing
\eqref{eq:adef} by \eqref{eq:Bdef} and using \eqref{eq:wA} and
\eqref{eq:strictcoord}, we obtain
\begin{equation}\label{eq:aB}
 \frac{a}{B}=\frac{rsV}{r^2V/w}=\frac{ws}{r}
 =s\left(A+\frac1r\right)<1.
\end{equation}
Thus $p=B-a>0$. To bound $g^2$ from above, we also need $p<a$.
These estimates, as well as the bound on $B$, are obtained from the radial equation.

\begin{lemma}\label{lem:radialbounds}
For $0<r<1$ we have
\begin{gather}
 wq\le z<w\sqrt q,\label{eq:wx}\\
 n=z+aq,\label{eq:xaq}\\
 2<\gamma<B<n+2,\label{eq:Bgamma}\\
 B+z>n+2,\label{eq:Bx}\\
 0<p<a.\label{eq:pbounds}
\end{gather}
\end{lemma}
\begin{proof}
The identities $Z^2-W^2=4W_JW_I$ and $Z-W=2W_I$ relate
\eqref{eq:wx} to the signs of $\left(W_JW_I\right)'$ and $W_I'$.
Indeed, by \eqref{eq:wdef}, \eqref{eq:xdef} and \eqref{eq:qdef},
\begin{align*}
 z-wq
 &=-\frac{r}{Z^2}\left(ZZ'-WW'\right)
 =-\frac{r}{2Z^2}\left(Z^2-W^2\right)'
 =-\frac{2r}{Z^2}\left(W_JW_I\right)'\ge0,\\
 w\sqrt q-z
 &=\frac{r}{Z}\left(Z'-W'\right)=\frac{2rW_I'}{Z}>0
\end{align*}
by \eqref{eq:proddecay} and \eqref{eq:WIsign}. This proves
\eqref{eq:wx}. In particular $0<z<w$.

For \eqref{eq:xaq}, apply the radial Laplacian to $\Delta U_{B_1}$, and use \eqref{eq:ballgrad} and \eqref{eq:xdef}. We obtain
\begin{align*}
 k^4U_{B_1}&=\Delta^2U_{B_1}
 =\frac{1}{r^{n-1}}\left[r^{n-1}\left(\Delta U_{B_1}\right)'\right]'\\
 &=\frac{k^2}{r^{n-1}}\left(r^n Z\right)'
 =k^2\left(nZ+rZ'\right)=k^2Z\left(n-z\right).
\end{align*}
By \eqref{eq:adef} and \eqref{eq:qdef}, substituting now \eqref{eq:sdef}, \eqref{eq:Pball} and \eqref{eq:V}, we find
\[
 aq=r\frac{U_{B_1}}{rW}\frac{k^2Z}{W}\frac{W^2}{Z^2}
 =\frac{k^2U_{B_1}}{Z}=n-z ,
\]
As mentioned above, the same calculation yields the endpoint values. The clamped boundary condition gives
$U_{B_1}\left(1\right)=0$, and
$Z\left(1\right)=\gamma/k^2>0$ by \eqref{eq:gamma}. Thus,
$z=n-k^2U_{B_1}/Z$ tends to $n$ as $r\uparrow1$. At the center,
$Z\left(0\right)=W_J\left(0\right)+W_I\left(0\right)>0$ and evenness gives $Z'\left(0\right)=0$, so $z=-rZ'/Z$ tends
to zero.
For these limits, we write $z\left(1\right)=n$ and $z\left(0\right)=0$.

To estimate $B$, express it as a weighted average of $n+2-z$.
First, we prove that $z$ is strictly increasing. By the quotient rule and the radial equation \eqref{eq:w}, one has
\begin{equation}\label{eq:wflow}
\begin{aligned}
 \dot w
 &=-r\frac{W'}{W}+\frac{r^2\left(W'\right)^2}{W^2}
                        -\frac{r^2W''}{W}\\
 &=w+w^2-\left(n+1\right)w+r^2V
 =w\left(w+B-n\right),
\end{aligned}
\end{equation}
where $k^2Z/W=V$ and $r^2V=wB$ are used.
For $Z$, we have $k^2W/Z=\left(W/Z\right)^2V=qV$.
Using \eqref{eq:zode}, $n-z=aq$ in \eqref{eq:xaq}, and $B=a+p$, we obtain
\begin{equation}\label{eq:xflow}
\begin{aligned}
 \dot z&=z+z^2-\frac{r^2Z''}{Z}
 =z^2-nz+qr^2V\\
 &=q\left(wB-az\right)
 =q\left[a\left(w-z\right)+wp\right]>0.
\end{aligned}
\end{equation}
The sign follows from $w-z>0$ and $p>0$.

Multiplying \eqref{eq:w} by $r^{n+1}$, we have
$\left(r^{n+1}W'\right)'=-k^2r^{n+1}Z$. Evenness and analyticity
give $W'=O\left(r\right)$ at zero, so integration gives
\[
 -r^{n+1}W'\left(r\right)=k^2\int_0^r t^{n+1}Z\left(t\right)\dd t.
\]
Also, from \eqref{eq:xdef},
\[
 \frac{\dd}{\dd t}\left[t^{n+2}Z\left(t\right)\right]
 =t^{n+1}\left[\left(n+2\right)Z\left(t\right)+tZ'\left(t\right)\right]
 =\left[n+2-z\left(t\right)\right]t^{n+1}Z\left(t\right).
\]
Using \eqref{eq:Bdef}, \eqref{eq:V} and \eqref{eq:wdef} and
integrating this last identity, we obtain
\begin{equation}\label{eq:Bmean}
\begin{aligned}
 B\left(r\right)
 &=-\frac{k^2rZ\left(r\right)}{W'\left(r\right)}
 =\frac{r^{n+2}Z\left(r\right)}{\int_0^r t^{n+1}Z\left(t\right)\dd t}\\
 &=\frac{\int_0^r\left(n+2-z\left(t\right)\right)t^{n+1}Z\left(t\right)\dd t}
         {\int_0^r t^{n+1}Z\left(t\right)\dd t}.
\end{aligned}
\end{equation}
The quotient in \eqref{eq:Bmean} is extended to $r=1$, because its denominator is positive there.
When $0<t<r\le1$, \eqref{eq:xflow} and the endpoint values of $z$ give
\[
 n+2-z\left(r\right)<n+2-z\left(t\right)<n+2.
\]
Multiplying by $t^{n+1}Z\left(t\right)>0$, integrating from $0$ to $r$, and dividing by the denominator in \eqref{eq:Bmean}, we have
\[
 n+2-z\left(r\right)<B\left(r\right)<n+2.
\]
This proves \eqref{eq:Bx}. In particular, at $r=1$,
\eqref{eq:Wboundary} and \eqref{eq:gamma} give
\[
 B\left(1\right)=-\frac{k^2Z\left(1\right)}{W'\left(1\right)}
 =\gamma>n+2-z\left(1\right)=2.
\]
To compare $B\left(r\right)$ and $B\left(1\right)$, take the logarithmic derivative of
\eqref{eq:V} and \eqref{eq:Bdef}. There
$\dot V/V=\dot Z/Z-\dot W/W=w-z$. Thus, \eqref{eq:wflow} gives
\begin{equation}\label{eq:Bflow}
 \frac{\dot B}{B}=2+\frac{\dot V}{V}-\frac{\dot w}{w}
 =2+w-z-\left(w+B-n\right)=n+2-B-z<0
\end{equation}
by \eqref{eq:Bx}. Since $r>0$ and $B>0$, we have $B'<0$, and hence $B(r)>B(1)=\gamma$ when $0<r<1$. This proves \eqref{eq:Bgamma}.

It remains to prove $p<a$. By \eqref{eq:pdef}, this is equivalent to $B<2a$.
By \eqref{eq:aB}, \eqref{eq:sdef} and \eqref{eq:Pball},
\[
 \frac{a}{B}=\frac{ws}{r}=\frac{wU_{B_1}}{r^2W}.
\]
Thus $B<2a$ is equivalent to $r^2W/\left(2w\right)<U_{B_1}$.
By continuity, both sides are zero at $r=1$. Indeed,
$r^2W/\left(2w\right)=-rW^2/\left(2W'\right)$ and
$W\left(1\right)=0$, $W'\left(1\right)=-1$ by \eqref{eq:Wboundary}.
Using $\dot U_{B_1}=-r^2W$, $\dot W/W=-w$ and \eqref{eq:wflow},
we compute
\begin{align*}
 r\frac{\dd}{\dd r}\left(\frac{r^2W}{2w}-U_{B_1}\right)
 &=\frac{r^2W}{2w}\left(2-w-\frac{\dot w}{w}\right)+r^2W\\
 &=\frac{r^2W}{2w}\left[2+w-\left(w+B-n\right)\right]\\
 &=\frac{r^2W}{2w}\left(n+2-B\right)>0
\end{align*}
by \eqref{eq:Bgamma}. The difference increases strictly to zero,
and is therefore negative on $\left(0,1\right)$. This proves \eqref{eq:pbounds}.
\end{proof}

\subsection{The two weights}

Using Lemma~\ref{lem:radialbounds}, we construct the two weights in \eqref{eq:weights}.
With $\ell=rL$ in \eqref{eq:rL}, we obtain from \eqref{eq:HK} and \eqref{eq:rLy}
\begin{equation}\label{eq:rangeupper}
 \frac{y}{H}=\frac{f^2r^2Ly}{\left(rL\right)^2}
 =\frac{f^2w}{\ell^2}\left(w+B\right).
\end{equation}
In \eqref{eq:rangeupper}, replacing $B$ by its lower bound $2$ yields the first weight.
We show below that it is greater than $g^2$ and increasing, but that it fails to satisfy \eqref{eq:halfbound} near $r=1$. The second weight uses the $q/n$ part of the difference between the first weight and $y/H$.

\begin{lemma}\label{lem:bothweights}
With $\kappa=\left(B-2\right)/n$, the functions
\begin{align}
 \theta_0&=\frac{f^2w}{\ell^2}\left(w+2\right),\label{eq:firstweight}\\
 \theta&=\theta_0+\frac{f^2w}{\ell^2}\,\kappa q\label{eq:secondweight}
\end{align}
satisfy \eqref{eq:weights}, \eqref{eq:theta0inc},
\eqref{eq:derivativebounds} and \eqref{eq:halfbound}.
\end{lemma}
\begin{proof}
\emph{Bounds for the weights.}
By \eqref{eq:rL} and \eqref{eq:pdef},
$w+B=w+a+p=\ell+p-1$. Dividing \eqref{eq:rLy} by $\ell$ gives
\begin{equation}\label{eq:ry}
 ry=\frac{w\left(w+B\right)}{\ell}
 =w+\frac{w\left(p-1\right)}{\ell}.
\end{equation}
From \eqref{eq:aB}, $s/r=a/\left(wB\right)$. Thus, \eqref{eq:wA}, \eqref{eq:b}, and \eqref{eq:ry} give
\begin{align*}
 b&=1-sA=1-\frac{a\left(w-1\right)}{wB}
   =\frac{w\left(B-a\right)+a}{wB}=\frac{a+wp}{wB},\\
 1-sy&=1-\frac{a\left(w+B\right)}{B\ell}
   =\frac{B\left(w+a+1\right)-a\left(w+B\right)}{B\ell}
   =\frac{B+wp}{B\ell}.
\end{align*}
By \eqref{eq:gchain} and $B=a+p$,
\[
 \frac{g}{f}=\frac{1-sy}{b}
 =\frac{w}{\ell}\frac{B+wp}{a+wp}
 =\frac{w}{\ell}\left(1+\frac{p}{a+wp}\right).
\]
From \eqref{eq:pbounds}, $a>p>0$, so
$a+wp>\left(1+w\right)p$. Using
$w\left(w+2\right)=\left(w+1\right)^2-1$ and \eqref{eq:firstweight}, we obtain
\begin{align*}
 0<\frac{\ell^2g^2}{f^2w}
 &=w\left(1+\frac{p}{a+wp}\right)^2
 <w\left(1+\frac{1}{1+w}\right)^2\\
 &=\left(w+2\right)\left(1-\frac{1}{\left(w+1\right)^2}\right)
 <w+2=\frac{\ell^2\theta_0}{f^2w}.
\end{align*}
To determine that $\theta$ lies between $\theta_0$ and $y/H$,
subtract \eqref{eq:firstweight} from \eqref{eq:rangeupper}
and use \eqref{eq:secondweight}. This yields
\[
 \theta-\theta_0=\frac{q}{n}\frac{f^2w}{\ell^2}\left(B-2\right)
  =\frac{q}{n}\left(\frac yH-\theta_0\right).
\]
From \eqref{eq:Bgamma} and $0<q/n<1$, we have
$\theta_0<\theta<y/H$, proving \eqref{eq:weights}.

\emph{Differentiation of the radial quantities.}
Here $\dot f$ denotes $r\,\dd f\left(s\left(r\right)\right)/\dd r$.
By \eqref{eq:logf}, \eqref{eq:wA} and \eqref{eq:ry},
\begin{equation}\label{eq:fdot}
 \frac{\dot f}{f}=rA-ry=-1-\frac{w\left(p-1\right)}{\ell}.
\end{equation}
The derivatives with respect to $w$ and $B$ are conveniently computed using the positive difference $\lambda=B+z-n-2$ in \eqref{eq:Bx}. From \eqref{eq:wflow}, \eqref{eq:Bflow}, and \eqref{eq:qdef},
\begin{gather}
 \frac{\dot w}{w}=w+B-n=2+\lambda+w-z,\label{eq:wshort}\\
 \dot B=-B\lambda,\label{eq:Bshort}\\
 \frac{\dot q}{q}=2\left(\frac{\dot W}{W}-\frac{\dot Z}{Z}\right)
 =-2\left(w-z\right).\label{eq:qshort}
\end{gather}
Differentiating $z+aq=n$ in \eqref{eq:xaq} gives
$q\dot a=-a\dot q-\dot z$. By \eqref{eq:qshort} and \eqref{eq:xflow},
\begin{equation}\label{eq:aflow}
 \dot a=2a\left(w-z\right)-\left[a\left(w-z\right)+wp\right]
       =a\left(w-z\right)-wp.
\end{equation}
Also $B=a+p$ and $n-z=aq$ give
\begin{equation}\label{eq:lambdap}
 \lambda=B-2-\left(n-z\right)=p-2+a\left(1-q\right).
\end{equation}
When differentiating with respect to $w/\ell$, the difference $\dot w/w-\dot\ell/\ell$ arises.
To separate the common term $w-z$ in these two logarithmic derivatives, use
\eqref{eq:wshort}, \eqref{eq:aflow} and \eqref{eq:lambdap} to write
\begin{equation}\label{eq:elldot}
\begin{aligned}
 E&:=\dot\ell-\ell\left(w-z\right)\\
  &=\dot w+\dot a-\left(w+a+1\right)\left(w-z\right)\\
  &=w\left(2+\lambda-p\right)-\left(w-z\right)
   =wa\left(1-q\right)-\left(w-z\right).
\end{aligned}
\end{equation}
The last expression gives
\[
 E-w\left(a-1\right)\left(1-q\right)
 =w\left(1-q\right)-\left(w-z\right)=z-wq\ge0
\]
by \eqref{eq:wx}. Since $w-z>0$ and $w<\ell$, we obtain
\begin{equation}\label{eq:boundE}
 w\left(a-1\right)\left(1-q\right)
 \le E\le wa\left(1-q\right)\le\ell a\left(1-q\right).
\end{equation}
The two expressions in the last line of \eqref{eq:elldot} also give
\begin{align}
 E+w\left(p-1\right)
 &=w\left(2+\lambda-p\right)-w+z+w\left(p-1\right)
 =z+w\lambda,\label{eq:Eplus}\\
 w\left(a-1\right)-E
 &=wa-w-wa\left(1-q\right)+w-z=waq-z.\label{eq:Eminus}
\end{align}

\emph{Monotonicity of $\theta_0$.}
Taking the logarithmic derivative of \eqref{eq:firstweight} yields
\[
 \frac{\dot\theta_0}{2\theta_0}
 =\frac{\dot f}{f}+\frac12\left(\frac{\dot w}{w}
        +\frac{\dot w}{w+2}\right)-\frac{\dot\ell}{\ell}
 =\frac{\dot f}{f}+\frac{w+1}{w+2}\frac{\dot w}{w}
        -\frac{\dot\ell}{\ell}.
\]
To estimate $y'-\theta_0H'$ and
$y'-\theta_0H'-\tfrac12\theta_0'H$, we need the product
$\theta_0'H$. Multiplying by $r^2\ell^2/\left(2w\right)$
cancels the denominator in the logarithmic derivative. Indeed,
\[
 rH=\frac{\ell}{f^2},\qquad
 \frac{r^2\ell^2}{2w}\theta_0'H
 =\frac{\ell^2}{w}\left(rH\right)\theta_0\,
         \frac{\dot\theta_0}{2\theta_0}
 =\ell\left(w+2\right)\frac{\dot\theta_0}{2\theta_0},
\]
which follows from \eqref{eq:HK}, \eqref{eq:rL}, and \eqref{eq:firstweight}.
Substituting \eqref{eq:fdot}, \eqref{eq:wshort}, and \eqref{eq:elldot} into the logarithmic derivative above yields
\begin{align*}
 \frac{r^2\ell^2}{2w}\theta_0'H
 &=-\left(w+2\right)\left[\ell+w\left(p-1\right)\right]\\
 &\quad+\ell\left(w+1\right)\left(2+\lambda+w-z\right)\\
 &\quad-\left(w+2\right)\left[\ell\left(w-z\right)+E\right].
\end{align*}
The coefficient of $\ell$ simplifies to
\begin{align*}
 &-\left(w+2\right)+\left(w+1\right)\left(2+\lambda+w-z\right)
    -\left(w+2\right)\left(w-z\right)\\
 &\qquad=w+\left(w+1\right)\lambda-\left(w-z\right)
 =\lambda+\left(z+w\lambda\right).
\end{align*}
From \eqref{eq:Eplus}, the term $z+w\lambda$ is exactly the
combination $E+w\left(p-1\right)$ in the remaining terms. Therefore
\begin{equation}\label{eq:weightderiv}
\begin{aligned}
 \frac{r^2\ell^2}{2w}\theta_0'H
 &=\ell\lambda+\ell\left(z+w\lambda\right)
   -\left(w+2\right)\left[E+w\left(p-1\right)\right]\\
 &=\ell\lambda+\left(a-1\right)\left[E+w\left(p-1\right)\right]>0,
\end{aligned}
\end{equation}
where $\ell-w-2=a-1$. Indeed, $2a>a+p=B>2$ by
\eqref{eq:pbounds} and \eqref{eq:Bgamma}, and $z+w\lambda>0$
by \eqref{eq:wx} and \eqref{eq:Bx}. The factor multiplying $\theta_0'$ in \eqref{eq:weightderiv} is positive, proving \eqref{eq:theta0inc}.

\emph{The two derivative estimates for $\theta$.}
By \eqref{eq:ry}, \eqref{eq:firstweight} and $rH=\ell/f^2$, we have
\[
 y-\theta_0H=\frac{w}{r\ell}\left[\left(w+B\right)-\left(w+2\right)\right]
 =\frac{w\left(B-2\right)}{r\ell}.
\]
Here $\dot w/w-1-\dot\ell/\ell=1+\lambda-E/\ell$
by \eqref{eq:wshort} and \eqref{eq:elldot}. Differentiating and
using \eqref{eq:Bshort} gives
\begin{equation}\label{eq:gapderiv}
\begin{aligned}
 \frac{r^2\ell^2}{w}\left(y-\theta_0H\right)'
 &=\ell\left[\left(B-2\right)\left(\frac{\dot w}{w}-1-
         \frac{\dot\ell}{\ell}\right)+\dot B\right]\\
 &=\ell\left[\left(B-2\right)\left(1+\lambda-E/\ell\right)
                  -B\lambda\right]\\
 &=\ell\left(B-2-2\lambda\right)-\left(B-2\right)E.
\end{aligned}
\end{equation}
To evaluate the two derivatives in \eqref{eq:derivativebounds}
and \eqref{eq:halfbound}, we first replace $\theta$ by $\theta_0$.
By the product rule,
\begin{align*}
 y'-\theta_0H'&=\left(y-\theta_0H\right)'+\theta_0'H,\\
 y'-\theta_0H'-\tfrac12\theta_0'H
 &=\left(y-\theta_0H\right)'+\tfrac12\theta_0'H.
\end{align*}
For the first expression we add twice \eqref{eq:weightderiv} to
\eqref{eq:gapderiv}. The terms in $\ell\lambda$ cancel and
$2\left(a-1\right)-\left(B-2\right)=a-p$, so
\begin{equation}\label{eq:fullzero}
\begin{aligned}
 &\frac{r^2\ell^2}{w}\left(y'-\theta_0H'\right)\\
 &\qquad=\ell\left(B-2-2\lambda\right)-\left(B-2\right)E
  +2\ell\lambda+2\left(a-1\right)\left[E+w\left(p-1\right)\right]\\
 &\qquad=\ell\left(B-2\right)+\left(a-p\right)E
     +2w\left(p-1\right)\left(a-1\right).
\end{aligned}
\end{equation}
For the second expression we add \eqref{eq:weightderiv} only
once. The coefficient of $E$ is now
$\left(a-1\right)-\left(B-2\right)=1-p$. Thus
\begin{equation}\label{eq:halfderiv}
\begin{aligned}
 &\frac{r^2\ell^2}{w}\left(y'-\theta_0H'-\tfrac12\theta_0'H\right)\\
 &\qquad=\ell\left(B-2-\lambda\right)
  +\left(p-1\right)\left[w\left(a-1\right)-E\right]\\
 &\qquad=aq\left[\ell+w\left(p-1\right)\right]-\left(p-1\right)z,
\end{aligned}
\end{equation}
where we used $B-2-\lambda=n-z=aq$ from \eqref{eq:lambdap}
and \eqref{eq:xaq}, and $w\left(a-1\right)-E=waq-z$ from
\eqref{eq:Eminus}.

To illustrate why the second term in \eqref{eq:secondweight} is necessary, consider \eqref{eq:halfderiv} near the boundary. Let $\delta=1-r$.
From \eqref{eq:Pball}, \eqref{eq:Pboundary}, and \eqref{eq:Wboundary},
\[
W=\frac{P_{B_1}}r
=\frac{\delta+O\left(\delta^2\right)}{1-\delta}
=\delta+O\left(\delta^2\right),\qquad
w=\frac{1+O\left(\delta\right)}{\delta+O\left(\delta^2\right)}
=\frac1\delta+O\left(1\right).
\]
By \eqref{eq:gamma}, $Z\left(1\right)=\gamma/k^2>0$, so
$q=W^2/Z^2=O\left(\delta^2\right)$. From \eqref{eq:sends} and
\eqref{eq:Vboundary}, we obtain
\[
 a=rsV=\left(1-\delta\right)
 \left(\frac{\delta}{2}+O\left(\delta^2\right)\right)
 \left(\frac{\gamma}{\delta}+O\left(1\right)\right)
 =\frac\gamma2+O\left(\delta\right).
\]
In addition, from the proof of Lemma~\ref{lem:radialbounds}, we have $B\left(1\right)=\gamma$ and hence $p=B-a\to\gamma/2$. Therefore
\[
 aq\left[\ell+w\left(p-1\right)\right]=aq\left(a+1+wp\right)
 =O\left(\delta^2\right)O\left(\delta^{-1}\right)=O\left(\delta\right).
\]
Since $z\left(1\right)=n$, the other term in \eqref{eq:halfderiv} satisfies
\[
 -\left(p-1\right)z\longrightarrow -n\left(\gamma/2-1\right)<0
 \qquad\text{as }r\uparrow1
\]
by \eqref{eq:Bgamma}. The factor $r^2\ell^2/w$ is positive.
Therefore, $\theta_0$ alone does not satisfy \eqref{eq:halfbound} near $1$.

First, verify \eqref{eq:derivativebounds} for $\theta$.
Differentiating $H=\ell/\left(rf^2\right)$ and substituting
\eqref{eq:fdot} and \eqref{eq:elldot}, we obtain
\begin{equation}\label{eq:Hweight}
\begin{aligned}
 r^2f^2H'&=\dot\ell-\ell-2\ell\frac{\dot f}{f}\\
 &=\ell\left(w-z\right)+E-\ell+2\ell+2w\left(p-1\right)\\
 &=\ell\left(1+w-z\right)+E+2w\left(p-1\right).
\end{aligned}
\end{equation}
By \eqref{eq:secondweight}, the difference between the two weights satisfies
$\ell^2\left(\theta-\theta_0\right)/w=\kappa q f^2$.
Substituting \eqref{eq:fullzero} and \eqref{eq:Hweight}, we have
\begin{equation}\label{eq:firstcheck}
\begin{aligned}
 \frac{r^2\ell^2}{w}\left(y'-\theta H'\right)
 &=\frac{r^2\ell^2}{w}\left(y'-\theta_0H'\right)-\kappa q r^2f^2H'\\
 &=\ell\left[B-2-\kappa q\left(1+w-z\right)\right]-\kappa q E\\
 &\quad+\left(a-p\right)E
    +2w\left(p-1\right)\left(a-1-\kappa q\right).
\end{aligned}
\end{equation}
We check the two lines of the last expression separately. In the first line, use
$B-2=n\kappa$ and the upper bound in \eqref{eq:boundE}.
Since $aq=n-z$ by \eqref{eq:xaq}, we find
\begin{align*}
 &\ell\left[B-2-\kappa q\left(1+w-z\right)\right]-\kappa q E\\
 &\quad\ge\kappa\ell\left[n-q\left(1+w-z\right)-qa\left(1-q\right)\right]\\
 &\quad=\kappa\ell\left[n-q-qw+qz-\left(n-z\right)\left(1-q\right)\right]\\
 &\quad=\kappa\ell\left[q\left(n-1\right)+z-wq\right]>0.
\end{align*}
Indeed, $z-wq\ge0$ by \eqref{eq:wx} and $q\left(n-1\right)>0$.
For the second line, \eqref{eq:pbounds} and $n\ge2$ give
$n\kappa=a+p-2<2\left(a-1\right)\le n\left(a-1\right)$.
Given $0<q<1$, this implies
\begin{equation}\label{eq:kappabounds}
 a-1>\kappa>\kappa q>0.
\end{equation}
Since $a-p>0$, the lower bound in \eqref{eq:boundE} gives
$\left(a-p\right)E\ge w\left(a-p\right)\left(a-1\right)\left(1-q\right)$.
Only in this term, replacing $a-1$ with $a-1-\kappa q$, we obtain
\begin{align*}
 &\left(a-p\right)E+2w\left(p-1\right)\left(a-1-\kappa q\right)\\
 &\quad\ge w\left(a-1-\kappa q\right)
        \left[\left(a-p\right)\left(1-q\right)+2\left(p-1\right)\right].
\end{align*}
Regardless of the sign of the $p-1$ symbol, the parentheses are positive. In fact,
multiplying by $a$ and using \eqref{eq:lambdap}, we have
\begin{align*}
 a\left[\left(a-p\right)\left(1-q\right)+2\left(p-1\right)\right]
 &=\left(a-p\right)\left(2-p+\lambda\right)+2a\left(p-1\right)\\
 &=p\left(a+p-2\right)+\left(a-p\right)\lambda>0.
\end{align*}
Indeed, $a+p=B>2$ by \eqref{eq:Bgamma}, $0<p<a$ by
\eqref{eq:pbounds}, and $\lambda>0$ by \eqref{eq:Bx}. Hence both contributions in \eqref{eq:firstcheck} are positive, which proves \eqref{eq:derivativebounds}.

For \eqref{eq:halfbound}, the product rule gives
\[
 \left(\theta-\theta_0\right)H'+\tfrac12\left(\theta-\theta_0\right)'H
 =\frac1{2H}\frac{\dd}{\dd r}\left[\left(\theta-\theta_0\right)H^2\right].
\]
From \eqref{eq:secondweight}, \eqref{eq:HK}, and \eqref{eq:rL}, one has
\[
 \left(\theta-\theta_0\right)H^2
 =\frac{f^2 w\kappa q}{\ell^2}\frac{\ell^2}{r^2 f^4}
 =\frac{\kappa qw}{r^2f^2}.
\]
When differentiating with respect to the last quotient, the factor multiplying
the logarithmic derivatives of $q,w,r^2$ and $f^2$ simplifies
by $rH=\ell/f^2$. From \eqref{eq:fdot},
\eqref{eq:wshort} and \eqref{eq:qshort}, we obtain
\begin{equation}\label{eq:corrderiv}
\begin{aligned}
 &\frac{r^2\ell^2}{wH}\frac{\dd}{\dd r}
                 \left[\left(\theta-\theta_0\right)H^2\right]\\
 &\quad=\frac{r^2\ell^2}{wH}\frac{qw}{r^3f^2}
 \left[\dot\kappa+\kappa\left(\frac{\dot q}{q}
             +\frac{\dot w}{w}-2-2\frac{\dot f}{f}\right)\right]\\
 &\quad=q\ell\left[\dot\kappa+
          \kappa\left(2+\lambda-\left(w-z\right)
                         +\frac{2w\left(p-1\right)}{\ell}\right)\right].
\end{aligned}
\end{equation}
The contribution of the first two terms in parentheses is
$2q\ell\kappa+q\ell\kappa\lambda$, and the contribution of the last term is
$2q\kappa w\left(p-1\right)$. Thus, subtracting \eqref{eq:corrderiv} from twice
\eqref{eq:halfderiv}, we obtain
\begin{equation}\label{eq:secondcheck}
\begin{aligned}
 &\frac{2r^2\ell^2}{w}\left(y'-\theta H'-\tfrac12\theta'H\right)\\
 &\quad=2q\left(a-\kappa\right)\left[\ell+w\left(p-1\right)\right]
    -q\ell\left(\dot\kappa+\kappa\lambda\right)\\
 &\qquad+q\kappa\ell\left(w-z\right)-2\left(p-1\right)z.
\end{aligned}
\end{equation}
Here $\ell+w\left(p-1\right)=a+1+wp>0$ and $a-\kappa>1$ by
\eqref{eq:kappabounds}. 
In addition, by \eqref{eq:Bshort},
\[
 \dot\kappa+\kappa\lambda
 =\frac{-B\lambda+\left(B-2\right)\lambda}{n}
 =-\frac{2\lambda}{n}<0.
\]
Thus the term $-q\ell\left(\dot\kappa+\kappa\lambda\right)$ is positive.
Removing it and using $1$ as a lower bound for $a-\kappa$ shows that
the right-hand side of \eqref{eq:secondcheck} is greater than
\begin{align*}
 &2q\left[\ell+w\left(p-1\right)\right]+q\kappa\ell\left(w-z\right)
       -2\left(p-1\right)z\\
 &\qquad=2q\ell+q\kappa\ell\left(w-z\right)
                    -2\left(p-1\right)\left(z-wq\right).
\end{align*}
For the last term, we do not assume the sign of $p-1$. First,
$n\kappa-2\left(p-1\right)=a+p-2-2\left(p-1\right)=a-p>0$.
Moreover, $z-wq\ge0$ from \eqref{eq:wx}. Next,
\eqref{eq:wx}, \eqref{eq:xaq}, and $q<\sqrt q$ give
\begin{gather*}
 \sqrt q\left(w-z\right)-\left(z-wq\right)
 =\left(1+\sqrt q\right)\left(w\sqrt q-z\right)>0,\\
 n=z+aq<w\sqrt q+a\sqrt q<\ell\sqrt q.
\end{gather*}
Now multiplying by $n<\ell\sqrt q$ and
$0\le z-wq<\sqrt q\left(w-z\right)$, we obtain
\begin{align*}
 2\left(p-1\right)\left(z-wq\right)
 &\le n\kappa\left(z-wq\right)\\
 &\le\kappa\left(\ell\sqrt q\right)\sqrt q\left(w-z\right)
 =q\kappa\ell\left(w-z\right).
\end{align*}
Thus the term $q\kappa\ell\left(w-z\right)$ supplied by the
correction to $\theta_0$ bounds the possible loss from
$2\left(p-1\right)\left(z-wq\right)$.
This explains the fraction $q/n$ in \eqref{eq:secondweight}.
The two bounds involving $\sqrt q$ give $q$, and
$2\left(p-1\right)<B-2=n\kappa$
explains the factor $1/n$.
Hence the right-hand side of \eqref{eq:secondcheck} is greater than
$2q\ell>0$, which proves \eqref{eq:halfbound}.
\end{proof}

We can now describe the graph of $\Psi$ and explain how the above estimates are used. By Lemmas~\ref{lem:tangents} and~\ref{lem:bothweights}, $y'>\theta H'>0$, and \eqref{eq:newtangents} holds. By \eqref{eq:ycenter} and
\eqref{eq:yboundary}, $y$ increases from $0$ to $+\infty$. Therefore, for each $t>0$, there is a unique $r\in(0,1)$ such that $t=y\left(r\right)$.

\indent\emph{The points of contact.}
At $t=y$, the quadratic term in \eqref{eq:newtangents} vanishes,
so the upper and lower bounds coincide, and
\begin{equation}\label{eq:psivalue}
 \Psi\left(y\right)=2Hy-\mathcal K.
\end{equation}
Since $y'>0$, the inverse function theorem yields a smooth inverse function $r=y^{-1}\left(t\right)$ for $t>0$. Evaluating the right-hand side of \eqref{eq:psivalue} at this radius shows that $\Psi$ is smooth there. Differentiating with respect to $r$ and \eqref{eq:newcompat} give
\[
 \Psi'\left(y\right)y'
 =2Hy'+2H'y-\mathcal K'
 =2Hy'+2H'y-2yH'=2Hy'.
\]
Dividing by $y'>0$, we get
\begin{equation}\label{eq:psiprime}
 \Psi'\left(y\right)=2H>0.
\end{equation}
Thus, each line in \eqref{eq:support} is tangent to its own point
$y\left(\sigma\right)$. In particular, for a fixed $r$
and any $t>0$, choosing $\sigma=y^{-1}\left(t\right)$ yields
\begin{align*}
 \Psi\left(t\right)-2H\left(r\right)t+\mathcal K\left(r\right)
 &=\left[2H\left(\sigma\right)t-\mathcal K\left(\sigma\right)\right]
   -\left[2H\left(r\right)t-\mathcal K\left(r\right)\right].
\end{align*}
This connects the two panels of Figure~\ref{fig:taylor}. The error at $t$ is the difference between the two tangents at $t$, while \eqref{eq:twopoints} estimates their difference at $y\left(r\right)$ in the reverse order. Differentiating \eqref{eq:psiprime} gives
$\Psi''\left(y\right)y'=2H'$, so $\Psi''\left(y\right)=2H'/y'>0$ by~\eqref{eq:Hincreasing}.

\indent\emph{The two ends of the graph.}
At the point where the gradient of the transformed function vanishes, the value at the zero is required. By \eqref{eq:newcompat}, $\mathcal K'=2yH'>0$. Hence $-\mathcal K$ is decreasing,
and its supremum on the open interval is its limit at zero. By \eqref{eq:support} and \eqref{eq:centre}, one has
\begin{equation}\label{eq:psizero}
 \Psi\left(0\right)
 =\sup_{0<\sigma<1}\left\{-\mathcal K\left(\sigma\right)\right\}
 =-\mathcal K\left(0\right)<0.
\end{equation}
As $r\downarrow0$, \eqref{eq:ycenter} and \eqref{eq:Hinverse}
yield $Hy=O\left(r^2\right)$ and $H\to0$. Therefore \eqref{eq:psivalue} gives continuity at zero, and \eqref{eq:psiprime} gives $\lim_{t\downarrow0}\Psi'\left(t\right)=0$.
For $t>0$, the mean value theorem gives
\[
 \frac{\Psi\left(t\right)-\Psi\left(0\right)}{t}
 =\Psi'\left(\xi\right)
 \quad\text{for some }0<\xi<t.
\]
The right-hand side tends to zero as $t$ approaches zero. Hence, $\Psi'\left(0\right)=0$
from the right, and $\Psi$ is continuously differentiable,
strictly increasing and strictly convex on $\left[0,+\infty\right)$.

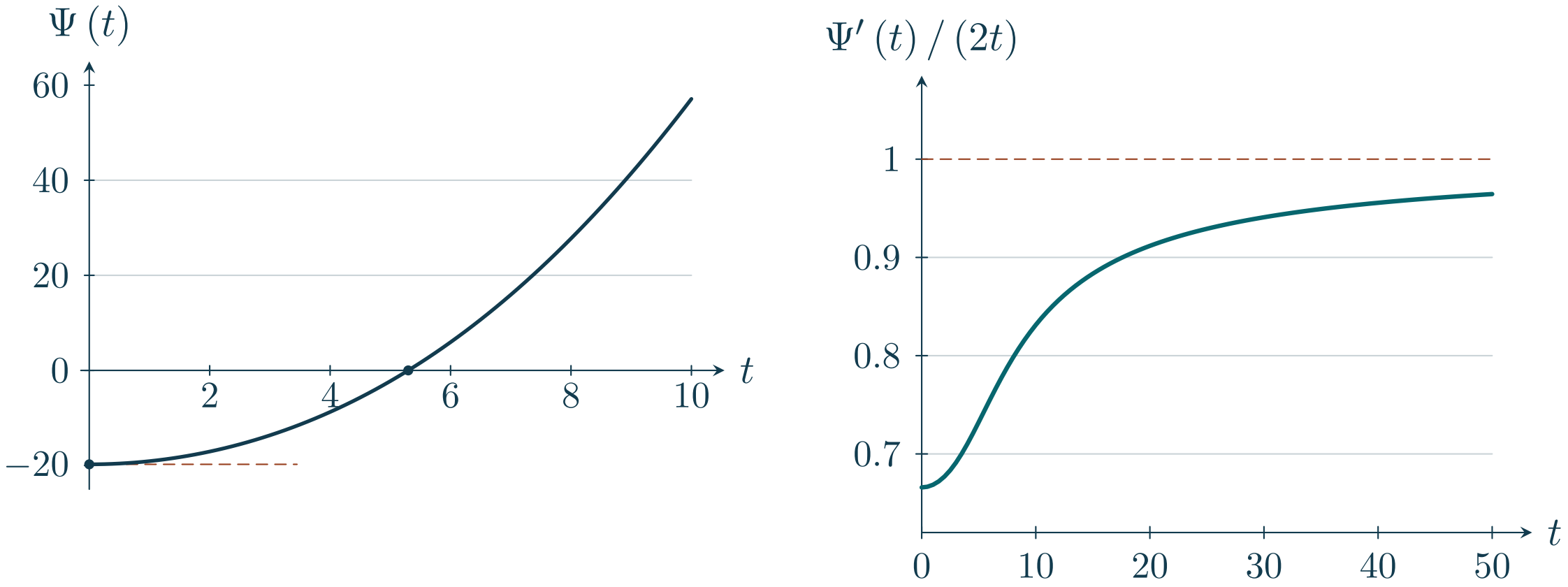
\begin{figure}[!htb]
\centering
\begin{tikzpicture}[scheme]
 \begin{scope}[x=.57cm,y=.045cm]
  \draw[ink!22] (0,20)--(10,20) (0,40)--(10,40);
  \draw[ink,->] (0,-25)--(0,65) node[above] {$\Psi\left(t\right)$};
  \draw[ink,->] (-.14,0)--(10.55,0) node[right] {$t$};
  \foreach \h in {-20,0,20,40,60}
    \draw[ink] (-.08,\h)--(.08,\h) node[pos=0,left] {\footnotesize $\h$};
  \foreach \h in {2,4,6,8,10}
    \draw[ink] (\h,-1)--(\h,1) node[pos=0,below,fill=white,inner sep=1pt,yshift=-1pt] {\footnotesize $\h$};
  \draw[clay,densely dashed] (0,-19.757871)--(3.45,-19.757871);
  \draw[maincurve] plot coordinates {
   (0,-19.757871) (0.125,-19.747466) (0.25,-19.716247) (0.375,-19.664202)
   (0.5,-19.591311) (0.625,-19.497546) (0.75,-19.382871) (0.875,-19.247241)
   (1,-19.090604) (1.125,-18.912898) (1.25,-18.714055) (1.375,-18.493996)
   (1.5,-18.252636) (1.625,-17.989880) (1.75,-17.705624) (1.875,-17.399757)
   (2,-17.072159) (2.125,-16.722700) (2.25,-16.351243) (2.375,-15.957644)
   (2.5,-15.541749) (2.625,-15.103397) (2.75,-14.642420) (2.875,-14.158643)
   (3,-13.651885) (3.125,-13.121956) (3.25,-12.568663) (3.375,-11.991809)
   (3.5,-11.391189) (3.625,-10.766598) (3.75,-10.117825) (3.875,-9.444658)
   (4,-8.746883) (4.125,-8.024285) (4.25,-7.276650) (4.375,-6.503761)
   (4.5,-5.705406) (4.625,-4.881373) (4.75,-4.031451) (4.875,-3.155434)
   (5,-2.253119) (5.125,-1.324307) (5.25,-0.368802) (5.375,0.613587)
   (5.5,1.623044) (5.625,2.659751) (5.75,3.723880) (5.875,4.815603)
   (6,5.935082) (6.125,7.082473) (6.25,8.257930) (6.375,9.461598)
   (6.5,10.693616) (6.625,11.954119) (6.75,13.243235) (6.875,14.561086)
   (7,15.907790) (7.125,17.283460) (7.25,18.688202) (7.375,20.122117)
   (7.5,21.585303) (7.625,23.077852) (7.75,24.599852) (7.875,26.151387)
   (8,27.732536) (8.125,29.343374) (8.25,30.983974) (8.375,32.654404)
   (8.5,34.354728) (8.625,36.085008) (8.75,37.845302) (8.875,39.635666)
   (9,41.456152) (9.125,43.306812) (9.25,45.187692) (9.375,47.098836)
   (9.5,49.040290) (9.625,51.012092) (9.75,53.014281) (9.875,55.046895)
   (10,57.109968)};
  \fill[ink] (0,-19.757871) circle (1.35pt);
  \fill[ink] (5.29733,0) circle (1.35pt);
 \end{scope}
 \begin{scope}[shift={(7.88cm,0)},x=.108cm,y=9.3cm]
  \begin{scope}[shift={(0,-.785)}]
   \draw[ink!22] (0,.7)--(50,.7) (0,.8)--(50,.8) (0,.9)--(50,.9);
   \draw[ink,->] (0,.62)--(0,1.085) node[above] {$\Psi'\left(t\right)/\left(2t\right)$};
   \draw[ink,->] (0,.62)--(53.5,.62) node[right] {$t$};
   \foreach \h in {0.7,0.8,0.9,1}
     \draw[ink] (-.5,\h)--(.5,\h) node[pos=0,left] {\footnotesize $\h$};
   \foreach \h in {0,10,20,30,40,50}
     \draw[ink] (\h,.614)--(\h,.626) node[pos=0,below] {\footnotesize $\h$};
   \draw[clay,densely dashed] (0,1)--(50,1);
   \draw[accent,very thick] plot coordinates {
    (0,0.665896) (0.5,0.666580) (1,0.668642) (1.5,0.672111)
   (2,0.677014) (2.5,0.683354) (3,0.691083) (3.5,0.700081)
   (4,0.710150) (4.5,0.721030) (5,0.732425) (5.5,0.744038)
   (6,0.755606) (6.5,0.766916) (7,0.777811) (7.5,0.788188)
   (8,0.797991) (8.5,0.807196) (9,0.815807) (9.5,0.823840)
   (10,0.831326) (10.5,0.838296) (11,0.844788) (11.5,0.850837)
   (12,0.856479) (12.5,0.861746) (13,0.866670) (13.5,0.871279)
   (14,0.875600) (14.5,0.879655) (15,0.883467) (15.5,0.887056)
   (16,0.890439) (16.5,0.893633) (17,0.896652) (17.5,0.899510)
   (18,0.902218) (18.5,0.904788) (19,0.907230) (19.5,0.909552)
   (20,0.911763) (20.5,0.913871) (21,0.915882) (21.5,0.917803)
   (22,0.919639) (22.5,0.921397) (23,0.923080) (23.5,0.924693)
   (24,0.926241) (24.5,0.927728) (25,0.929156) (25.5,0.930530)
   (26,0.931851) (26.5,0.933124) (27,0.934351) (27.5,0.935533)
   (28,0.936675) (28.5,0.937776) (29,0.938841) (29.5,0.939870)
   (30,0.940865) (30.5,0.941827) (31,0.942759) (31.5,0.943662)
   (32,0.944537) (32.5,0.945386) (33,0.946208) (33.5,0.947007)
   (34,0.947782) (34.5,0.948535) (35,0.949267) (35.5,0.949979)
   (36,0.950670) (36.5,0.951343) (37,0.951998) (37.5,0.952635)
   (38,0.953256) (38.5,0.953861) (39,0.954451) (39.5,0.955025)
   (40,0.955586) (40.5,0.956132) (41,0.956665) (41.5,0.957186)
   (42,0.957694) (42.5,0.958191) (43,0.958675) (43.5,0.959149)
   (44,0.959612) (44.5,0.960065) (45,0.960507) (45.5,0.960940)
   (46,0.961364) (46.5,0.961779) (47,0.962184) (47.5,0.962581)
   (48,0.962970) (48.5,0.963351) (49,0.963725) (49.5,0.964090)
   (50,0.964449)};
  \end{scope}
 \end{scope}
\end{tikzpicture}
\caption{The case $n=6$, parametrized by $t=y\left(r\right)$ using
\eqref{eq:psivalue} and \eqref{eq:psiprime}. In the left panel, the graph of $\Psi$ has a horizontal tangent at $0$. In the right panel, the slope of the function $\tau\mapsto\Psi(\sqrt{\tau})$ at $\tau=t^2$ approaches $1$ from below as $t\to+\infty$. The dashed lines represent this tangent and the limiting slope, respectively. At $t=0$, the right panel shows the limit $H'\left(0\right)/y'\left(0\right)$.}
\label{fig:psi}
\end{figure}

As $F$ tends to zero, the variable $\left\lvert\nabla F\right\rvert/F$
may become arbitrarily large. As $t=y\left(r\right)\to+\infty$,
we have $r\uparrow1$. By \eqref{eq:psiprime} and~\eqref{eq:Hgap},
\[
 \Psi'\left(t\right)-2t=2\left(H-y\right)
       =2\left(2-\gamma\right)+O\left(1-r\right).
\]
Thus the difference is bounded on $\left[1,+\infty\right)$. Integrating it gives
\begin{equation}\label{eq:psigrowth}
\begin{aligned}
 \Psi\left(t\right)-t^2
 &=\Psi\left(1\right)-1+
    \int_1^t\left[\Psi'\left(\xi\right)-2\xi\right]\dd\xi\\
 &=O\left(t\right)\qquad\text{as }t\to+\infty.
\end{aligned}
\end{equation}
In particular, $\Psi\left(t\right)/t^2\to1$. Since the graph starts below zero and increases strictly to $+\infty$, it intersects the horizontal axis exactly once (left panel of Figure~\ref{fig:psi}).

\indent\emph{Why the upper estimate requires a separate argument.}
If $\tau\mapsto\Psi\left(\sqrt\tau\right)$ were concave, its tangent at $\tau=y^2$ would provide an upper bound at $\tau=t^2$. In fact, the slope there is $\Psi'\left(y\right)/\left(2y\right)=H/y$, so \eqref{eq:psivalue} would yield
\begin{align*}
 \Psi\left(t\right)
 &\le\Psi\left(y\right)+\frac Hy\left(t^2-y^2\right)\\
 &=2Ht-\mathcal K+\frac Hy\left(t-y\right)^2.
\end{align*}
This would imply the upper bound in \eqref{eq:newtangents}, since \eqref{eq:weights} gives $H/y<1/g^2$.

In fact, as shown in the right panel of Figure~\ref{fig:psi}, the slope $H/y$ increases near $r=1$. By \eqref{eq:Bgamma}, $\gamma>2$. Differentiating the convergent expansion \eqref{eq:ratio} and using $\dd\left(1-r\right)/\dd r=-1$, we obtain, for $r$ sufficiently close to $1$,
\[
 \frac{\dd}{\dd r}\left(\frac Hy\right)
 =\gamma-2+O\left(1-r\right)>0.
\]
Since $\dd\left(y^2\right)/\dd r=2yy'>0$, the chain rule gives
\[
 \left.\frac{\dd^2}{\dd\tau^2}\Psi\left(\sqrt{\tau}\right)
 \right|_{\tau=y^2}
 =\frac{1}{2yy'}\frac{\dd}{\dd r}\left(\frac Hy\right)>0.
\]
Thus, the proposed concavity fails for all sufficiently large $\tau$.
The two weights in Lemma~\ref{lem:bothweights} directly yield the required quadratic form estimate,
and the coefficient $1/g^2$ is provided by the Hessian comparison.

\section{Proof of Theorem~\ref{thm:main}}\label{sec:comparison}

First, normalize the volume by $\left\lvert\Om\right\rvert=\omega_n$.
We prove the lower bound in \eqref{eq:target} for every nonnegative $F\in H^1_0\left(\Om\right)$. For the upper bound, we use a specific transformation of the test function $u$, with $v=\left\lvert u\right\rvert$ and
$P=\left\lvert\nabla u\right\rvert$ in \eqref{eq:Fdef} wherever both are positive. To cover the points where $F=0$,
for $a\ge0$ and $\eta\in\R^n$, let
\begin{equation}\label{eq:integrand}
 \mathcal I\left(a,\eta\right)=
 \begin{cases}
 a^2\Psi\left(\left\lvert\eta\right\rvert/a\right),& a>0,\\
 \left\lvert\eta\right\rvert^2,& a=0.
 \end{cases}
\end{equation}
By \eqref{eq:psigrowth} and continuity on bounded intervals,
$\left\lvert\Psi\left(t\right)-t^2\right\rvert$
is bounded by a constant multiple of $1+t$ for all $t\ge0$. Multiplying this bound by $a^2$ at $t=\left\lvert\eta\right\rvert/a$ yields
\[
 \left\lvert\mathcal I\left(a,\eta\right)-\left\lvert\eta\right\rvert^2\right\rvert
 \le \mathrm{const.}\left(a^2+a\left\lvert\eta\right\rvert\right).
\]
This proves continuity at $a=0$, and since
$2a\left\lvert\eta\right\rvert\le a^2+\left\lvert\eta\right\rvert^2$, it also gives
\begin{equation}\label{eq:Igrowth}
 \left\lvert\mathcal I\left(a,\eta\right)\right\rvert
 \le \mathrm{const.}\left(a^2+\left\lvert\eta\right\rvert^2\right).
\end{equation}

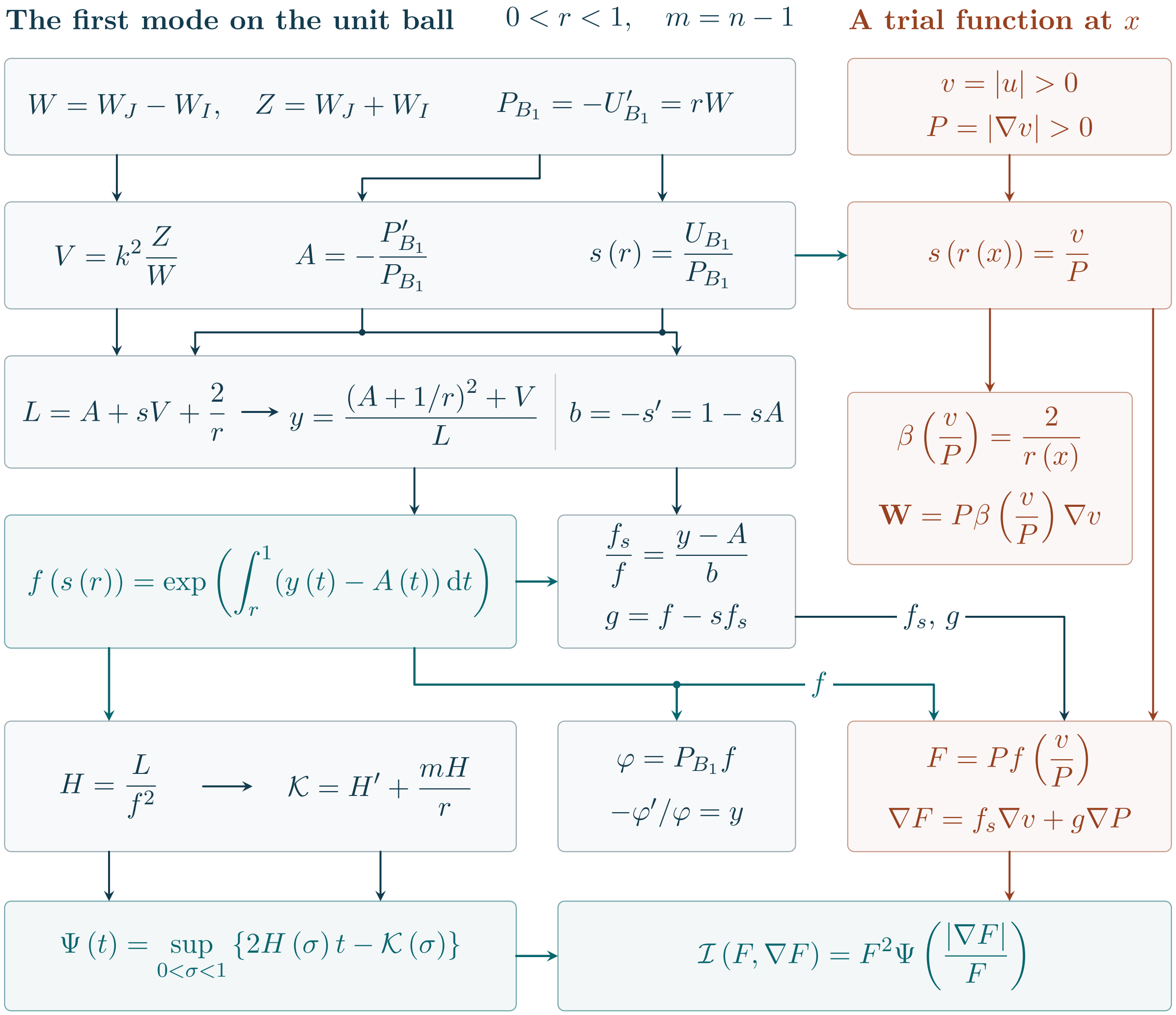
\begin{figure}[!htb]
\centering
\begin{tikzpicture}[scheme,x=1pt,y=-1pt,
 ballbox/.style={draw=ink!45,fill=ink!3,rounded corners=2.5pt},
 mapbox/.style={draw=sea!60,fill=sea!5,rounded corners=2.5pt},
 testbox/.style={draw=clay!55,fill=clay!4,rounded corners=2.5pt},
 ballarrow/.style={->,line width=.75pt,draw=ink},
 maparrow/.style={->,line width=.85pt,draw=sea},
 testarrow/.style={->,line width=.75pt,draw=clay}]
\node[ink,anchor=west,inner sep=0pt,font=\small\bfseries] at (0,7)
 {The first mode on the unit ball};
\node[ink,anchor=east,inner sep=0pt] at (303,7)
 {$0<r<1,\quad m=n-1$};
\node[clay,anchor=west,inner sep=0pt,font=\small\bfseries] at (323,7)
 {A trial function at $x$};

\draw[ballbox] (0,22) rectangle (303,59);
\node[ink] at (86,40.5) {$W=W_J-W_I,\quad Z=W_J+W_I$};
\node[ink] at (234,40.5) {$P_{B_1}=-U_{B_1}'=rW$};
\draw[ballbox] (0,77) rectangle (303,118);
\node[ink] at (43,97.5) {$\displaystyle V=k^2\frac ZW$};
\node[ink] at (137,97.5) {$\displaystyle A=-\frac{P_{B_1}'}{P_{B_1}}$};
\node[ink] at (252,97.5)
 {$\displaystyle s\left(r\right)=\frac{U_{B_1}}{P_{B_1}}$};
\draw[ballarrow] (43,59) -- (43,77);
\draw[ballarrow] (205,59) -- (205,68) -- (137,68) -- (137,77);
\draw[ballarrow] (252,59) -- (252,77);

\draw[ballbox] (0,136) rectangle (303,179);
\node[ink] at (46,157.5) {$\displaystyle L=A+sV+\frac2r$};
\draw[ballarrow] (91,157.5) -- (105,157.5);
\node[ink] at (157,157.5)
 {$\displaystyle y=\frac{\left(A+1/r\right)^2+V}{L}$};
\draw[ink!30] (211,143) -- (211,172);
\node[ink] at (257.5,157.5) {$b=-s'=1-sA$};
\draw[ballarrow] (43,118) -- (43,136);
\draw[ballarrow] (137,118) -- (137,127) -- (73,127) -- (73,136);
\draw[ballarrow] (252,118) -- (252,127) -- (257.5,127) -- (257.5,136);
\draw[ink,line width=.75pt] (137,127) -- (252,127);
\fill[ink] (137,127) circle (1.25pt);
\fill[ink] (252,127) circle (1.25pt);

\draw[mapbox] (0,197) rectangle (196,248);
\node[sea] at (98,222.5)
 {$\displaystyle f\left(s\left(r\right)\right)=
 \exp\left(\int_r^1\!\left(y\left(t\right)-A\left(t\right)\right)\dd t\right)$};
\draw[ballbox] (212,197) rectangle (303,248);
\node[ink] at (257.5,212.5) {$\displaystyle\frac{f_s}f=\frac{y-A}b$};
\node[ink] at (257.5,236) {$g=f-sf_s$};
\draw[ballarrow] (157,179) -- (157,197);
\draw[ballarrow] (257.5,179) -- (257.5,197);
\draw[maparrow] (196,222.5) -- (212,222.5);

\draw[ballbox] (0,276) rectangle (196,326);
\node[ink] at (40,301) {$\displaystyle H=\frac L{f^2}$};
\draw[ballarrow] (76,301) -- (95,301);
\node[ink] at (144,301) {$\displaystyle\mathcal K=H'+\frac{mH}r$};
\draw[ballbox] (212,276) rectangle (303,326);
\node[ink] at (257.5,291) {$\varphi=P_{B_1}f$};
\node[ink] at (257.5,311) {$-\varphi'/\varphi=y$};
\draw[maparrow] (40,248) -- (40,276);
\draw[maparrow] (157,248) -- (157,262) -- (257.5,262) -- (257.5,276);
\fill[sea] (257.5,262) circle (1.45pt);

\draw[testbox] (323,22) rectangle (447,59);
\node[clay] at (385,32) {$v=\left\lvert u\right\rvert>0$};
\node[clay] at (385,49) {$P=\left\lvert\nabla v\right\rvert>0$};
\draw[testbox] (323,77) rectangle (447,118);
\node[clay] at (385,97.5)
 {$\displaystyle s\left(r\left(x\right)\right)=\frac vP$};
\draw[testarrow] (385,59) -- (385,77);
\draw[maparrow] (303,97.5) -- (323,97.5);
\draw[testbox] (323,150) rectangle (432,216);
\node[clay] at (377.5,168)
 {$\displaystyle\beta\left(\frac vP\right)=\frac2{r\left(x\right)}$};
\node[clay] at (377.5,198)
 {$\displaystyle\mathbf W=P\beta\left(\frac vP\right)\nabla v$};
\draw[testarrow] (377.5,118) -- (377.5,150);
\draw[testbox] (323,276) rectangle (447,326);
\node[clay] at (385,291) {$\displaystyle F=P f\left(\frac vP\right)$};
\node[clay] at (385,314) {$\nabla F=f_s\nabla v+g\nabla P$};
\draw[testarrow] (440,118) -- (440,276);
\draw[ballarrow] (303,236) -- (406,236) -- (406,276);
\node[ink,fill=white,inner sep=2pt] at (355,236) {$f_s,\,g$};
\draw[maparrow] (257.5,262) -- (356,262) -- (356,276);
\node[sea,fill=white,inner sep=2pt] at (312,262) {$f$};

\draw[mapbox] (0,345) rectangle (196,387);
\node[sea] at (98,366)
 {$\displaystyle\Psi\left(t\right)=\sup_{0<\sigma<1}
 \left\{2H\left(\sigma\right)t-\mathcal K\left(\sigma\right)\right\}$};
\draw[ballarrow] (40,326) -- (40,345);
\draw[ballarrow] (144,326) -- (144,345);
\draw[mapbox] (212,345) rectangle (447,387);
\node[sea] at (329.5,366)
 {$\displaystyle\mathcal I\left(F,\nabla F\right)
 =F^2\Psi\left(\frac{\left\lvert\nabla F\right\rvert}{F}\right)$};
\draw[maparrow] (196,366) -- (212,366);
\draw[testarrow] (385,326) -- (385,345);
\end{tikzpicture}
\caption{Construction of $\mathcal I\left(F,\nabla F\right)$ for $v,P>0$.
The variable of $f$, $f_s$, and $g$ is $s\left(r\right)$ on the left and $v/P$ on the right.
The radial function $W$ determines $P_{B_1}$. The vector field $\mathbf W$ provides the divergence term in \eqref{eq:alternative-square}.}
\label{fig:construction}
\end{figure}

Figure~\ref{fig:construction} shows how $U_{B_1}$ simultaneously determines $f$ and $\Psi$.
For $v=U_{B_1}$ and $0<\left\lvert x\right\rvert<1$,
\eqref{eq:match} gives $r=\left\lvert x\right\rvert$, and hence $F=\varphi$.

On the unit ball, the choice of $H$ and $\mathcal K$ makes the integral of $\mathcal I$ equal to zero.
Indeed, it follows from \eqref{eq:phiprime} that
$\left\lvert\nabla\varphi\right\rvert/\varphi=y$. Using \eqref{eq:psivalue}
and \eqref{eq:K}, we obtain
\begin{align*}
 r^m\mathcal I\left(\varphi,\nabla\varphi\right)
 &=r^m\varphi^2\left(2yH-\mathcal K\right)\\
 &=-2r^mH\varphi\varphi'-\left(r^mH\right)'\varphi^2
 =-\left(r^mH\varphi^2\right)'.
\end{align*}
From \eqref{eq:phi} and \eqref{eq:HK},
$H\varphi^2=LP_{B_1}^2$. At the center, $P_{B_1}=O\left(r\right)$ and $L=O\left(1/r\right)$ by
\eqref{eq:Pball} and \eqref{eq:Lcenter}.
At the boundary, $P_{B_1}=O\left(1-r\right)$ and $L=O\left(1/\left(1-r\right)\right)$ by
\eqref{eq:Pboundary} and \eqref{eq:Lboundary}.
Thus the boundary terms at both ends are zero, and the integral in polar coordinates gives
\[
 \int_{B_1}\mathcal I\left(\varphi,\nabla\varphi\right)\dd x
 =-n\omega_n\left[r^mH\varphi^2\right]_{r=0}^{r=1}=0.
\]

\subsection{The lower bound by level sets}

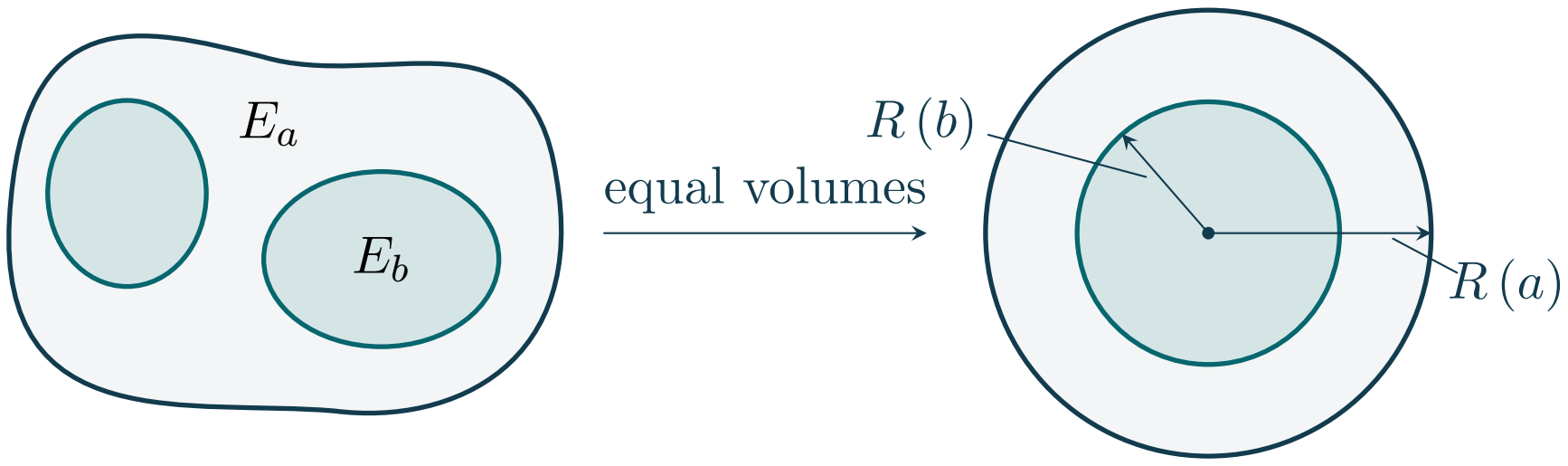
\begin{figure}[!htb]
\centering
\begin{tikzpicture}[scheme,x=1cm,y=1cm]
 \begin{scope}[shift={(0,0)}]
  \draw[maincurve,fill=ink!5] (-2,.1)
    .. controls (-1.91,1.73) and (-1.04,1.51) .. (-.15,1.29)
    .. controls (.72,1.03) and (1.81,1.7) .. (2,.41)
    .. controls (2.24,-.95) and (1.25,-1.41) .. (.38,-1.3)
    .. controls (-.67,-1.21) and (-2.09,-1.52) .. (-2,.1);
  \draw[accent,fill=sea!17] (-1.14,.29) ellipse (.58 and .68);
  \draw[accent,fill=sea!17] (.72,-.19) ellipse (.86 and .64);
  \node at (.72,-.19) {$E_b$};
  \node at (-.1,.8) {$E_a$};
 \end{scope}
 \draw[ink,->] (2.35,0)--(4.71,0)
   node[midway,above] {equal volumes};
 \begin{scope}[shift={(6.77,0)}]
  \draw[maincurve,fill=ink!5] (0,0) circle (1.63);
  \draw[accent,fill=sea!17] (0,0) circle (.96);
  \fill[ink] (0,0) circle (1.3pt);
  \draw[ink,->] (0,0)--(1.63,0);
  \draw[ink,->] (0,0)--(-.63,.724);
  \node[ink] at (2.18,-.38) {$R\left(a\right)$};
  \draw[ink,thin] (1.82,-.29)--(1.35,-.04);
  \node[ink] at (-2.1,.8) {$R\left(b\right)$};
  \draw[ink,thin] (-1.61,.719)--(-.456,.411);
 \end{scope}
\end{tikzpicture}
\caption{The levels $0<a<b$ select nested sets $E_b\subset E_a$.
Each ball on the right has the same volume as the corresponding set. Even if a level has several components,
the perimeter comparison is still made over the entire level. The drawing is schematic.}
\label{fig:rank}
\end{figure}

We use the equal-volume comparison of Bucur and Daners \cite[Section~5, before Lemma~5.1]{BD}.
Choose a finite nonnegative measurable representative of $F\in H^1_0\left(\Om\right)$,
$F\ge0$ almost everywhere, and extend it by zero to $\R^n$. In this subsection,
$t$ denotes a level of $F$. For $t\ge0$, let
$E_t=\left\{x\in\R^n:F\left(x\right)>t\right\}$. The radius $R\left(t\right)$ of the equal-volume ball is given by the following equation
\begin{equation}\label{eq:radius}
 \omega_n R\left(t\right)^n=\left\lvert E_t\right\rvert
 \qquad\left(t\ge0\right).
\end{equation}
For $F=\varphi$ on $B_1$, the strict decrease of $\varphi$ gives
$E_{\varphi\left(r\right)}=B_r$ and $R\left(\varphi\left(r\right)\right)=r$.
Thus, for general $F$, the value $R\left(F\left(x\right)\right)$ plays the
role of the radial variable at $x$.
Let $\per\left(E\right)$ denote the perimeter of $E$, that is, the total variation of the gradient of its indicator function.
For smooth sets, this is the surface measure of the boundary. Figure~\ref{fig:rank} illustrates this comparison.

By \eqref{eq:yboundary} and \eqref{eq:Hgap}, $H$ tends to $+\infty$
as $r\uparrow1$. Therefore, first choose $\rho>0$ such that
$\rho R\left(0\right)<1$. By \eqref{eq:Hinverse} and \eqref{eq:centre},
$H$ and $\mathcal K$ are bounded on $\left[0,\rho R\left(0\right)\right]$.
On $\left\{F>0\right\}$,
we use the lower bound in \eqref{eq:newtangents} at radius $\rho R\left(F\right)$ with the variable $\left\lvert\nabla F\right\rvert/\left(\rho F\right)$.
The bound at radius zero follows from continuity.
Multiplying by $F^2$ and using \eqref{eq:integrand}, we obtain
\begin{equation}\label{eq:pointlower}
 \mathcal I\left(F,\nabla F/\rho\right)
 \ge \frac2\rho FH\left(\rho R\left(F\right)\right)\left\lvert\nabla F\right\rvert
       -F^2\mathcal K\left(\rho R\left(F\right)\right).
\end{equation}
For each fixed real number $c$, write
$F-c=\max\left\{F-c,0\right\}-\max\left\{c-F,0\right\}$.
Applying the positive part formula \cite[Corollary~2.1.8]{Ziemer} locally to these two terms, we have
\[
 \nabla F=\mathbf 1_{\left\{F>c\right\}}\nabla F
          +\mathbf 1_{\left\{F<c\right\}}\nabla F
 \quad\text{almost everywhere},
\]
where $\mathbf 1_E$ denotes the indicator function of $E$. Hence,
$\nabla F=0$ almost everywhere on each fixed level set.
So both sides of \eqref{eq:pointlower} vanish almost everywhere on $\left\{F=0\right\}$.

The zero extension and its gradient are zero almost everywhere outside $\Om$. By Cauchy--Schwarz inequality, one has
\[
 \int_{\R^n}\left(F+\left\lvert\nabla F\right\rvert\right)\dd x
 \le \left\lvert\Om\right\rvert^{1/2}
 \left(\norm{F}_{L^2\left(\Om\right)}+
       \norm{\nabla F}_{L^2\left(\Om\right)}\right)<+\infty.
\]
For $0\le a<b$, apply the
coarea formula \cite[Theorem~3.40, (3.32)]{AFP} to the truncation
$\min\left\{\max\left\{F-a,0\right\},b-a\right\}$.
Its gradient equals $\nabla F$ on $\left\{a<F<b\right\}$
and vanishes almost everywhere elsewhere. Its superlevel set at height
$z\in\left(0,b-a\right)$ is $E_{a+z}$. Hence
\[
 \int_{\left\{a<F<b\right\}}\left\lvert\nabla F\right\rvert\dd x
 =\int_0^{b-a}\per\left(E_{a+z}\right)\dd z
 =\int_a^b\per\left(E_t\right)\dd t.
\]
Thus the image of the measure $\left\lvert\nabla F\right\rvert\dd x$ under $F$ coincides with the measure $\per\left(E_t\right)\dd t$ on the intervals, and hence coincides on all Borel subsets of $\left(0,+\infty\right)$.
Integrating $tH\left(\rho R\left(t\right)\right)$ with respect to these measures yields
\begin{equation}\label{eq:coarea}
 \int_\Om FH\left(\rho R\left(F\right)\right)\left\lvert\nabla F\right\rvert\dd x
 =\int_0^{+\infty} tH\left(\rho R\left(t\right)\right)\per\left(E_t\right)\dd t.
\end{equation}

The second term on the right-hand side of \eqref{eq:pointlower} has a minus sign. Therefore, we need an upper bound for the integral of
$F^2\mathcal K\left(\rho R\left(F\right)\right)$.
First, estimate the integral of $\mathcal K\left(\rho R\left(F\right)\right)$ over a superlevel set $E_t$, and then integrate over $t$ with weight $2t$.

\indent\emph{Comparison on one level.}
Fix $t\ge0$ and $R\left(t\right)>0$. For a radius
$0<\sigma<R\left(t\right)$, we claim that
\begin{equation}\label{eq:plateau}
 \left\lvert\left\{x\in E_t:R\left(F\left(x\right)\right)>\sigma\right\}\right\rvert
 \le\left\lvert E_t\right\rvert-\omega_n\sigma^n.
\end{equation}
Indeed, $E_b\subseteq E_t$ for $b>t$, and $E_b$ increases to
$E_t$ as $b\downarrow t$. Hence, $R$ is nonincreasing and right continuous by \eqref{eq:radius}. Moreover,
\[
 \omega_n b^2R\left(b\right)^n=b^2\left\lvert E_b\right\rvert
 \le\int_{E_b} F^2\dd x\le\int_\Om F^2\dd x,
\]
so $R\left(b\right)\to0$ as $b\to+\infty$. Put
\[
 c=\inf\left\{b>t:R\left(b\right)\le\sigma\right\}.
\]
From the limit at $+\infty$, the set is nonempty. Right continuity at $t$ and $R(t)>\sigma$ imply $c>t$. Monotonicity gives $R(b)\le\sigma$ when $b>c$, and then right continuity at $c$ yields $R(c)\le\sigma$. On the other hand, $R(b)>\sigma$ when $t<b<c$. As $b\uparrow c$, the set $E_b$ decreases to $\{F\ge c\}$, so
\[
 \left\lvert\left\{F\ge c\right\}\right\rvert
 =\lim_{b\uparrow c}\omega_n R\left(b\right)^n\ge\omega_n\sigma^n.
\]
In particular,
\begin{align*}
 \left\lvert\left\{x\in E_t:R\left(F\left(x\right)\right)>\sigma\right\}\right\rvert
 &=\left\lvert\left\{t<F<c\right\}\right\rvert\\
 &=\left\lvert E_t\right\rvert-\left\lvert\left\{F\ge c\right\}\right\rvert
 \le\left\lvert E_t\right\rvert-\omega_n\sigma^n.
\end{align*}
This proves \eqref{eq:plateau} even if
$\left\lvert\left\{F=c\right\}\right\rvert>0$.

To illustrate how the right-hand side of \eqref{eq:plateau} contributes to the estimate, first integrate it against
$\rho\mathcal K'\left(\rho\sigma\right)\dd\sigma$. At the upper endpoint,
$\left\lvert E_t\right\rvert-\omega_n R\left(t\right)^n=0$ by \eqref{eq:radius}.
Thus, integrating by parts gives
\begin{align*}
 &\int_0^{R\left(t\right)}\rho\mathcal K'\left(\rho\sigma\right)
       \left(\left\lvert E_t\right\rvert-\omega_n\sigma^n\right)\dd\sigma\\
 &\quad=-\mathcal K\left(0\right)\left\lvert E_t\right\rvert
  +n\omega_n\int_0^{R\left(t\right)}\mathcal K\left(\rho\sigma\right)
                \sigma^{n-1}\dd\sigma.
\end{align*}
Taking $m=n-1$, the radial divergence formula \eqref{eq:K} gives
\begin{align*}
 \frac{\dd}{\dd\sigma}\left[\sigma^m H\left(\rho\sigma\right)\right]
 &=m\sigma^{m-1}H\left(\rho\sigma\right)
   +\rho\sigma^m H'\left(\rho\sigma\right)\\
 &=\rho\sigma^m\mathcal K\left(\rho\sigma\right).
\end{align*}
From \eqref{eq:Hinverse}, $H\left(0\right)=0$, and thus the last integral is
\[
 \int_0^{R\left(t\right)}\mathcal K\left(\rho\sigma\right)\sigma^{n-1}\dd\sigma
 =\frac1\rho\left[\sigma^m H\left(\rho\sigma\right)\right]_0^{R\left(t\right)}
 =\frac{R\left(t\right)^m}{\rho}H\left(\rho R\left(t\right)\right).
\]

Now we apply this calculation on $E_t$. From \eqref{eq:newcompat} and
\eqref{eq:Hincreasing}, we have
$\mathcal K'=2yH'>0$ on $\left(0,1\right)$. For $x\in E_t$,
$0\le R\left(F\left(x\right)\right)\le R\left(t\right)$. Using
\[
 \mathcal K\left(\rho R\left(F\right)\right)
 =\mathcal K\left(0\right)
    +\int_0^{R\left(F\right)}\rho\mathcal K'\left(\rho\sigma\right)\dd\sigma
\]
and interchanging the integrals, we obtain by \eqref{eq:plateau}
\begin{equation}\label{eq:layerbound}
\begin{aligned}
 &\int_{E_t}\mathcal K\left(\rho R\left(F\right)\right)\dd x\\
 &\quad=\mathcal K\left(0\right)\left\lvert E_t\right\rvert
    +\int_0^{R\left(t\right)}\rho\mathcal K'\left(\rho\sigma\right)
     \left\lvert\left\{x\in E_t:R\left(F\left(x\right)\right)>\sigma\right\}\right\rvert\dd\sigma\\
 &\quad\le\mathcal K\left(0\right)\left\lvert E_t\right\rvert
    +\int_0^{R\left(t\right)}\rho\mathcal K'\left(\rho\sigma\right)
      \left(\left\lvert E_t\right\rvert-\omega_n\sigma^n\right)\dd\sigma\\
 &\quad=\frac{n\omega_n}{\rho}R\left(t\right)^{n-1}
                       H\left(\rho R\left(t\right)\right).
\end{aligned}
\end{equation}
The constant term is canceled by the integration by parts above. When $R(t)=0$,
the set $E_t$ has measure zero, and \eqref{eq:layerbound} holds with equality.

\indent\emph{Integration over all levels.}
From \eqref{eq:centre} and monotonicity, $\mathcal K$ is positive.
Writing $F^2=\int_0^F2t\dd t$, applying Tonelli's theorem and then using
\eqref{eq:layerbound}, we obtain
\begin{equation}\label{eq:layers}
\begin{aligned}
 \int_\Om F^2\mathcal K\left(\rho R\left(F\right)\right)\dd x
 &=2\int_0^{+\infty}t\int_{E_t}\mathcal K\left(\rho R\left(F\right)\right)
                      \dd x\dd t\\
 &\le\frac{2n\omega_n}{\rho}
   \int_0^{+\infty}tR\left(t\right)^{n-1}H\left(\rho R\left(t\right)\right)\dd t.
\end{aligned}
\end{equation}
The last integral is finite. Indeed, the isoperimetric inequality
\cite[Theorem~14.1]{Maggi} gives
$n\omega_n R\left(t\right)^{n-1}\le\per\left(E_t\right)$ for almost
every $t$.
Since $H$ is bounded on $[0,\rho R(0)]$ and, by the Cauchy--Schwarz inequality, the integral obtained from \eqref{eq:coarea} is finite.
Integrating \eqref{eq:pointlower} and substituting \eqref{eq:coarea} and \eqref{eq:layers}, we obtain
\begin{equation}\label{eq:lower}
 \int_\Om\mathcal I\left(F,\nabla F/\rho\right)\dd x
 \ge\frac2\rho\int_0^{+\infty} tH\left(\rho R\left(t\right)\right)
     \left[\per\left(E_t\right)-n\omega_n R\left(t\right)^{n-1}\right]\dd t\ge0.
\end{equation}
The last inequality is precisely the perimeter comparison above. Since $E_0\subseteq\Om$ except for a set of measure zero, \eqref{eq:radius} gives
$\omega_n R\left(0\right)^n\le\left\lvert\Om\right\rvert=\omega_n$.
Thus every $1/2<\rho<1$ is admissible. From \eqref{eq:Igrowth},
the absolute value of the integrand on the left is bounded by a constant multiple of
$F^2+4\left\lvert\nabla F\right\rvert^2$, independent of $\rho$. By the dominated convergence theorem,
letting $\rho\uparrow1$, we obtain
\begin{equation}\label{eq:nonnegative}
 \int_\Om\mathcal I\left(F,\nabla F\right)\dd x\ge0
 \qquad\text{for every nonnegative } F\in H^1_0\left(\Om\right).
\end{equation}

\subsection{The upper bound and the nodal set}

Let $u\in C_c^\infty\left(\Om\right)$ be a real-valued function and take
$v=\left\lvert u\right\rvert$ and $P=\left\lvert\nabla u\right\rvert$.
Using $f$ in \eqref{eq:f} and $c_f$ in \eqref{eq:cf}, define
\begin{equation}\label{eq:transform}
 F\left(x\right)=
 \begin{cases}
 P\left(x\right)f\left(v\left(x\right)/P\left(x\right)\right),&
                              P\left(x\right)>0,\\
 c_f v\left(x\right),& P\left(x\right)=0.
 \end{cases}
\end{equation}
For $v,P>0$, the partial derivatives in \eqref{eq:partialv} and \eqref{eq:partialP} are uniformly bounded by \eqref{eq:partials}. Therefore the segment argument in \cite[p.~23, proof of Lemma~4.1]{DSZ} applies to the current $f$,
yielding for $v_i,P_i>0$
\begin{equation}\label{eq:Lipschitz}
 \left\lvert P_1f\left(v_1/P_1\right)-P_2f\left(v_2/P_2\right)\right\rvert
 \le\mathrm{const.}\left(\left\lvert v_1-v_2\right\rvert+
                         \left\lvert P_1-P_2\right\rvert\right).
\end{equation}
The Lipschitz extension to the closed quadrant takes the value $P$ at $v=0$ by \eqref{eq:fzero}.
For fixed $v>0$, \eqref{eq:finfty} gives
\[
 P f\left(v/P\right)=v\frac{f\left(v/P\right)}{v/P}\longrightarrow c_fv
 \qquad\text{as }P\downarrow0.
\]
The two boundary values coincide at the origin. Hence \eqref{eq:transform} is the composition of this Lipschitz extension with $x\mapsto\left(\left\lvert u\right\rvert,\left\lvert\nabla u\right\rvert\right)$. In particular, $F$ is nonnegative, Lipschitz, and compactly supported in $\Om$. Therefore, $F\in H^1\left(\Om\right)$ by \cite[Theorem~2.1.4]{Ziemer}, and compact support implies $F\in H^1_0\left(\Om\right)$ by \cite[Lemma~9.5]{Brezis}.

On $\left\{u\ne0\right\}$, the function $v$ is smooth and
$\left\lvert\nabla v\right\rvert=P$. At each point $x$ in this set satisfying $P(x)>0$, we now use the radius $r$ of \eqref{eq:match}.
The radius $R$ in \eqref{eq:radius} is determined by the volume of the superlevel set.
Here, $r$ is determined by $v$ and $\nabla v$ at a single point. By \eqref{eq:phi} and \eqref{eq:transform},
\[
 F\left(x\right)=\frac{P\left(x\right)}{P_{B_1}\left(r\right)}
                   \varphi\left(r\right)>0.
\]
For $v=U_{B_1}$ on $B_1$, this radius is $\left\lvert x\right\rvert$ and $T=0$.
For a general $v$, we need the term $\left\lvert T\right\rvert^2$ in
Lemma~\ref{lem:hessian} to bound the error in the tangent approximation.
This is why the exponential appears in \eqref{eq:f}. Its logarithmic derivative
\eqref{eq:logf}, together with $s'=-b$, gives
$bf_s=\left(y-A\right)f$. Thus, the component along $\mathbf e$ coming from the matching ball mode is exactly
\[
 P\left(f_s+Ag\right)=P\left(Af+bf_s\right)=yF.
\]
Thus the difference $\nabla F-yF\mathbf e$ equals $gT\mathbf e$ from \eqref{eq:Tgradient}. In particular, the factor $g^2$ in its squared norm cancels the denominator in the quadratic estimate.

In the upper bound in \eqref{eq:newtangents}, take
$t=\left\lvert\nabla F\right\rvert/F$ and multiply by $F^2$.
Since, $0<g^2<y/H$ by \eqref{eq:weights} and Lemma~\ref{lem:bothweights}, the projection estimate \eqref{eq:projection} applies, yielding
\begin{align*}
 \mathcal I\left(F,\nabla F\right)
 &\le 2HF\left\lvert\nabla F\right\rvert-\mathcal K F^2
   +\frac{\left(\left\lvert\nabla F\right\rvert-yF\right)^2}{g^2}\\
 &\le 2HF\mathbf e\cdot\nabla F-\mathcal K F^2+\left\lvert T\right\rvert^2.
\end{align*}
Substituting into \eqref{eq:alternative-square} for the vector field $\mathbf W$ in \eqref{eq:Wfield}, we obtain
\begin{equation}\label{eq:linear}
 \mathcal I\left(F,\nabla F\right)
 \le\left\lvert D^2v\right\rvert^2-\Lam v^2+\operatorname{div}\mathbf W.
\end{equation}

To integrate \eqref{eq:linear}, we treat the critical set and the zero set separately.
Choose $\epsilon>0$ such that both $\epsilon$ and $-\epsilon$ are regular values of $u$,
that is, $\nabla u\neq 0$ at every point where $\left\lvert u\right\rvert=\epsilon$.
Sard's theorem \cite{Sard} provides a set of critical values of measure zero.
The union of this set with its reflection across $0$ is still a set of measure zero, so we can choose such $\epsilon$ along a sequence decreasing to $0$.
On $\left\{v>\epsilon\right\}$, the function $v$ is smooth and the closure of this set is compact in $\Om$.
It remains to justify \eqref{eq:linear} on the critical set and the boundary integral on $\left\{v=\epsilon\right\}$.

\indent\emph{Critical points.}
The critical set in the integral comparison of
\cite[p.~26, proof of Theorem~1.1, Step~1]{DSZ} is treated by a local argument. Here, we can compute the difference in \eqref{eq:linear} at each critical point with $v>0$. First, we show that $F$ and $\mathbf W$ can be smoothly extended across these points. For $v>0$ and $P>0$, \eqref{eq:match}, \eqref{eq:phi}, and \eqref{eq:betainfty} give
\[
 \frac Pv=\frac{P_{B_1}\left(r\right)}{U_{B_1}\left(r\right)},\qquad
 F=v\frac{\varphi\left(r\right)}{U_{B_1}\left(r\right)},\qquad
 \mathbf W=2v\frac{W\left(r\right)}{U_{B_1}\left(r\right)}\nabla v.
\]
At $r=0$, the first quotient on the right is an odd analytic function, with positive derivative $P_{B_1}'\left(0\right)/U_{B_1}\left(0\right)$.
By uniqueness, its local analytic inverse is an odd function. $\varphi/U_{B_1}$ and $W/U_{B_1}$ are both even and analytic functions there. Composing them with this inverse yields a convergent power series in $\left(P/v\right)^2=\left\lvert\nabla v\right\rvert^2/v^2$, which is smooth on $\left\{v>0\right\}$. The constant terms are $c_f$ and
$P_{B_1}'\left(0\right)/U_{B_1}\left(0\right)$.
In particular, $\mathbf W$ is smooth on a neighborhood of $\left\{v\ge\epsilon\right\}$.

At points where $v>0$ and $P=0$,
the gradient of $\left\lvert\nabla v\right\rvert^2/v^2$ is zero by the product rule. Therefore
$F=c_fv$, $\nabla F=0$, $\mathbf W=0$, and
\[
 \operatorname{div}\mathbf W
 =2\frac{P_{B_1}'\left(0\right)}{U_{B_1}\left(0\right)}\,v\Delta v.
\]
Using \eqref{eq:integrand}, \eqref{eq:psizero} and \eqref{eq:centre}, and recalling that $\Delta v$ is the trace of $D^2v$, we obtain
\begin{align*}
 &\left\lvert D^2v\right\rvert^2-\Lam v^2+\operatorname{div}\mathbf W
      -\mathcal I\left(F,\nabla F\right)\\
 &\quad=\left\lvert D^2v\right\rvert^2
   +2\frac{P_{B_1}'\left(0\right)}{U_{B_1}\left(0\right)}v\Delta v
   +\left(c_f^2\mathcal K\left(0\right)-\Lam\right)v^2\\
 &\quad=\left\lvert D^2v+
      \frac{P_{B_1}'\left(0\right)}{U_{B_1}\left(0\right)}
        v\,\mathrm{Id}\right\rvert^2\ge0.
\end{align*}
The matrix in the last line is the Hessian of $v$ at the given point minus the Hessian of the ball mode centered at the center, scaled to have the value $v$, because
$D^2 U_{B_1}\left(0\right)=-P_{B_1}'\left(0\right)\mathrm{Id}$.
This proves \eqref{eq:linear} on the entire set $\{v>\epsilon\}$, and yields the claimed positive difference when $v=1$ on some open set.

\indent\emph{Boundary flux.}
On $\{v=\epsilon\}$, the outward normal is $-\mathbf e$.
From \eqref{eq:Wfield} and \eqref{eq:betadef}, one has
\[
 \mathbf W\cdot\left(-\mathbf e\right)
 =P\beta\left(v/P\right)\nabla v\cdot\left(-\mathbf e\right)
 =-\beta\left(v/P\right)P^2\le0,
\]
with the same sign on both portions $\left\{u=\epsilon\right\}$
and $\left\{u=-\epsilon\right\}$ of the level set
(Figure~\ref{fig:flux}).
On each sign region, $D^2v=\pm D^2u$. Integrating \eqref{eq:linear} and applying the divergence theorem, with $\dd S$ denoting the surface measure, yields
\begin{align*}
 \int_{\left\{v>\epsilon\right\}}\mathcal I\left(F,\nabla F\right)\dd x
 &\le\int_{\left\{v>\epsilon\right\}}
    \left(\left\lvert D^2u\right\rvert^2-\Lam u^2\right)\dd x
    -\int_{\left\{v=\epsilon\right\}}\beta P^2\dd S\\
 &\le\int_{\left\{v>\epsilon\right\}}
    \left(\left\lvert D^2u\right\rvert^2-\Lam u^2\right)\dd x.
\end{align*}
By locality, $\nabla u=0$ almost everywhere on $\left\{u=0\right\}$.
Applying locality to each first-order derivative of $u$ gives $D^2u=0$ almost everywhere there.
By \eqref{eq:transform}, $F=0$ almost everywhere on the same set,
and hence $\nabla F=0$ almost everywhere there. By \eqref{eq:Igrowth} and the smoothness of $u$, the integrands are integrable. Therefore, along the regular levels $\epsilon\downarrow0$, the dominated convergence theorem yields
\begin{equation}\label{eq:smoothupper}
 \int_\Om\mathcal I\left(F,\nabla F\right)\dd x
 \le\int_\Om\left\lvert D^2u\right\rvert^2\dd x-\Lam\int_\Om u^2\dd x.
\end{equation}

We use the standard identity
\cite[Section~2.2.1, (2.10) and (2.12)]{GGS} for derivatives
of order two, also used in \cite[p.~26, proof of Theorem~1.1,
Step~1]{DSZ}.
On an arbitrary open set, first apply this identity on a ball containing the support of a smooth test function with zero extension.
Taking the limit in the $H^2$ norm yields
\begin{equation}\label{eq:hessnorm}
 \int_\Om\left\lvert D^2u\right\rvert^2\dd x
 =\int_\Om\left(\Delta u\right)^2\dd x
 \qquad\text{for }u\in H^2_0\left(\Om\right).
\end{equation}
Combining \eqref{eq:nonnegative}, \eqref{eq:smoothupper} and
\eqref{eq:hessnorm} proves, for
$u\in C_c^\infty\left(\Om\right)$,
\begin{equation}\label{eq:comparison}
 0\le\int_\Om \mathcal I\left(F,\nabla F\right)\dd x
 \le\int_\Om\left(\Delta u\right)^2\dd x-\Lam\int_\Om u^2\dd x.
\end{equation}

\subsection{Approximation and equality}

If one considers only the eigenvalue inequality, one may take the infimum over smooth test functions in \eqref{eq:comparison}.
For the equality case, it is also necessary to minimize the middle integral at the minimizer. We therefore prove
that the comparison passes to the limit with this integral intact.

Let $u\in H^2_0\left(\Om\right)$.
Choose $u_j\in C_c^\infty\left(\Om\right)$
with $\norm{u_j-u}_{H^2\left(\Om\right)}\le 2^{-j}$. Define $F_j$ and $F$
by \eqref{eq:transform} for $u_j$ and $u$, respectively.
The Lipschitz estimate \eqref{eq:Lipschitz} on the closed quadrant and the inverse triangle inequality give
\begin{equation}\label{eq:transformdifference}
 \left\lvert F_j-F\right\rvert
 \le\mathrm{const.}\left(\left\lvert u_j-u\right\rvert+
                   \left\lvert\nabla u_j-\nabla u\right\rvert\right).
\end{equation}
The same reverse triangle inequality shows that the transformation
in \eqref{eq:transform} is Lipschitz in the pair
$\left(u_j,\nabla u_j\right)$, with a constant independent of $j$.
Thus, the Lipschitz estimate in \cite[Section~4.1, p.~24]{DSZ} gives
\begin{equation}\label{eq:gradientmajorant}
 \left\lvert\nabla F_j\right\rvert
 \le\mathrm{const.}\left(\left\lvert\nabla u_j\right\rvert+
                         \left\lvert D^2u_j\right\rvert\right)
 \qquad\text{almost everywhere}.
\end{equation}
For each derivative $\partial^\alpha$ of order at most two (including order zero), the $L^2$ norm of the function
\[
 \left\lvert\partial^\alpha u\right\rvert+
 \sum_{j=1}^{+\infty}\left\lvert\partial^\alpha\left(u_j-u\right)\right\rvert
\]
is at most $\norm{\partial^\alpha u}_{L^2\left(\Om\right)}+\sum_{j=1}^{+\infty}2^{-j}$.
Thus the series is finite almost everywhere. Since its summands tend to zero, we have
$\partial^\alpha u_j\to\partial^\alpha u$ almost everywhere.
By \eqref{eq:transformdifference} and \eqref{eq:gradientmajorant},
$\left\lvert F_j\right\rvert+\left\lvert\nabla F_j\right\rvert$ has a common $L^2$
majorant, using also $\left\lvert F\right\rvert\le
\mathrm{const.}\left(\left\lvert u\right\rvert+\left\lvert\nabla u\right\rvert\right)$
from \eqref{eq:Lipschitz} at the origin.

At almost every point with $u\ne0$ and $\nabla u\ne0$, both
$u_j$ and $\nabla u_j$ are nonzero for all large $j$. By the chain rule
\eqref{eq:chainF} and the gradient formula \eqref{eq:gradP}, we have
\[
 \nabla F_j
 =f_s\left(\frac{\left\lvert u_j\right\rvert}{\left\lvert\nabla u_j\right\rvert}\right)
          \frac{u_j}{\left\lvert u_j\right\rvert}\nabla u_j
 +g\left(\frac{\left\lvert u_j\right\rvert}{\left\lvert\nabla u_j\right\rvert}\right)
          \frac{D^2u_j\nabla u_j}{\left\lvert\nabla u_j\right\rvert}.
\]
Here $\left\lvert u_j\right\rvert/\left\lvert\nabla u_j\right\rvert$ tends to
$\left\lvert u\right\rvert/\left\lvert\nabla u\right\rvert\in\left(0,+\infty\right)$, where $f_s$ and $g$ are continuous. By almost everywhere convergence up to order two, the other factors converge. On the complementary set, applying the level set property first to $u$ and then to its first derivatives \cite[Corollary~2.1.8]{Ziemer} yields $\nabla u=0$ and $D^2u=0$ almost everywhere.
Thus, \eqref{eq:gradientmajorant} implies that $\nabla F_j\to0$ almost everywhere on this set. By the dominated convergence theorem, $F_j\to F$ in $L^2$, and $\nabla F_j$ converges in $L^2$. Since $H^1_0\left(\Om\right)$ is complete, $F\in H^1_0\left(\Om\right)$, and the limit of the gradients is $\nabla F$. From \eqref{eq:Igrowth}, the same majorant, squared,
bounds the integrands up to a constant by \eqref{eq:Igrowth}. Hence, the continuity of $\mathcal I$ and the dominated convergence theorem yield
\[
 \int_\Om\mathcal I\left(F_j,\nabla F_j\right)\dd x
 \longrightarrow\int_\Om\mathcal I\left(F,\nabla F\right)\dd x.
\]
Thus \eqref{eq:comparison} holds for $u\in H^2_0\left(\Om\right)$,
because its right-hand side converges by $H^2$ convergence. For $u\ne0$, dividing by
$\int_\Om u^2\dd x$ and taking the infimum yields
$\lambda_{\cl}\left(\Om\right)\ge\Lam$ when
$\left\lvert\Om\right\rvert=\omega_n$.

For $R>0$, the scaling map sends $C_c^\infty\left(\Om\right)$ to $C_c^\infty\left(R\Om\right)$, and extends by density to an isomorphism of the space with the clamped conditions. The Laplacian of the function $x\mapsto u\left(x/R\right)$ is
$R^{-2}\left(\Delta u\right)\left(x/R\right)$. The change
of variables $x=Rz$ multiplies the numerator and denominator of
the quotient by $R^{n-4}$ and $R^n$, respectively. Therefore
$\lambda_{\cl}\left(R\Om\right)=R^{-4}\lambda_{\cl}\left(\Om\right)$.
For any $0<\left\lvert\Om\right\rvert<+\infty$, take
$R=\left(\omega_n/\left\lvert\Om\right\rvert\right)^{1/n}$.
Then $\left\lvert R\Om\right\rvert=\omega_n$, and
\[
 \lambda_{\cl}\left(\Om\right)=R^4\lambda_{\cl}\left(R\Om\right)
 \ge R^4\Lam=\lambda_{\cl}\left(B_\Om\right).
\]

\indent\emph{Attainment of the minimum.}
Assume equality holds, and normalize again so that $\left\lvert\Om\right\rvert=\omega_n$.
At this stage, it is not yet known that $\Om$ is contained in a ball. To apply the compactness argument in
\cite[pp.~28--29, proof of Proposition~4.3]{DSZ},
we first control the $L^2$ mass outside the large ball. Now let $u_j$ denote a minimizing sequence with
$\norm{u_j}_{L^2\left(\Om\right)}=1$. Integrating by parts and using Cauchy--Schwarz inequality give
\[
 \int_\Om\left\lvert\nabla u_j\right\rvert^2\dd x
 =-\int_\Om u_j\Delta u_j\dd x\le\norm{\Delta u_j}_{L^2\left(\Om\right)}.
\]
Together with \eqref{eq:hessnorm}, this bounds the zero extension in $H^2\left(\R^n\right)$.
For $n\ge2$, the embedding of $H^1\left(\R^n\right)$ into $L^{2+2/n}\left(\R^n\right)$ is continuous
\cite[Corollaries~9.10 and~9.11]{Brezis}. Applying  H\"older's inequality to $\left\lvert u_j\right\rvert^2$ and $1$ with conjugate exponents $\left(n+1\right)/n$ and $n+1$, we obtain for each $R>0$
\[
 \int_{\Om\setminus B_R}\left\lvert u_j\right\rvert^2\dd x
 \le \left\lvert\Om\setminus B_R\right\rvert^{1/\left(n+1\right)}
 \norm{u_j}_{L^{2+2/n}\left(\R^n\right)}^2.
\]
The Sobolev bound are uniform in $j$. Since $\Om$ has finite measure and
$\Om\setminus B_R$ decreases to the empty set,
$\left\lvert\Om\setminus B_R\right\rvert\to0$ as $R\to+\infty$. Thus the displayed integral tend to zero uniformly as $j$ increases. Choose a weakly convergent subsequence in $H^2\left(\R^n\right)$. Its limit $u$ belongs to the closed linear subspace of $H^2_0(\Om)$ generated by zero extension. By compactness on balls \cite[Theorem~9.16]{Brezis} and a diagonal argument, a further subsequence converges strongly in $L^2$ on each ball. For any $\epsilon>0$, first choose $R$ large so that the $L^2$ norm of each $u_j$ outside $B_R$ is less than $\epsilon$. For all sufficiently large $i,j$ in this subsequence,
\[
 \norm{u_i-u_j}_{L^2\left(\R^n\right)}
 \le\norm{u_i-u_j}_{L^2\left(B_R\right)}+2\epsilon<3\epsilon.
\]
The strong limit in $L^2\left(\R^n\right)$ must coincide with the weak limit $u$.
In particular, $\norm{u}_{L^2\left(\Om\right)}=1$.
By the weak lower semicontinuity and the normalization of $u_j$,
\[
 \lambda_{\cl}\left(\Om\right)
 \le \int_\Om\left(\Delta u\right)^2\dd x
 \le\liminf_{j\to+\infty}\int_\Om\left(\Delta u_j\right)^2\dd x
 =\lambda_{\cl}\left(\Om\right).
\]
Thus $u$ attains its infimum.

\indent\emph{Equality in the level set comparison.}
For the newly obtained minimizer, $\lambda_{\cl}\left(\Om\right)=\Lam$ and
\eqref{eq:comparison} give
\begin{equation}\label{eq:zerointegral}
 0\le\int_\Om\mathcal I\left(F,\nabla F\right)\dd x
 \le\int_\Om\left(\Delta u\right)^2\dd x-\Lam\int_\Om u^2\dd x=0.
\end{equation}
From the transformation\eqref{eq:transform} and the positivity of $f$ and $c_f$, we obtain $F>0$ almost everywhere on $\left\{u\ne0\right\}$. Hence $F$ is nonzero. If $\left\{F>0,\ \left\lvert\nabla F\right\rvert>0\right\}$ has measure zero, then the local nature on $\{F=0\}$ implies that $\nabla F=0$ almost everywhere in $\Om$. By \eqref{eq:zerointegral}, \eqref{eq:integrand}, and \eqref{eq:psizero}, we have
\[
 0=\int_\Om\mathcal I\left(F,\nabla F\right)\dd x
   =\Psi\left(0\right)\int_\Om F^2\dd x<0.
\]
Thus, both $F$ and $\left\lvert\nabla F\right\rvert$ are strictly positive on a set of positive measure.

By \eqref{eq:radius}, $0<R\left(0\right)\le1$. If $R\left(0\right)<1$,
choose $1<\rho<1/R\left(0\right)$. At almost every point satisfying $F>0$,
\eqref{eq:integrand} and the strict increase of $\Psi$ give
\[
 \mathcal I\left(F,\nabla F/\rho\right)
 =F^2\Psi\left(\frac{\left\lvert\nabla F\right\rvert}{\rho F}\right)
 \le F^2\Psi\left(\frac{\left\lvert\nabla F\right\rvert}{F}\right)
 =\mathcal I\left(F,\nabla F\right),
\]
with strict inequality where $\left\lvert\nabla F\right\rvert>0$.
Both sides vanish almost everywhere on $\left\{F=0\right\}$. Since
$\rho R\left(0\right)<1$, we may apply \eqref{eq:lower}. Integration
and \eqref{eq:zerointegral} would then give
\[
 0\le\int_\Om\mathcal I\left(F,\nabla F/\rho\right)\dd x
 <\int_\Om\mathcal I\left(F,\nabla F\right)\dd x=0.
\]
Therefore,
\begin{equation}\label{eq:fullvolume}
 \left\lvert E_0\right\rvert=\omega_n R\left(0\right)^n=\omega_n=\left\lvert\Om\right\rvert.
\end{equation}

Next we prove that the isoperimetric inequality becomes an equality at almost every positive level set of positive volume.
For $1/2<\rho<1$, monotonicity \eqref{eq:Hincreasing} gives
\[
 \rho^{-1}H\left(\rho R\left(t\right)\right)
 \ge H\left(\rho R\left(t\right)\right)
 \ge H\left(R\left(t\right)/2\right).
\]
The perimeter deficit in \eqref{eq:lower} is nonnegative almost everywhere. Thus
\begin{align*}
 0&\le 2\int_0^{+\infty} tH\left(R\left(t\right)/2\right)
 \left[\per\left(E_t\right)-n\omega_n R\left(t\right)^{n-1}\right]\dd t\\
 &\le\int_\Om\mathcal I\left(F,\nabla F/\rho\right)\dd x
 \longrightarrow\int_\Om\mathcal I\left(F,\nabla F\right)\dd x=0
 \quad\text{as }\rho\uparrow1.
\end{align*}
This limit is obtained by dominated convergence from \eqref{eq:Igrowth} and \eqref{eq:zerointegral}. The nonnegative integrand in the first line is independent of $\rho$, and hence is zero almost everywhere. For $t>0$ satisfying $R(t)>0$, the weight $tH\left(R\left(t\right)/2\right)$ is strictly positive. This implies
\[
 \per\left(E_t\right)=n\omega_n R\left(t\right)^{n-1}
 \quad\text{for almost every }t>0\text{ with }R\left(t\right)>0.
\]

\begin{figure}[!htb]
\centering
\begin{tikzpicture}[scheme,x=1cm,y=1cm]
 \begin{scope}
  \draw[maincurve,fill=ink!5] (0,0) circle (1.96);
  \draw[accent,fill=sea!13] (-.73,0) circle (1.10);
  \draw[ink!65,densely dashed] (-1.96,0)--(1.96,0);
  \draw[ink,very thick] (-.73,0)--(0,0);
  \draw[sea,->] (-.73,0)--(-.73,1.10);
  \draw[ink,->] (0,0)--(1.17,1.57);
  \fill[ink] (-.73,0) circle (1.4pt) node[below] {$x_i$};
  \fill[ink] (0,0) circle (1.4pt) node[below] {$x_j$};
  \node[sea] at (-.52,1.39) {$R\left(t_i\right)$};
  \node[ink] at (1.11,.52) {$R\left(t_j\right)$};
  \node at (0,-2.35) {$t_i>t_j$};
 \end{scope}
 \begin{scope}[shift={(5.04,0)}]
  \draw[maincurve,fill=ink!5] (0,0) circle (1.96);
  \draw[sea,thick,fill=sea!7] (-.19,0) circle (1.70);
  \draw[sea,thick,fill=sea!12] (-.46,0) circle (1.30);
  \draw[sea,thick,fill=sea!18] (-.9,0) circle (.69);
  \draw[ink!65,densely dashed] (-1.55,0)--(.23,0);
  \foreach \a in {-.9,-.46,-.19}{\fill[sea] (\a,0) circle (1.22pt);}
  \fill[ink] (0,0) circle (1.5pt) node[below right,inner sep=3pt] {$x_*$};
  \draw[ink,->] (0,0)--(0,1.96) node[pos=.45,right] {$1$};
  \node[ink] at (1.38,1.69) {$B$};
  \node at (0,-2.35) {$x_j\to x_*$};
 \end{scope}
 \begin{scope}[shift={(10.08,0)}]
  \draw[maincurve,fill=ink!5] (-.33,0) circle (1.96);
  \begin{scope}[shift={(1.238,1.176)},rotate=36.869898]
   \fill[clay!30] (0,-.81) arc (-90:90:.81)--cycle;
   \draw[clay,thick] (0,0) circle (.81);
   \draw[clay,densely dashed] (0,-.93)--(0,.93);
   \draw[ink,thin] (-1.96,0)--(0,0);
   \fill[ink] (0,0) circle (1.55pt);
  \end{scope}
  \node[ink] at (.98,.74) {$x$};
  \node[ink] at (-.4,-.24) {$B$};
  \node[clay] at (-.49,1.25) {$\Om\setminus B$};
  \draw[clay,thin,->] (.14,1.30)--(1.62,1.53);
  \node at (-.12,-2.35) {Excluded by $\left\lvert\Om\setminus B\right\rvert=0$};
 \end{scope}
\end{tikzpicture}
\caption{The left panel shows that the balls corresponding to $E_{t_i}$ and $E_{t_j}$ are nested. The middle panel shows that the increasing sequence of balls fills the unit ball $B$. In the right panel, if a point on $\partial B$ belongs to the open set $\Om$, then a small ball near that point lies in $\Om$. The tangent plane cuts off a half-ball (shaded) contained in $\Om\setminus B$.}
\label{fig:nested}
\end{figure}
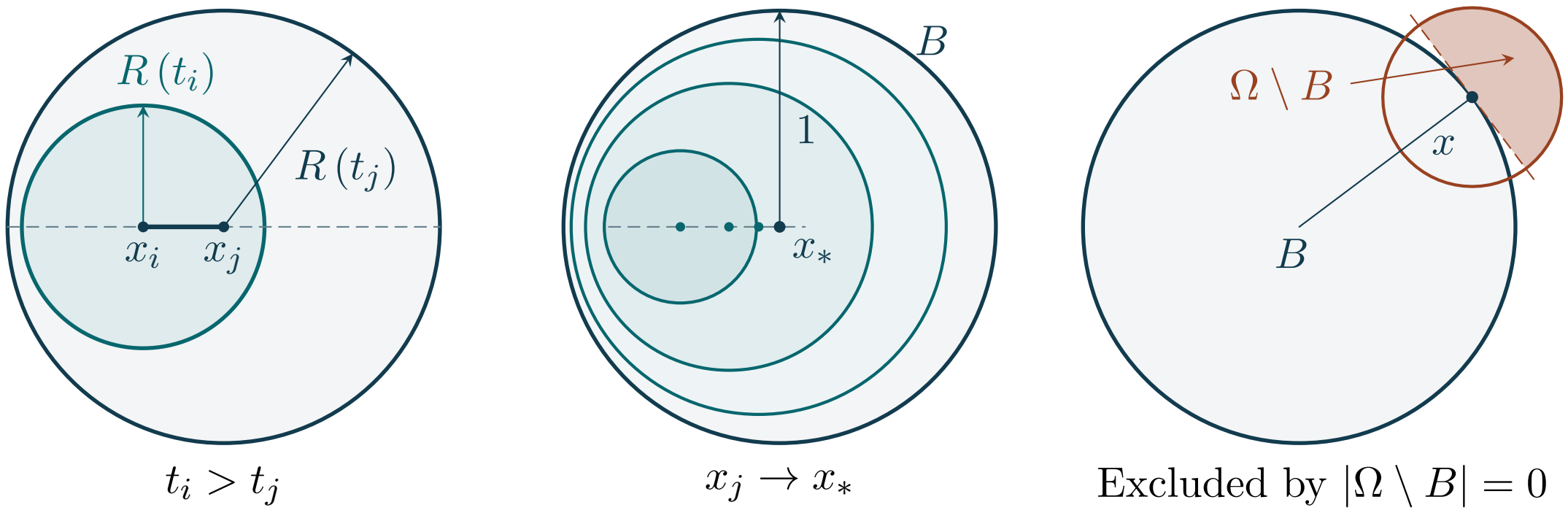

\indent\emph{From the level sets to the domain.}
Let $B_R\left(x\right)$ denote the open ball centered at $x$ with radius $R$,
and $\triangle$ denote the symmetric difference of sets. By continuity of measure from below,
\eqref{eq:radius} and \eqref{eq:fullvolume},
\[
 \lim_{t\downarrow0}\omega_n R\left(t\right)^n
 =\lim_{t\downarrow0}\left\lvert E_t\right\rvert
 =\left\lvert E_0\right\rvert=\omega_n.
\]
In particular, $R\left(t\right)>0$ for all sufficiently small $t>0$.
Choosing $t_j\downarrow0$ at the equality level and applying \cite[Theorem~14.1]{Maggi}, we obtain that the centers $x_j$ satisfy
\begin{equation}\label{eq:repballs}
 \left\lvert E_{t_j}\triangle B_{R\left(t_j\right)}\left(x_j\right)\right\rvert=0.
\end{equation}
The following argument uses the nesting property of level sets to control the positions of these balls
(left panel of Figure~\ref{fig:nested}).

For $i<j$, we have $E_{t_i}\subseteq E_{t_j}$. Thus \eqref{eq:repballs} gives
\begin{align*}
 &\left\lvert B_{R\left(t_i\right)}\left(x_i\right)
            \setminus B_{R\left(t_j\right)}\left(x_j\right)\right\rvert\\
 &\quad\le
    \left\lvert B_{R\left(t_i\right)}\left(x_i\right)\setminus E_{t_i}\right\rvert
   +\left\lvert E_{t_j}\setminus B_{R\left(t_j\right)}\left(x_j\right)\right\rvert=0.
\end{align*}
In particular, a smaller open ball is contained in the closure of a larger ball, because any point outside the closure would yield a nonempty open subset with a non-zero difference. Therefore
\[
 \left\lvert x_i-x_j\right\rvert+R\left(t_i\right)
 =\sup_{x\in B_{R\left(t_i\right)}\left(x_i\right)}
                   \left\lvert x-x_j\right\rvert
 \le R\left(t_j\right).
\]
For this equality, the triangle inequality provides an upper bound, while points approaching the boundary along the ray from $x_j$ through $x_i$ provide a reverse bound.
If the centers coincide, any ray emanating from the common center suffices. Thus
\begin{equation}\label{eq:nesting}
 \left\lvert x_i-x_j\right\rvert
 \le R\left(t_j\right)-R\left(t_i\right)\le1-R\left(t_i\right)
 \qquad\left(i<j\right).
\end{equation}
As $R\left(t_i\right)\to1$, the last bound tends to zero uniformly in $j>i$.
Thus $x_j$ converges to some point $x_*\in\R^n$. Let $B=B_1\left(x_*\right)$.
Letting $j\to+\infty$ in \eqref{eq:nesting}, we obtain
$\left\lvert x_i-x_*\right\rvert+R\left(t_i\right)\le1$.
Thus, for $x\in B_{R\left(t_i\right)}\left(x_i\right)$, we have
\[
 \left\lvert x-x_*\right\rvert
 \le\left\lvert x-x_i\right\rvert+\left\lvert x_i-x_*\right\rvert
 < R\left(t_i\right)+\left\lvert x_i-x_*\right\rvert\le1.
\]
Conversely, if $x\in B$, then
\[
 \lim_{j\to+\infty}\left[R\left(t_j\right)-\left\lvert x-x_j\right\rvert\right]
 =1-\left\lvert x-x_*\right\rvert>0.
\]
Thus, the union of these balls is $B$ (the middle panel in Figure~\ref{fig:nested}). Due to
$E_0=\bigcup_{j=1}^{+\infty}E_{t_j}$, \eqref{eq:repballs} implies
\[
 \left\lvert E_0\triangle B\right\rvert
 \le\sum_{j=1}^{+\infty}
 \left\lvert E_{t_j}\triangle B_{R\left(t_j\right)}\left(x_j\right)\right\rvert=0.
\]
The zero extension of $F$ yields $E_0\subseteq\Om$ up to a null set. Hence, by
\eqref{eq:fullvolume}, one has
\begin{equation}\label{eq:aeBall}
 \left\lvert\Om\triangle B\right\rvert
 \le\left\lvert\Om\triangle E_0\right\rvert+\left\lvert E_0\triangle B\right\rvert
 =\left\lvert\Om\right\rvert-\left\lvert E_0\right\rvert=0.
\end{equation}

\indent\emph{Equality of the clamped spaces.}
We use the openness argument of \cite[p.~28, proof of Theorem~1.1,
Step~3]{DSZ}.
If $x\in\Om\setminus B$, choose $\epsilon>0$ such that
$B_\epsilon\left(x\right)\subseteq\Om$. For each point $z$ in this ball that satisfies
$\left(z-x\right)\cdot\left(x-x_*\right)>0$, we find
\[
 \left\lvert z-x_*\right\rvert^2
 =\left\lvert x-x_*\right\rvert^2+2\left(z-x\right)\cdot\left(x-x_*\right)
        +\left\lvert z-x\right\rvert^2>1.
\]
This half of $B_\epsilon\left(x\right)$ lies in $\Om\setminus B$
(right panel of Figure~\ref{fig:nested}), giving
$\left\lvert\Om\setminus B\right\rvert\ge\omega_n\epsilon^n/2>0$,
contradicts \eqref{eq:aeBall}. Hence $\Om\subseteq B$, and the zero extension gives
$H^2_0\left(\Om\right)\subseteq H^2_0\left(B\right)$.

For the reverse inclusion, apply the multiplier argument in \cite[pp.~28--29, proof of Proposition~4.3]{DSZ}. Under the conditions that the inclusion relation has just been established and the eigenvalues coincide, this step of the proof holds in every dimension. In fact, the minimizer extended to $B$ has quotient
\[
 \frac{\int_B\left(\Delta u\right)^2\dd x}{\int_B u^2\dd x}
 =\lambda_{\cl}\left(\Om\right)=\lambda_{\cl}\left(B\right).
\]
By simplicity and positivity \cite[Theorem~3.7, (3.7)]{GGS}, the positive first eigenfunction $U_B$ is a nonzero multiple of this extension. Choose $u_j\in C_c^\infty\left(\Om\right)$ such that $u_j\to U_B$ in $H^2\left(B\right)$. For any $\psi\in C_c^\infty\left(B\right)$, positivity and smoothness in $B$ imply that $\psi/U_B\in C_c^\infty\left(B\right)$. The multiplier estimate in \cite[p.~29]{DSZ} yields
\[
 \norm{\frac{\psi}{U_B}u_j-\psi}_{H^2\left(B\right)}
 \le\mathrm{const.}\,\norm{u_j-U_B}_{H^2\left(B\right)}
 \longrightarrow0.
\]
Since $\left(\psi/U_B\right)u_j\in C_c^\infty\left(\Om\right)$
and the constant is independent of $j$, taking the closure under zero extension yields
\[
 H^2_0\left(B\right)\subseteq H^2_0\left(\Om\right)
 \subseteq H^2_0\left(B\right).
\]
Conversely, assume that $\Om\subseteq B$ has the same volume as $B$ and the clamped spaces coincide under the zero extension. Neither of the two integrals in the Rayleigh quotient changes under this extension. Therefore
\[
 \lambda_{\cl}\left(\Om\right)
 =\inf_{0\ne u\in H^2_0\left(B\right)}
    \frac{\int_B\left(\Delta u\right)^2\dd x}{\int_B u^2\dd x}
 =\lambda_{\cl}\left(B\right)=\lambda_{\cl}\left(B_\Om\right).
\]

Finally, let $\Om$ have a locally Lipschitz boundary. As in
\cite[p.~28, proof of Theorem~1.1, Step~3]{DSZ}, every point in $B\setminus\Om$ belongs to $\partial\Om$ by \eqref{eq:aeBall},
because an interior point of the complement would contain a ball of positive volume in $B\setminus\Om$. In coordinates centered at such a point, $\Om$ can be written locally as
$\left\{x_n>h\left(x'\right)\right\}$, where $x'\in\R^{n-1}$,
$h\left(0\right)=0$ and $h$ has Lipschitz constant $M$.
For sufficiently small $\epsilon>0$, the cylinder
\[
 \left\{\left\lvert x'\right\rvert<\frac{\epsilon}{1+M},
             \ -2\epsilon<x_n<-\epsilon\right\}
\]
located in $B$ and in the coordinate neighborhood. Over the entire cylinder,
\[
 x_n<-\epsilon<-M\left\lvert x'\right\rvert\le h\left(x'\right).
\]
Thus the cylinder is contained in $B\setminus\Om$. Let $\omega_{n-1}$ denote the volume of the unit ball in $\R^{n-1}$, then \eqref{eq:aeBall} yields the contradiction
\[
 0=\left\lvert B\setminus\Om\right\rvert
 \ge\epsilon\,\omega_{n-1}
     \left(\frac{\epsilon}{1+M}\right)^{n-1}>0.
\]
This proves $\Om=B$ and completes the proof of Theorem~\ref{thm:main}.

\par\bigskip
\noindent\begin{minipage}{\linewidth}
\noindent\textbf{AI usage disclosure.}
The authors acknowledge the use of ChatGPT and Codex for grammar
checking, language polishing and lengthy algebraic calculations.
In particular, these tools assisted with the calculations for the
Hessian identity in Section~\ref{sec:profiles} and the two-weight
estimates in Section~\ref{sec:radial}. They also helped check the
arguments concerning level sets and equality in Section~\ref{sec:comparison}.
The figures were prepared with AI assistance.
The authors have checked the AI-assisted arguments and calculations and take full responsibility for the contents of the paper.

\par\medskip\noindent
\textbf{Data availability.}
No external data are required for the proofs.

\par\medskip\noindent
\textbf{Conflict of interest.}
All authors declare that they have no conflicts of interest.
\end{minipage}\par


\clearpage
\begin{thebibliography}{99}
\linespread{1.1}\small
\setlength{\itemsep}{2pt plus 1pt minus 1pt}
\raggedright
\bibitem{ABP}
H.~A.~Al-Kharsani, \'A.~Baricz and T.~K.~Pog\'any,
\emph{Starlikeness of a cross-product of Bessel functions},
J. Math. Inequal. \textbf{10} (2016), 819--827.

\bibitem{AFP}
L.~Ambrosio, N.~Fusco and D.~Pallara,
\emph{Functions of bounded variation and free discontinuity problems},
Oxford Mathematical Monographs, Oxford University Press, Oxford, 2000.

\bibitem{AB}
M.~S.~Ashbaugh and R.~D.~Benguria,
\emph{On Rayleigh's conjecture for the clamped plate and its
generalization to three dimensions},
Duke Math. J. \textbf{78} (1995), 1--17.

\bibitem{ABL}
M.~S.~Ashbaugh, R.~D.~Benguria and R.~S.~Laugesen,
\emph{Inequalities for the first eigenvalues of the clamped plate
and buckling problems}, in General inequalities 7, Internat. Ser.
Numer. Math. \textbf{123}, Birkh\"auser, Basel, 1997, 95--110.

\bibitem{ABLL}
M.~S.~Ashbaugh, D.~Bucur, R.~S.~Laugesen and R.~Leylekian,
\emph{Fourth order Saint-Venant inequalities: maximizing compliance
and mean deflection among clamped plates},
Comm. Math. Phys. \textbf{406} (2025), Paper No.~256.

\bibitem{AL}
M.~S.~Ashbaugh and R.~S.~Laugesen,
\emph{Fundamental tones and buckling loads of clamped plates},
Ann. Scuola Norm. Sup. Pisa Cl. Sci. (4) \textbf{23} (1996), 383--402.

\bibitem{Boggio}
T.~Boggio, \emph{Sulle funzioni di Green d'ordine $m$},
Rend. Circ. Mat. Palermo \textbf{20} (1905), 97--135.

\bibitem{Brezis}
H.~Brezis, \emph{Functional analysis, Sobolev spaces and partial
differential equations}, Universitext, Springer, New York, 2011.

\bibitem{BD}
D.~Bucur and D.~Daners,
\emph{An alternative approach to the Faber--Krahn inequality for Robin
problems}, Calc. Var. Partial Differential Equations \textbf{37} (2010), 75--86.

\bibitem{BL}
D.~Bucur and R.~S.~Laugesen,
\emph{Rayleigh's conjecture for vibrating plates: simpler planar
proof and nonlinear extensions}, preprint (2026),
\href{https://arxiv.org/abs/2610.29840}{arXiv:2610.29840}.

\bibitem{Coffman}
C.~V.~Coffman, \emph{On the structure of solutions $\Delta^2u=\lambda u$
which satisfy the clamped plate conditions on a right angle},
SIAM J. Math. Anal. \textbf{13} (1982), 746--757.

\bibitem{DSZ}
G.~Dai, Y.~Sun and Y.~Zhang,
\emph{Rayleigh's conjecture for clamped plates in dimensions four and five},
preprint (2026),
\href{https://arxiv.org/abs/2611.29957v2}{arXiv:2611.29957v2}.

\bibitem{FR}
V.~Felli and G.~Romani,
\emph{Perturbed eigenvalues of polyharmonic operators in domains
with small holes}, Calc. Var. Partial Differential Equations
\textbf{62} (2023), Paper No.~128.

\bibitem{GGS}
F.~Gazzola, H.-C.~Grunau and G.~Sweers,
\emph{Polyharmonic boundary value problems},
Lecture Notes in Mathematics \textbf{1991}, Springer, Berlin, 2010.

\bibitem{Henrot}
A.~Henrot, \emph{Extremum problems for eigenvalues of elliptic
operators}, Frontiers in Mathematics, Birkh\"auser, Basel, 2006.

\bibitem{Leissa}
A.~W.~Leissa, \emph{Vibration of plates}, NASA SP-160,
National Aeronautics and Space Administration, Washington, DC, 1969.

\bibitem{Leylekian}
R.~Leylekian, \emph{Sufficient conditions yielding the Rayleigh
conjecture for the clamped plate}, Ann. Mat. Pura Appl. (4)
\textbf{203} (2024), 2529--2547.

\bibitem{LeyCritical}
R.~Leylekian,
\emph{Towards the optimality of the ball for the Rayleigh conjecture
concerning the clamped plate}, Arch. Ration. Mech. Anal.
\textbf{248} (2024), Paper No.~28.

\bibitem{LeyExist}
R.~Leylekian,
\emph{Existence of an optimal shape for the first eigenvalue
of polyharmonic operators}, Calc. Var. Partial Differential Equations
\textbf{64} (2025), Paper No.~78.

\bibitem{Lorch}
L.~Lorch, \emph{Monotonicity of the zeros of a cross product of Bessel
functions}, Methods Appl. Anal. \textbf{1} (1994), 75--80.

\bibitem{Maggi}
F.~Maggi, \emph{Sets of finite perimeter and geometric variational
problems}, Cambridge Studies in Advanced Mathematics \textbf{135},
Cambridge University Press, Cambridge, 2012.

\bibitem{Nad}
N.~S.~Nadirashvili,
\emph{Rayleigh's conjecture on the principal frequency of the clamped
plate}, Arch. Ration. Mech. Anal. \textbf{129} (1995), 1--10.

\bibitem{DLMF}
F.~W.~J.~Olver, A.~B.~Olde Daalhuis, D.~W.~Lozier et al., eds.,
\emph{NIST digital library of mathematical functions}, Chapter~10, Bessel functions.

\bibitem{Rayleigh}
J.~W.~Strutt, Lord Rayleigh, \emph{The theory of sound}, vol.~I,
Macmillan, London, 1877.

\bibitem{Sard}
A.~Sard, \emph{The measure of the critical values of differentiable
maps}, Bull. Amer. Math. Soc. \textbf{48} (1942), 883--890.

\bibitem{Szego}
G.~Szeg\H{o}, \emph{On membranes and plates},
Proc. Natl. Acad. Sci. USA \textbf{36} (1950), 210--216.

\bibitem{Szegocorr}
G.~Szeg\H{o}, \emph{Note to my paper ``On membranes and plates''},
Proc. Natl. Acad. Sci. USA \textbf{44} (1958), 314--316.

\bibitem{Talenti}
G.~Talenti, \emph{On the first eigenvalue of the clamped plate},
Ann. Mat. Pura Appl. (4) \textbf{129} (1981), 265--280.

\bibitem{Ziemer}
W.~P.~Ziemer, \emph{Weakly differentiable functions},
Graduate Texts in Mathematics \textbf{120}, Springer, New York, 1989.
\end{thebibliography}
\end{document}